\pdfoutput=1
\documentclass[12pt]{amsart}
\usepackage{lmodern}
\usepackage{amsmath,amssymb,amsthm}
\usepackage{graphicx}
\usepackage{hyperref}
\usepackage{xcolor}

\numberwithin{equation}{section}
\newtheorem{theorem}{Theorem}[section]
\newtheorem{lemma}[theorem]{Lemma}
\newtheorem{proposition}[theorem]{Proposition}

\newtheorem{corollary}[theorem]{Corollary}
\newtheorem{remark}[theorem]{Remark}

\newcommand{\Z}{\mathbb Z}
\newcommand{\Q}{\mathbb Q}
\newcommand{\R}{\mathbb R}
\newcommand{\C}{\mathbb C}

\newcommand{\Mp}{\mathrm{Mp}}
\newcommand{\GL}{\mathrm{GL}}

\newcommand{\OO}{\mathrm{O}}
\newcommand{\SO}{\mathrm{SO}}

\newcommand{\be}{\mathbf{e}}

\newcommand{\gY}{\mathfrak{Y}}
\newcommand{\gZ}{\mathfrak{Z}}

\begin{document}
\title[Derivatives of theta series and regularized theta lifts]{Derivatives of theta series and regularized theta lifts for $\mathrm{O}(n, 2)$}
\author{Takuya Miyazaki}
\address{Department of Mathematics, Keio University, 
Hiyoshi, Yokohama 223-8522, Japan}
\email{miyazaki@math.keio.ac.jp}



\maketitle

\baselineskip=16.6pt

\begin{abstract}
We study derivatives of vector-valued theta series associated with even lattices $L$ of signature $(n+, 2-)$ ($n > 2$) and their regularized theta lifts to the Hermitian bounded symmetric domain $\mathfrak{Z}_{n}$.
Using Shimura's orthogonal differential operators $E_{z}$ and symplectic Maass operators, we establish explicit intertwining identities between mixed-weight theta derivatives $\Theta_{L^{-}}^{k-l, l}(\tau, z; a)$ and 
non-holomorphic vector-valued theta series.
For harmonic weak Maass forms $f \in H_{2-\kappa, L^{-}}^{+}$ (when $l = 1$) and the Maass--Poincar\'e series $f_{\beta, m}^{l} \in \mathcal{A}_{2l-\kappa, L^{-}}^{!}$ (when $2 \le l \le k$) with $k > 2$, we evaluate the regularized lifts via Gaussian hypergeometric functions ${}_{2}F_{1}$, prove that they possess algebraic singularities of order $l$ along special divisors, and show that the $E_{z}$-derivatives of $\Phi^{k-1, 1}(f, z; a)$ as well as the $E_{z} D_{\lambda^{[k-2]}}$-derivatives of $\Phi^{k-2, 0}(f, z; a)$ recover square-integrable 
theta lifts, providing a representation-theoretic higher-weight counterpart to Bruinier's automorphic Green functions ($k = 2$).
Furthermore, for weakly holomorphic modular forms $f \in M_{2-\kappa, L^{-}}^{!}$ (which lie in the kernel of the resulting second-order differential operator), we establish a complete cusp reduction formula for the regularized lift $\Phi^{[k-2]}(f, z; h)$ along a primitive isotropic vector $\mathfrak{z} \in L$ for 
the full space of harmonic polynomials 
$\mathcal{H}^{k-2}(Z_{\mathbb{C}}^{\perp})$.
Combining Gegenbauer branching rules with Stokes' theorem, we express the lift explicitly as a finite combination of lower-weight lifts of the raised forms $R_{2-\kappa, \tau}^{(j)} f$. 
In particular, when $k \ge 4$ is even, we extract a unified lower-rank scalar lift contribution along the smaller lattice $K$,
with prefactor $\|\mathfrak{z}_{Z}\|^{-1}$.
This contribution extends continuously across special divisors 
away from integral points, alongside the $O(\|\mathfrak{z}_{Z}\|^{k-2})$ 
constant-term and $\zeta(k-1)$-value contributions.
\end{abstract}

\section*{Introduction}

The theory of regularized theta liftings for orthogonal groups of signature $(n, 2)$, pioneered by Borcherds~\cite{Bo98} and Bruinier~\cite{Br02}, establishes a deep bridge between harmonic weak Maass forms on the complex upper half-plane and automorphic forms with singularities along special divisors on orthogonal Shimura varieties (see also Bruinier--Funke~\cite{BF04} and Miyazaki--Saito~\cite{MS24}). Motivated by recent developments on cycle integrals and polar harmonic Maass forms~\cite{ADKS24, K25}, the present paper investigates derivatives of vector-valued theta series with harmonic polynomial coefficients and their regularized lifts on the $n$-dimensional Hermitian bounded symmetric domain $\mathfrak{Z}_{n}$ ($n > 2$).

In his foundational work~\cite{Sh80, Sh84, Sh86}, Shimura introduced holomorphic differential operators on $\mathfrak{Z}_{n}$ to construct nearly holomorphic automorphic forms whose special values preserve arithmeticity. 
In this paper, we explore a complementary direction on the same symmetric domain. 
Starting from vector-valued theta series $\Theta_{L^{-}}^{k-l, l}(\tau, z; a)$ transforming with holomorphic scalar weight $\mu(\alpha, z)^{l}$ and harmonic polynomial values of degree $k - l$, we apply Shimura's anti-holomorphic orthogonal differential operators $E_{z}^{l}$ and prove that they intertwine precisely with the iterated symplectic Maass raising operators $R_{-\kappa, \tau}^{(l)}$ acting on $v^{\kappa}\,\overline{\Theta_{L}^{k, 0}(\tau, z; a)}$.

From a geometric perspective, this operator formalism provides a direct representation-theoretic counterpart to the differential-form approach of Bruinier~\cite{Br02} and Bruinier--Funke~\cite{BF04}. 
Under the identification of the holomorphic tangent space of $\mathfrak{Z}_{n}$ with $T = \mathbb{C}_{1}^{n}$, exterior differentiation $(\partial, \overline{\partial})$ on vector-bundle-valued forms translates into covariant differential operators taking values in finite-dimensional representations of $\mathrm{SO}(n, \mathbb{C}) \times \mathrm{GL}_{1}(\mathbb{C})$. 
In the scalar weight case $k = 2$, the composition $[E_{z} D(\cdot)(a)]\zeta_{a}$ recovers the standard $\overline{\partial}\partial$-operator (i.e., $dd^{c}$) acting on automorphic Green functions in~\cite[Theorem~5.3]{Br02}. 
For higher weights $k > 2$, where the naive holomorphic derivative $D$ fails to preserve automorphy, Shimura's covariant operator $D_{\lambda^{[k-2]}}$ supplies the $(1, 0)$-covariant derivative on harmonic polynomial bundles, while $E_{z}$ plays the role of the $(0, 1)$-differential. 
Working in Shimura's real-analytic coordinates $r = r(z)$ and pairing against a totally isotropic vector $a \in T$ (${}^{t}aa = 0$) isolates the highest-weight component in $\mathcal{H}^{e}(T)$, causing the connection terms in $D_{\lambda^{[k-2]}}$ to cancel algebraically and reducing $E_{z}$ to a constant-coefficient directional derivative $-{}^{t}a\,\partial/\partial r$ (see~\cite[Proposition~2.5]{Sh86}).

Exploiting these algebraic simplifications, our first main objective is to analyze the regularized theta lifts associated with $\Theta_{L^{-}}^{k-l, l}(\tau, z; a)$ for $k > 2$ and $1 \le l \le k$, paired with harmonic weak Maass forms $f \in H_{2-\kappa, L^{-}}^{+}$ when $l = 1$ and with the Maass--Poincar\'e series $f_{\beta, m}^{l} \in \mathcal{A}_{2l-\kappa, L^{-}}^{!}$ when $2 \le l \le k$ (with the scalar case $k = 2$ compared with~\cite{Br02}). 
By unfolding Maass--Poincar\'e series, we evaluate these lifts explicitly in terms of Gaussian hypergeometric functions ${}_{2}F_{1}$ and show that they are real-analytic away from special divisors, along which they exhibit algebraic singularities of order $l$. Via Stokes' theorem, we further demonstrate that the $E_{z}$-derivatives of $\Phi^{k-1, 1}(f, z; a)$ recover the square-integrable theta lifts of $\xi_{2-\kappa, \tau} f \in S_{\kappa, L}$ studied in~\cite{MS24}. This realizes $\Phi^{k-1, 1}$ as a vector-valued, higher-weight primitive analogous to the automorphic Green functions of Bruinier~\cite{Br02} in the scalar case $k = 2$. 
Moreover, combining Shimura's covariant holomorphic differential operator $D_{\lambda^{[k-2]}}$ with $E_{z}$, 
we show that the regularized lift $\Phi^{k-2, 0}(f, z; a)$ associated with $\Theta_{L^{-}}^{k-2, 0}(\tau, z; a)$ yields an explicit second-order automorphic primitive of $4\pi \Phi^{k, 0}(\xi_{2-\kappa, \tau} f, z; a)$ away from the special divisors.

Motivated by the fact that $\Phi^{k-2, 0}(f, z; a)$ is annihilated by $[E_{z} D_{\lambda^{[k-2]}}(\cdot)(a)]\zeta_{a}$ whenever $f \in M_{2-\kappa, L^{-}}^{!}$ (Corollary~\ref{cor:second-primitive}), our second main objective is to establish a complete cusp reduction formula for the regularized lift $\Phi^{[k-2]}(f, z; h)$ of a weakly holomorphic modular form $f \in M_{2-\kappa, L^{-}}^{!}$ ($k > 2$) along a primitive isotropic vector $\mathfrak{z} \in L$. 
While standard unfolding along $\mathfrak{z}$ directly evaluates the lift for 
polynomials of the form~\eqref{eq:monomial-p}, extending the formula to the full space $\mathcal{H}^{k-2}(Z_{\mathbb{C}}^{\perp})$ of homogeneous harmonic polynomials requires decomposing representations under $\mathrm{SO}(n-1, \mathbb{C})$ via Gegenbauer polynomials~\cite{V68}. 
By converting radial powers $Q_{-}(\gamma_{Z^{\perp}})^{j}$ into symplectic Maass operators and applying Stokes' theorem, we prove a recursive reduction theorem that expresses $\Phi^{[k-2]}(f, z; h)$ as a completely explicit finite combination of lower-weight lifts of the raised forms $R_{2-\kappa, \tau}^{(j)} f$. 
In particular, when $k \ge 4$ is even, evaluating the terminal scalar lift $\Phi^{0, 0}\!\left(R_{2-\kappa, \tau}^{(k-2)/2} f, z\right)$ along $\mathfrak{z}$ absorbs all higher-order hyperbolic terms into a unified cusp expansion 
involving the regularized scalar lift on the smaller lattice $K$ 
of signature $(1+, (n-1)-)$, with prefactor \(\| \mathfrak{z}_Z\|^{-1}\).
The resulting lower-rank scalar lift contribution extends continuously 
across special divisors away from integral points. 
This also yields closed-form expressions for the lower-rank
scalar lift contribution with prefactor
$\|\mathfrak{z}_{Z}\|^{-1}$, as well as explicit formulas for 
the $O(\|\mathfrak{z}_{Z}\|^{k-2})$ constant-term and zeta-value 
contributions in terms of $\zeta(k-1)$ and the Fourier coefficients of $f$.

\medskip
\noindent\textbf{Organization of the paper.}
In Section~1, we review orthogonal groups of signature $(n, 2)$, the domain $\mathfrak{Z}_{n}$, and factors of automorphy following Shimura~\cite{Sh80, Sh86}. Section~2 recalls the symplectic Maass operators and Shimura's orthogonal differential operators $E_{z}$, establishing their intertwining identities on Schwartz functions. 
In Section~3, we define the vector-valued theta series $\Theta_{L^{-}}^{k-l, l}(\tau, z; a)$ and compute their derivatives. 
Section~4 evaluates the regularized lifts $\Phi^{k-l, l}(f_{\beta, m}, z; a)$ of Maass--Poincar\'e series and determines their algebraic singularities. 
Section~5 constructs first-order automorphic primitives of square-integrable 
theta lifts (Theorem~\ref{thm:first-primitive}), evaluates the regularized lifts $\Phi^{k-2, 0}(f_{\beta, m}, z; a)$ of Maass--Poincar\'e series (Proposition~\ref{prop:lift-k20}), and establishes the corresponding second-order primitives $\Phi^{k-2, 0}(f, z; a)$ for $f \in H_{2-\kappa, L^{-}}^{+}$ (Proposition~\ref{prop:general-k-derivative} and Corollary~\ref{cor:second-primitive}). 
Finally, Section~6 carries out the reduction along a primitive isotropic vector $\mathfrak{z} \in L$ across the entire space $\mathcal{H}^{k-2}(Z_{\mathbb{C}}^{\perp})$, deriving the explicit integrated expansion and leading-order zeta-value formulas (Theorem~\ref{thm:full-reduction} and Corollary~\ref{cor:final-integrated-lift}).

\noindent\textbf{AI Disclosure.} During the preparation of this manuscript, the author used large language models, including Google Gemini and ChatGPT (OpenAI), for research assistance. Google Gemini was used to explore algebraic reductions, verify calculations and literature references, and improve 
English exposition. 
ChatGPT was used primarily for mathematical proof-checking, including 
the verification of calculations, the examination of logical arguments, 
and the identification of possible gaps or unstated assumptions in proofs. 
All AI-generated suggestions were critically examined and independently 
evaluated by the author, who takes full responsibility for the mathematical 
correctness and final content of the manuscript.

\section{Orthogonal groups and factors of automorphy} 
\subsection{Groups and domains}  We follow the formulation given
in \cite{Sh80}, Section 2.
Let $L$ be an even lattice in $V=L\otimes \Q$
with a $\Q$-valued bilinear symmetric form $(~,~)$ of signature 
$(n+,2-)$.
We assume that $n>2$.
Put $Q(x)=\frac12(x,x)$, $x\in V$.
We write $V_\R=V\otimes \R$ and $V_\C=V\otimes\C$, and extend
$(~,~)$ to a $\C$-valued symmetric form on $V_\C$.
We also define
$$
\gY(V_\C):=\{v\in V_\C\mid (v,v)=0,\quad (\overline{v}, v)<0\}.
$$
In the following we use the symbol $\C^m_n$ to express the $\C$-space of all $m\times n$-matrices with entries in $\C$.
We put $\C^m=\C^m_1$.
As in \cite{Sh80}, Proposition 2.1 
we fix a $\C$-linear isomorphism $A$ of $V_\C$ onto $\C^{n+2}$ such that
\begin{equation}\label{eq:innerproduct}
 (x,y)={}^t(Ax)RAy,\quad (\overline{x},y)={}^t\overline{(Ax)}SAy,
\end{equation}
where $R$ and $S$ are elements in $\GL_{n+2}(\R)$ defined by
$$
R=\begin{pmatrix} 1_n & & \\
                    & & -1\\
                    & -1 &  \end{pmatrix},\quad
S=\begin{pmatrix} 1_n & & \\
                     & -1 & \\
                     & & -1  \end{pmatrix}.
$$

Let us define groups and domains following \cite{Sh80}, Section 2.
We put
\begin{equation}\notag
 \begin{aligned}
 &\mathrm{GO}(V_\R)
:=\{\alpha\in \GL(V_\R)\mid (\alpha x, \alpha y)=\nu(\alpha)(x,y)
\hbox{ with }\nu(\alpha)\in\R^\times\}, \\
&\mathrm{GO}(S,R):=\{\alpha\in \GL_{n+2}(\C)\mid
{}^t\alpha R\alpha=\nu(\alpha)R,~ {}^t\overline{\alpha}S\alpha=\nu(\alpha)S
\hbox{ with }\nu(\alpha)\in\R^\times\}.
 \end{aligned}
\end{equation}
Then $\alpha\mapsto A\alpha A^{-1}$ gives an isomorphism of 
$\mathrm{GO}(V_\R)$ onto $\mathrm{GO}(S,R)$, and
$v\mapsto Av$ gives an isomorphism of $\mathfrak{Y}(V_\C)$ onto
$$
\mathfrak{Y}(S,R):=\{u\in \C^{n+2}\mid
{}^t uRu=0,\ {}^t\overline{u}S u<0 \}.
$$
If we write $u={}^t(u_1,\dots , u_{n+2})\in \mathfrak{Y}(S,R)$, then
$\mathfrak{Y}(S,R)$ has two components $\mathfrak{Y}_+$, or
$\mathfrak{Y}_-$, defined by $|u_{n+2}|>|u_{n+1}|$,
or $|u_{n+2}|<|u_{n+1}|$, respectively.
Let $\mathrm{GO}_{+}(S, R)$ denote the subgroup of $\mathrm{GO}(S, R)$ consisting of all $\alpha$ with $\nu(\alpha) > 0$. Under the induced action of $\mathrm{GO}_{+}(S, R)$ on $\mathfrak{Y}(S, R)$, both $\mathfrak{Y}_{+}$ and $\mathfrak{Y}_{-}$ are stable.
If we take the component $\mathfrak{Y}_+$, 
then $z={}^t(z_1,\dots ,z_n)$ with $z_i=u_i/u_{n+2}$ belongs to
the $n$-dimensional Hermitian bounded symmetric domain
$$
\mathfrak{Z}_n=\{z\in \C^n\mid {}^t\overline{z}z<
1+|{}^tzz|^2/4<2\}
$$
in Cartan's list.
Conversely for each $z\in \mathfrak{Z}_n$,
\begin{equation}
p(z)={}^t(z, w, 1) 
\end{equation}
with $w={}^tzz/2$ (thus $|w|<1$) belongs to $\mathfrak{Y}_+$,
showing that $(c, z) \mapsto c \cdot p(z)$ defines a bijection from $\C^{\times} \times \mathfrak{Z}_{n}$ onto $\mathfrak{Y}_{+}$. Similarly, setting $p'(z) = {}^{t}(\overline{z}, 1, \overline{w})$ for $z \in \mathfrak{Z}_{n}$, the map $(c, z) \mapsto c \cdot p'(z)$ defines a bijection from $\C^{\times} \times \mathfrak{Z}_{n}$ onto $\mathfrak{Y}_{-}$. We also put
\begin{equation}
\eta(z)=-{}^t\overline{p(z)}Sp(z)=1+|w|^2-{}^t\overline{z}z>0,\quad
z\in\mathfrak{Z}_n.
\end{equation}

\subsection{Holomorphic factor of automorphy}
We recall \cite{Sh80}, (2.8) and (2.11):
\begin{lemma}
The standard action of $\mathrm{GO}_+(S,R)$ on $\mathfrak{Y}(S,R)$ 
induces the action of $\mathrm{GO}_+(S,R)$ 
on $\mathfrak{Z}_n$ characterized by 
\begin{equation}\notag
\alpha p(z)=p(\alpha(z))\mu(\alpha,z),\quad
\alpha p'(z)=p'(\alpha(z))\overline{\mu(\alpha,z)}
\end{equation}
with a factor $\mu(\alpha,z)\in\C^\times$, 
which is holomorphic in $z\in \mathfrak{Z}_n$.
\end{lemma}
Set $T := \C_{1}^{n}$, which may be identified with the tangent space to 
$\mathfrak{Z}_{n}$ at the origin.
For a $\C^m$-valued function $f$ on $\mathfrak{Z}_n$ we define
$\mathrm{Hom}(T,\C^m)$-valued functions $Df$ and $\overline{D}f$ 
on $\mathfrak{Z}_n$ by
\begin{equation}
(Df)(u)=\sum_{i=1}^n u_i\frac{\partial f}{\partial z_i},\quad
(\overline{D}f)(u)=\sum_{i=1}^n u_i\frac{\partial f}{\partial \overline{z_i}},
\quad u={}^t(u_1,\ldots ,u_n)\in T.
\end{equation}
Consider the $\mathrm{Hom}(T,\C^{n+2})$-valued function
$$
\eta D(\eta^{-1}p)(u)=\sum_{i=1}^n u_i q_i(z)~\hbox{ with }~
q_i(z)=\eta(z)\frac{\partial (\eta(z)^{-1}p(z))}{\partial z_i}
$$
and define
\begin{equation}\label{eq:2ndhodge}
q(z) = (q_1(z), \dots, q_n(z)) =
\begin{pmatrix}
1_n - \eta(z)^{-1} z\,{}^t(\overline{w}z - \bar{z}) \\
{}^t z - \eta(z)^{-1} w\,{}^t(\overline{w}z - \bar{z}) \\
-\eta(z)^{-1}\,{}^t(\overline{w}z - \bar{z})
\end{pmatrix}
\in \mathbb{C}_n^{n+2}
\end{equation}
with $w = {}^t zz/2$ (see \cite[p.~352, (1.2c)]{Sh86}).
We define another factor of automorphy
$\lambda(\alpha,z)\in \GL_n(\C)$, which is holomorphic in $z\in\mathfrak{Z}_n$, 
by
\begin{equation}
d(\alpha(z))={}^t\lambda(\alpha,z)^{-1}\cdot dz\cdot\mu(\alpha,z)^{-1},\
\hbox{ \cite{Sh80} (2.12)}
\end{equation}
(actually $\lambda(\alpha,z)\in\SO(n,\C)$, see \cite{Sh86}, p.353 (1.10)).
\begin{lemma}{(\cite{Sh80}, p.321 (2.18))}
Under the action of $\mathrm{GO}_+(S,R)$ on
$\mathfrak{Y}(S,R)$ one has
\begin{equation}\notag
\alpha q(z)=q(\alpha(z)){}^t\lambda(\alpha,z)^{-1}.
\end{equation}
\end{lemma}
Let us put
$$
B(z)=(q(z)\quad p'(z)\quad p(z))\in \C^{n+2}_{n+2},\quad z\in \mathfrak{Z}_n.
$$
The following lemma clarifies the fundamental relationship
between $p(z)$, 
$p'(z)$, and $q(z)$.
\begin{lemma}{(\cite{Sh80}, (2.20) and (2.21))}\label{lemma:hodge-decomposition}
For every $z\in \mathfrak{Z}_n$ one has
\begin{equation}\label{eq:hodge-decomposition}
 {}^tB(z)RB(z)=\begin{pmatrix} 1_n & & \\
                                & 0& -\eta(z)\\
                              & -\eta(z) & 0 
	       \end{pmatrix}
\end{equation}
\begin{equation}\label{eq:polarization}
 {}^t\overline{B(z)}SB(z)=\mathrm{diag} (\xi(z), -\eta(z), -\eta(z))
\end{equation}
with a positive Hermitian matrix $\xi(z) \in \mathrm{SO}(n, \mathbb{C})$ 
given explicitly by
\begin{equation}\label{eq:positive-hermitian}
\xi(z) = 1_n - \bar{z}\,{}^t z + \eta(z)^{-1}(w\bar{z} - z)\,{}^t(\overline{w}z - \bar{z}), \qquad w = \frac{{}^t z z}{2}
\end{equation}
(see \cite[p.~352, (1.6b)]{Sh86}).
\end{lemma}
In particular, we obtain 
\begin{corollary} 
For every $z\in \mathfrak{Z}_n$ one has $A^{-1}p'(z)=\overline{A^{-1}p(z)}$, 
and there is an orthogonal decomposition 
$$
V_\C=(Z^{\perp}\otimes\C)\oplus (Z\otimes \C)=Z_\C\oplus Z_\C^\perp
$$
with respect to the symmetric form $(~,~)$.
Here $Z := \langle \operatorname{Re}(A^{-1}p(z)),\, \operatorname{Im}(A^{-1}p(z)) \rangle_{\R}$ is a negative-definite $2$-plane in $V_{\R}$ satisfying $Z_{\C} := Z \otimes \C = \langle A^{-1}p(z),\, A^{-1}p'(z) \rangle_{\C}$, while its orthogonal complement $Z^{\perp}$ in $V_{\R}$ is a positive-definite $n$-space with $Z_{\C}^{\perp} := Z^{\perp} \otimes \C = \langle A^{-1}q_{1}(z), \dots, A^{-1}q_{n}(z) \rangle_{\C}$.
\end{corollary}

\section{Derivatives of Schwartz functions}
\subsection{Symplectic derivatives and the Weil representation}\label{subsec:symplectic-derivatives}

Let $\mathrm{Mp}_{2}(\Z)$ denote the metaplectic double cover of $\mathrm{SL}_{2}(\Z)$, realized as the group of pairs $(M, \phi)$, where $M = \left(\begin{smallmatrix} a & b \\ c & d \end{smallmatrix}\right) \in \mathrm{SL}_{2}(\Z)$ and $\phi : \mathbb{H} \to \C$ is a holomorphic function on the upper half-plane satisfying $\phi(\tau)^{2} = c\tau + d$. 
It is generated by
\[
T = \left( \begin{pmatrix} 1 & 1 \\ 0 & 1 \end{pmatrix}, \, 1 \right), \qquad
S = \left( \begin{pmatrix} 0 & -1 \\ 1 & 0 \end{pmatrix}, \, \sqrt{\tau} \right),
\]
where $\sqrt{\tau}$ is chosen with $\mathrm{Re}(\sqrt{\tau}) > 0$; in particular, $S^{2} = (-1_{2}, i)$ generates the center of $\mathrm{Mp}_{2}(\Z)$ (of order $4$).

Let $\C[L'/L]$ be the group ring of the discriminant group $L'/L$ with standard basis $\{\mathfrak{e}_{\beta} \mid \beta \in L'/L\}$, and put $\be(w) = e^{2\pi i w}$ for $w \in \C$. Since $L$ is an even lattice of signature $(n+, 2-)$, the Weil representation $\rho_{L}$ of $\mathrm{Mp}_{2}(\Z)$ on $\C[L'/L]$ associated with $(L, Q)$ is unitary and defined on the generators by
\begin{align*}
\rho_{L}(T)\mathfrak{e}_{\beta} &= \be(Q(\beta))\mathfrak{e}_{\beta}, \\
\rho_{L}(S)\mathfrak{e}_{\beta} &= \frac{\be((2 - n)/8)}{\sqrt{|L'/L|}} \sum_{\gamma \in L'/L} \be(-(\beta, \gamma))\mathfrak{e}_{\gamma}.
\end{align*}
Similarly, let $L^{-} = (L, -Q)$ denote the lattice equipped with the negative quadratic form $Q_{-} = -Q$ of signature $(2+, n-)$, whose Weil representation $\rho_{L^{-}}$ on $\C[L'/L]$ coincides with the complex conjugate representation $\overline{\rho_{L}}$. We equip $\C[L'/L]$ with the standard $\C$-bilinear pairing $(\sum_{\beta} c_{\beta}\mathfrak{e}_{\beta}, \sum_{\beta} d_{\beta}\mathfrak{e}_{\beta}) := \sum_{\beta} c_{\beta}d_{\beta}$, and define the Hermitian inner products
\[
\langle c, d \rangle_{L} := (\overline{c}, d) \qquad \text{and} \qquad \langle c, d \rangle_{L^{-}} := (c, \overline{d})
\]
on the representation spaces of $\rho_{L}$ and $\rho_{L^{-}}$, respectively.

For $\kappa \in \frac{1}{2}\Z$, a function $f : \mathbb{H} \to \C[L'/L]$, and $(M, \phi) \in \mathrm{Mp}_{2}(\Z)$, the slash operator of weight $\kappa$ with respect to $\rho_{L}$ is defined by
\[
(f|_{\kappa, L}(M, \phi))(\tau)=\phi(\tau)^{-2\kappa} \rho_{L}^{-1}(M, \phi)f(M\tau),
\]
and analogously for $\rho_{L^{-}}$. 

Define
\[
 \Delta_{\kappa}=-v^2\left(\frac{\partial^2}{\partial u^2}+
\frac{\partial^2}{\partial v^2}\right)+i\kappa v\frac{\partial}{\partial u},
\qquad \tau=u+iv\in\mathbb{H}.
\]
Let $H_{\kappa,L}$ denote the space of smooth $\Delta_{\kappa}$-harmonic 
functions $g : \mathbb{H} \to \C[L'/L]$ (i.e. $\Delta_\kappa g=0$)
transforming with weight $\kappa$ and type 
$\rho_L$ under $\mathrm{Mp}_{2}(\Z)$ 
that exhibit at most linear exponential growth at the cusp $i\infty$ 
(i.e., $g(\tau) = O(e^{Cv})$ as $v \to \infty$ for some $C > 0$). 
We call such functions harmonic weak Maass forms of weight $\kappa$ 
with respect to $\rho_L$.
Also let $M_{\kappa, L}^!$ denote the subspace of $H_{\kappa,L}$
consisting of holomorphic functions
$g:\mathbb{H}\to \C[L'/L]$ with weight $\kappa$ and type 
$\rho_L$ under $\mathrm{Mp}_{2}(\Z)$ that are meromorphic at the cusp $\infty$,
which are called weakly holomorphic modular forms of 
weight $\kappa$ with respect to
$\rho_L$.

Recall the Maass raising operator of weight $\kappa$,
\[
R_{\kappa,\tau} = 2i\frac{\partial}{\partial \tau} + \frac{\kappa}{v}, \qquad \tau = u + iv \in \mathbb{H},
\]
which acts component-wise on smooth $\C[L'/L]$-valued functions. 
We define the antilinear differential operator
\begin{equation}\label{eq:xi-operator}
\xi_{\kappa, \tau} f = R_{-\kappa,\tau} v^{\kappa} \overline{f},
\end{equation}
which then maps the space $H_{\kappa, L}$ onto the space $M_{2-\kappa, L^{-}}^{!}$, \cite[Theorems~3.6 and 3.7]{BF04}.
The preimage of the space $S_{2-\kappa, L^-}$ of cusp forms of 
weight $2-\kappa$ under $\xi_{\kappa,\tau}$ is denoted by $H_{\kappa,L}^+$.
Similarly we have 
$\xi_{2-\kappa, \tau} : H_{2-\kappa, L^{-}}^{+} \to S_{\kappa, L}$.

Finally, fix an orthogonal decomposition $V_{\R} = W^{\perp} \oplus W$ with respect to $(\,,\,)$, where $W^{\perp}$ is a positive definite $n$-dimensional subspace and $W$ is a negative definite $2$-dimensional subspace, and write $x = x_{W^{\perp}} + x_{W}$ accordingly for $x \in V_{\R}$. Let $h_{k}(u)$ be a homogeneous harmonic polynomial on $W^{\perp} \otimes \C$ of degree $k$, and let $(\,,\,)_{-} = -(\,,\,)$ denote the bilinear form associated with $Q_{-}$.

\begin{proposition}\label{prop:xi-differential}
Let $\kappa=k+\frac{n-2}{2}$.
For every $x\in V_\R$ one has
\begin{equation}\notag
\begin{aligned}
& \xi_{\kappa,\tau}\bigl[v\cdot h_k(x_{W^\perp})\be\bigl(\tau Q(x_{W^\perp})
+\overline{\tau}Q(x_W)\bigr)\bigr]\\
=&~v^\kappa\bigl(1-4\pi v Q_-(x_W)\bigr)\cdot \overline{h_k(x_{W^\perp})}
\be\bigl(\tau Q_-(x_W)+\overline{\tau}Q_-(x_{W^\perp})\bigr).
\end{aligned}
\end{equation}
\end{proposition}
\begin{proof}
 A direct computation gives the identity.
\end{proof}

\subsection{Orthogonal derivatives}\label{subsec:orth-deriv}
We follow the settings explained in \cite[Sections~1 and 2]{Sh86}.
For a $\C$-valued smooth function $f$ on $\gZ_n$ 
we define a $\mathrm{Hom}(T,\C)$-valued function $E_zf$ on $\gZ_n$ by
\begin{equation}
(E_zf)(u)=(\overline{D}f)(\xi u\eta),\quad u={}^t(u_1,\dots ,u_n)\in T
\end{equation} 
with $\xi(z)$ in \eqref{eq:positive-hermitian} and $\eta(z)>0$.
Also for every $\zeta\in \mathrm{Hom}(T,\C)$ we define
\begin{equation}
(E_zf)\zeta=\sum_{i=1}^n\zeta(e_i)(E_zf)(e_i),
\end{equation}
where $e_i$ run over the standard basis of $T=\C^n_1$.
Iterated operators $E^e_z$ for $0\le e\in\Z$ can be defined by
$E_z^{e+1}=E_zE_z^e$.

For $x\in V_\R$ and $z\in \gZ_n$ we set
\begin{equation}\label{eq:lambda-mu}
\lambda[x,z]={}^t(Ax)Rq(z)\in \C^1_n,\quad
\mu[x,z]={}^t(Ax)R p(z)\in \C.
\end{equation} 
Their explicit formulas are given in \cite[p.~380]{Sh86}, 
where we emphasize that
$\mu[x,z]$ is holomorphic in $z$.
We find that
\begin{equation}
\lambda[(A^{-1}\alpha A)^{-1}x, z]=\lambda[x,\alpha(z)]\lambda(\alpha,z),
\quad \mu[(A^{-1}\alpha A)^{-1}x, z]=\mu[x,\alpha(z)]\mu(\alpha,z)
\end{equation}
for every $\alpha\in \mathrm{GO}_+(S,R)$.
By \eqref{eq:innerproduct} and Lemma \ref{lemma:hodge-decomposition},
\eqref{eq:hodge-decomposition} and \eqref{eq:polarization},
we also have that $\lambda[x,z]=\lambda[x_{Z^\perp}, z]$,
$\mu[x,z]=\mu[x_Z,z]$, 
\begin{equation}\label{eq:Q-norms}
Q(x_{Z^\perp})=\frac{\lambda[x,z]{}^t\lambda[x,z]}{2}\ge 0,\qquad
Q(x_Z)=-\frac{\mu[x,z]\overline{\mu[x,z]}}{\eta(z)}\le 0,
\end{equation}
and $\xi(z){}^t\lambda[x,z]={}^t\overline{\lambda[x,z]}$ for $x\in V_\R$.

Following \cite[Lemma~2.2, (2.3), p.~357]{Sh86}, we define a $T$-valued real-analytic function $r(z) = {}^t(r_1(z), \dots, r_n(z))$ on $\mathfrak{Z}_n$ by
\begin{equation}
r(z) := \eta(z)^{-1}\left(\left(\frac{{}^t\bar{z}\bar{z}}{2}\right)z - \bar{z}\right).
\end{equation}
By \cite[Lemma~2.1 and Proposition~2.5, pp.~356, 359]{Sh86}, smooth functions on $\mathfrak{Z}_n$ can be differentiated with respect to $r = r(z)$ while holding holomorphic functions of $z$ fixed; specifically, for any $\zeta \in \mathrm{Hom}(T, \mathbb{C})$ and integer $e \ge 0$, we have
\begin{equation}
\bigl[E_z^e f\bigr]{\zeta^e} = (-1)^e \zeta^e\left(\frac{\partial}{\partial r}\right) f,
\end{equation}
where $\zeta(\partial/\partial r)$ denotes the differential operator obtained by substituting $\partial/\partial r_i$ for $u_i$ in $\zeta(u)$ (in particular, $[E_z f]\zeta = 0$ whenever $f$ is holomorphic in $z$).

Take $a\in T=\C^n_1$ such that ${}^taa=0$.
Then $({}^tau)^e$ gives a harmonic polynomial of $u\in T$ of degree $e$.
The set of all $({}^tau)^e$, ${}^taa=0$, generates an irreducible
$\SO(n)$-submodule in the space $S_e(T)$ of homogeneous polynomials on $T$ 
of degree $e$ (see \cite{Sh84}, p.472, Theorem 2.B).

\begin{lemma}[{\cite[Proposition~2.5 and Lemma~6.1]{Sh86}}]\label{lem:shimura-diff}
Take $0 \neq a \in T$ such that ${}^{t}aa = 0$ and set $\zeta_{a}(u) = {}^{t}au$, $u \in T$. For every $x \in V_{\R}$, $z \in \mathfrak{Z}_{n}$ with $\mu[x, z] \neq 0$, and integers $1 \le l \le m \le k$, we have
\[
\left[E_{z}^{l}\!\left((\lambda[x, z]a)^{k-m}\overline{\mu[x, z]}^{m}\eta(z)^{-m}\right)\right]\zeta_{a}^{l}
= \frac{\Gamma(m+1)}{\Gamma(m-l+1)}(\lambda[x, z]a)^{k-m+l}\overline{\mu[x, z]}^{m-l}\eta(z)^{-m+l}.
\]
\end{lemma}

\begin{proof}
Put ${}^t(Ax) = ({}^t c, s, t)$ with $c \in T$ and $s, t \in \mathbb{C}$. 
From \cite[p.~380]{Sh86}, we have
\begin{equation}\label{eq:lambda-mu-r}
{}^t\lambda[x,z] = -\alpha - \beta r(z), \quad
\mu[x,z] = \beta, \quad
\overline{\mu[x,z]}\eta(z)^{-1} = {}^t\alpha r(z) + \beta\frac{{}^t r(z)r(z)}{2} - t,
\end{equation}
where $\alpha = tz - c$ and $\beta = {}^t c z - t\frac{{}^t z z}{2} - s$ are holomorphic in $z$.

Using the differential operator identity $[E_z^e f]{\zeta_a^e} = 
(-1)^e \zeta_a^e(\partial/\partial r) f = (-1)^e \bigl({}^t a \frac{\partial}{\partial r}\bigr)^e f$ and treating $\alpha, \beta$ as constants under $\partial/\partial r$, we immediately obtain
\[
\bigl[E_z(\lambda[x,z]a)\bigr]{\zeta_a}
= -\left({}^t a \frac{\partial}{\partial r}\right)\bigl(-{}^t\alpha a - \beta({}^t r(z)a)\bigr)
= \beta {}^t a a = 0
\]
since ${}^t a a = 0$. Similarly, differentiating $\overline{\mu[x,z]}\eta(z)^{-1}$ with respect to $r$ gives
\[
\left(-{}^t a \frac{\partial}{\partial r}\right)\left(\overline{\mu[x,z]}\eta(z)^{-1}\right)
= -{}^t\alpha a - \beta({}^t r(z)a)
= \lambda[x,z]a,
\]
and applying $\left(-{}^t a \frac{\partial}{\partial r}\right)$ a second time yields $-\beta {}^t a a = 0$ (cf.~\cite[Lemma~6.2~(1)]{Sh86}). Therefore, for any $1 \le l \le m$,
\begin{align*}
\Bigl[E_z^l\bigl(\overline{\mu[x,z]}^m \eta(z)^{-m}\bigr)\Bigr]{\zeta_a^l}
&= \left(-{}^t a \frac{\partial}{\partial r}\right)^l \left(\overline{\mu[x,z]}\eta(z)^{-1}\right)^m \\
&= \frac{\Gamma(m+1)}{\Gamma(m-l+1)} (\lambda[x,z]a)^l \overline{\mu[x,z]}^{m-l} \eta(z)^{-m+l}.
\end{align*}
Finally, since $[E_z(\lambda[x,z]a)]{\zeta_a} = 0$, the factor $(\lambda[x,z]a)^{k-m}$ behaves as a constant under $\zeta_a(\partial/\partial r)$, so combining the above identity with the Leibniz rule yields the lemma.
\end{proof}

For $z \in \mathfrak{Z}_{n}$, let $\Delta = \Delta_{Z^{\perp}} + \Delta_{Z}$ denote the Euclidean Laplacian on $V_{\R} = Z^{\perp} \oplus Z$ with respect to the positive-definite majorant $(\cdot, \cdot)_{Z^{\perp}} + (\cdot, \cdot)_{-, Z}$ (cf.\ \cite[Section~4]{Bo98}, \cite[Section~2.1]{Br02}), i.e., $\Delta = \sum_{i=1}^{n} \partial_{e_{i}}^{2} + \sum_{j=1}^{2} \partial_{f_{j}}^{2}$ for orthonormal bases $\{e_{i}\}$ of $(Z^{\perp}, (\cdot, \cdot))$ and $\{f_{j}\}$ of $(Z, (\cdot, \cdot)_{-})$.

\begin{proposition}\label{prop:orthogonal-symplectic} 
Let $\kappa=k+\frac{n-2}{2}$.
Under the same setting as in Lemma \ref{lem:shimura-diff} we have that
\begin{equation}\notag
 \begin{aligned}
  &\bigl[E_z v^\kappa \bigl(\lambda[x,z]a\bigr)^{k-1}\overline{\mu[x,z]}
\eta(z)^{-1}\be\bigl(\tau Q_-(x_Z)+\overline{\tau}Q_-(x_{Z^\perp})
\bigr)\bigr]\zeta_a\\
&=v^\kappa\bigl(1-4\pi v Q_-(x_Z)\bigr)\bigl(\lambda[x,z]a\bigr)^k
\be\bigl(\tau Q_-(x_Z)+\overline{\tau}Q_-(x_{Z^\perp})\bigr).
 \end{aligned}
\end{equation}
More generally we have
\begin{equation}\notag
 \begin{aligned}
&\bigl[E_z^lv^{\kappa+1-l} \bigl(\lambda[x,z]a\bigr)^{k-l}\overline{\mu[x,z]}^l
\eta(z)^{-l}\be\bigl(\tau Q_-(x_Z)+\overline{\tau}Q_-(x_{Z^\perp})
\bigr)\bigr]\zeta_a^l\\
&=(-4\pi)^l v^{\kappa+1}
\exp\left(-\frac{\Delta}{8\pi v}\right)
\bigl(Q_-(x_Z)^l\bigl(\lambda[x,z]a\bigr)^k\bigr)
\be\bigl(\tau Q_-(x_Z)+\overline{\tau}Q_-(x_{Z^\perp})\bigr)\\
&=R_{-\kappa,\tau}^{(l)}\bigl[v^{\kappa+1}(\lambda[x,z]a)^k
\be\bigl(\tau Q_-(x_Z)+\overline{\tau}Q_-(x_{Z^\perp})\bigr)\bigr]
 \end{aligned}
\end{equation}
for $0\le l\le k$, where we put
$$
R_{\nu,\tau}^{(l)}=R_{\nu+2l-2,\tau}\circ \cdots\circ R_{\nu+2,\tau}\circ
R_{\nu,\tau},\qquad 
R_\nu=R_{\nu,\tau}=2i\frac{\partial}{\partial\tau}+\frac{\nu}{v}.
$$
\end{proposition}
\begin{proof}
First assume that $\mu[x,z] \neq 0$. Writing
\[
\mathbf{e}\bigl(\tau Q_-(x_Z) + \overline{\tau} Q_-(x_{Z^\perp})\bigr)
= \mathbf{e}\bigl(\overline{\tau} Q_-(x)\bigr) \exp\bigl(-4\pi v Q_-(x_Z)\bigr)
\]
and noting that $\mathbf{e}(\overline{\tau} Q_-(x))$ is independent of $z$ while $\mu[x,z]$ is holomorphic in $z$, we use $[E_z f]{\zeta_a} = \bigl(-{}^t a \frac{\partial}{\partial r}\bigr)f$ together with Lemma~\ref{lem:shimura-diff} (for $k=m=l=1$) to compute
\begin{align*}
\Bigl[E_z \mathbf{e}\bigl(\tau Q_-(x_Z) + \overline{\tau} Q_-(x_{Z^\perp})\bigr)\Bigr]{\zeta_a}
&= \mathbf{e}\bigl(\overline{\tau} Q_-(x)\bigr) \left(-{}^t a \frac{\partial}{\partial r}\right) \exp\left(-4\pi v \frac{\mu[x,z]\overline{\mu[x,z]}}{\eta(z)}\right) \\
&= -4\pi v \cdot \mu[x,z](\lambda[x,z]a) \, \mathbf{e}\bigl(\tau Q_-(x_Z) + 
\overline{\tau} Q_-(x_{Z^\perp})\bigr).
\end{align*}

To establish the first equality in the general formula for $0 \le l \le k$, we apply $\bigl(-{}^t a \frac{\partial}{\partial r}\bigr)^l$ via the Leibniz rule to the product of $(\lambda[x,z]a)^{k-l}\overline{\mu[x,z]}^l\eta(z)^{-l}$ and $\exp(-4\pi v Q_-(x_Z))$. Since $\bigl(-{}^t a \frac{\partial}{\partial r}\bigr)(\lambda[x,z]a) = 0$ and $\mu[x,z]$ is holomorphic in $z$, each application of $\bigl(-{}^t a \frac{\partial}{\partial r}\bigr)$ either lowers the exponent $m$ in $\overline{\mu[x,z]}^m\eta(z)^{-m}$ by $1$ via Lemma~\ref{lem:shimura-diff} (multiplying by $m(\lambda[x,z]a)$) or differentiates $\exp(-4\pi v Q_-(x_Z))$ (multiplying by $-4\pi v \mu[x,z](\lambda[x,z]a)$). Collecting terms according to the number $j$ ($0 \le j \le l$) of derivatives hitting the exponential factor gives
\begin{align*}
&\left[ E_z^l v^{\kappa+1-l} (\lambda[x,z]a)^{k-l} \overline{\mu[x,z]}^l \eta(z)^{-l} \mathbf{e}\bigl(\tau Q_-(x_Z) + \overline{\tau} Q_-(x_{Z^\perp})\bigr) \right]{\zeta_a^l} \\
&\quad = v^{\kappa+1-l} \sum_{j=0}^l \binom{l}{j} \frac{l!}{j!} (-4\pi v)^j (\lambda[x,z]a)^k \left(\frac{\mu[x,z]\overline{\mu[x,z]}}{\eta(z)}\right)^j \mathbf{e}\bigl(\tau Q_-(x_Z) + \overline{\tau} Q_-(x_{Z^\perp})\bigr) \\
&\quad = (-4\pi)^l v^{\kappa+1} \left( \sum_{j=0}^l \binom{l}{j} \frac{l!}{j!} (-4\pi v)^{j-l} Q_-(x_Z)^j (\lambda[x,z]a)^k \right) \mathbf{e}\bigl(\tau Q_-(x_Z) + \overline{\tau} Q_-(x_{Z^\perp})\bigr),
\end{align*}
where we used $Q_-(x_Z) = \mu[x,z]\overline{\mu[x,z]}\eta(z)^{-1}$ from 
\eqref{eq:Q-norms}. 
Since ${}^t a a = 0$, the polynomial $(\lambda[x,z]a)^k$ is harmonic on $Z^\perp$ and depends only on $x_{Z^\perp}$, whereas $Q_-(x_Z) = \frac{1}{2}(x_Z, x_Z)_-$ is a quadratic form on the $2$-dimensional space $Z$ satisfying $\Delta_Z(Q_-(x_Z)^j) = 2j^2 Q_-(x_Z)^{j-1}$ for $j \ge 1$. It follows that
\[
\left(-\frac{\Delta}{8\pi v}\right)^{l-j} \Bigl(Q_-(x_Z)^l (\lambda[x,z]a)^k\Bigr) = \frac{(l!)^2}{(j!)^2} (-4\pi v)^{j-l} Q_-(x_Z)^j (\lambda[x,z]a)^k,
\]
and hence
\[
\exp\left(-\frac{\Delta}{8\pi v}\right) \Bigl(Q_-(x_Z)^l (\lambda[x,z]a)^k\Bigr) = \sum_{j=0}^l \binom{l}{j} \frac{l!}{j!} (-4\pi v)^{j-l} Q_-(x_Z)^j (\lambda[x,z]a)^k.
\]
This proves the first equality in general (and in particular for $l=1$).

Next, we prove the second equality by induction on $l$. The case $l=0$ is immediate. Suppose the identity holds for $l-1$ ($1 \le l \le k$). Since $v = \frac{\tau - \overline{\tau}}{2i}$, we have $2i\frac{\partial}{\partial \tau}(v^\alpha) = \alpha v^{\alpha-1}$ and $2i\frac{\partial}{\partial \tau}\mathbf{e}(\tau Q_-(x_Z) + \overline{\tau} Q_-(x_{Z^\perp})) = -4\pi Q_-(x_Z)\mathbf{e}(\tau Q_-(x_Z) + \overline{\tau} Q_-(x_{Z^\perp}))$. Hence, for any $j \ge 0$,
\begin{align*}
&R_{-\kappa+2l-2, \tau}\Bigl[ v^{\kappa+2+j-l} Q_-(x_Z)^j (\lambda[x,z]a)^k \mathbf{e}\bigl(\tau Q_-(x_Z) + \overline{\tau} Q_-(x_{Z^\perp})\bigr) \Bigr] \\
& = \Bigl( (l+j) v^{\kappa+1+j-l} Q_-(x_Z)^j - 4\pi v^{\kappa+2+j-l} Q_-(x_Z)^{j+1} \Bigr) (\lambda[x,z]a)^k \mathbf{e}\bigl(\tau Q_-(x_Z) + \overline{\tau} Q_-(x_{Z^\perp})\bigr).
\end{align*}
Applying $R_{-\kappa+2l-2,\tau}$ to the $(l-1)$-st expression
\[
(-4\pi)^{l-1} \sum_{j=0}^{l-1} \binom{l-1}{j} \frac{(l-1)!}{j!} (-4\pi)^{j-l+1} v^{\kappa+2+j-l} Q_-(x_Z)^j (\lambda[x,z]a)^k \mathbf{e}\bigl(\tau Q_-(x_Z) +
\overline{\tau} Q_-(x_{Z^\perp})\bigr)
\]
and collecting like powers of $Q_-(x_Z)^j$, the coefficient of $(-4\pi)^j v^{\kappa+1+j-l} Q_-(x_Z)^j (\lambda[x,z]a)^k \mathbf{e}(\cdots)$ is given by
\[
\binom{l-1}{j} \frac{(l-1)!}{j!} (l + j) + \binom{l-1}{j-1} \frac{(l-1)!}{(j-1)!} = \binom{l}{j} \frac{l!}{j!}
\]
(with the convention $\binom{l-1}{-1} = \binom{l-1}{l} = 0$), which completes the induction. Finally, by continuity in $x \in V_{\mathbb{R}}$, both equalities hold for all $x \in V_{\mathbb{R}}$ without assuming $\mu[x,z] \neq 0$.
\end{proof}

\section{Derivatives of theta series}

\subsection{Two theta series}
For $\tau\in \mathbb{H}$, $z\in\mathfrak{Z}_n$ and $a\in T$ such that ${}^taa=0$,
we define a theta series
\begin{equation}\label{eq:k-1-1theta}
\Theta^{k-1,1}_{L^-}(\tau,z;a)=\sum_{\beta\in L'/L}
\theta^{k-1,1}_{L+\beta}(\tau,z;a)\mathfrak{e}_\beta
\end{equation} 
with respect to the representation $\rho_{L^-}$ of $\Mp_2(\Z)$ on $\C[L'/L]$,
where
$$
\theta^{k-1,1}_{L+\beta}(\tau,z;a)=v^\kappa
\sum_{\gamma\in L+\beta}
\bigl(\lambda[\gamma,z]a\bigr)^{k-1}\frac{\overline{\mu[\gamma,z]}}{\eta(z)}
\be(\tau Q_-(\gamma_Z)+\overline{\tau}Q_-(\gamma_{Z^\perp}))
$$
with $\kappa=k+\frac{n-2}{2}$.
We find 
$$
\Theta^{k-1,1}_{L^-}(\tau,\alpha z;a)=\mu(\alpha,z)\Theta^{k-1,1}_{L^-}
(\tau,z; {}^t\lambda(\alpha,z)a)
$$
for every $\alpha\in\varGamma_L$ (the discriminant kernel), 
where $b={}^t\lambda(\alpha,z)a
=\lambda(\alpha,z)^{-1}a$ 
satisfies ${}^tbb=0$, and also
$$
\Theta^{k-1,1}_{L^-}(M\tau,z;a)=\phi(\tau)^{4-2\kappa}
\rho_{L^-}(M,\phi)
\Theta^{k-1,1}_{L^-}(\tau,z;a)
$$
for every $(M,\phi)\in \Mp_2(\Z)$ (\cite[Theorem~4.1]{Bo98}).

More generally, for $0 \le l \le k$, we define
\begin{equation}\label{eq:k-l-ltheta}
\Theta_{L^{-}}^{k-l, l}(\tau, z; a)
:= v^{\kappa + 1 - l} \sum_{\beta \in L'/L} \sum_{\gamma \in L+\beta} (\lambda[\gamma, z]a)^{k-l} \frac{\overline{\mu[\gamma, z]}^{l}}{\eta(z)^{l}} \be\!\left(\tau Q_{-}(\gamma_{Z}) + \overline{\tau} Q_{-}(\gamma_{Z^{\perp}})\right)\mathfrak{e}_{\beta},
\end{equation}
which transforms with weight $2l-\kappa$ and representation $\rho_{L^{-}}$
in the variable $\tau$, and also
$$
\Theta^{k-l,l}_{L^-}(\tau,\alpha z;a)=\mu(\alpha,z)^l\Theta^{k-l,l}_{L^-}
(\tau,z;{}^t\lambda(\alpha,z)a),\quad \alpha\in \varGamma_L.
$$

On the other hand we define
\begin{equation}\label{eq:k-0theta}
\Theta^{k,0}_L(\tau,z;a)=\sum_{\beta\in L'/L}
\theta^{k,0}_{L+\beta}(\tau,z;a)\mathfrak{e}_\beta
\end{equation}
with respect to $\rho_L$, where 
$$
\theta^{k,0}_{L+\beta}(\tau,z;a)=v\sum_{\gamma\in L+\beta}
\overline{\bigl(\lambda[\gamma,z]a\bigr)}^k
\be(\tau Q(\gamma_{Z^\perp})+\overline{\tau} 
Q(\gamma_Z)).
$$
It transforms as
$$
\Theta^{k,0}_L(\tau,\alpha z;a)=\Theta^{k,0}_L(\tau, z; {}^t\lambda(\alpha,z)a)
\hbox{ for }\alpha\in \varGamma_L,\hbox{ and }
$$
$$
\Theta^{k,0}_L(M\tau,z;a)=\phi(\tau)^{2\kappa}\rho_L(M,\phi)
\Theta^{k,0}_L(\tau,z;a)
\hbox{ for }(M,\phi)\in \Mp_2(\Z).
$$
\begin{lemma}\label{lem:theta-convergence}
For any $\varepsilon > 0$ and $0 < \varepsilon_1 \le \varepsilon_2$, put
\[
  \Omega_{\varepsilon}:= 
\{ z \in \mathfrak{Z}_n \mid \eta(z) \ge \varepsilon \},
  \qquad
  \mathcal{S}_{\varepsilon_1, \varepsilon_2}
:= \{\tau = u + iv \in \mathbb{H} \mid \varepsilon_1 \le v \le \varepsilon_2 \}.
\]
Then the theta series $\Theta^{k-l,l}_{L^-}(\tau, z; a)$ ($0 \le l \le k$) and
$\Theta^{k,0}_{L}(\tau, z; a)$ in \eqref{eq:k-l-ltheta}--\eqref{eq:k-0theta}
converge absolutely and uniformly on 
$\mathcal{S}_{\varepsilon_1, \varepsilon_2} \times \Omega_{\varepsilon}$,
and the same holds after termwise differentiation of arbitrary 
order with respect to
$(\tau, \overline{\tau}, z, \overline{z})$. 
In particular, these series define smooth
functions on $\mathbb{H} \times \mathfrak{Z}_n$ 
and converge locally uniformly absolutely thereon.
\end{lemma}
\begin{proof}
Since $\mathfrak{Z}_n = \{ z \in \mathbb{C}^n \mid {}^t\overline{z}z < 1 + |{}^tzz|^2/4 < 2 \}$
is bounded and $\eta(z) = 1 + |{}^tzz|^2/4 - {}^t\overline{z}z$ 
is continuous on
$\overline{\mathfrak{Z}_n}$ with
$\mathfrak{Z}_n = \{ z \in \mathbb{C}^n \mid \eta(z) > 0, \; |{}^tzz| < 2 \}$,
the subset $\Omega_{\varepsilon}$ is compact in $\mathfrak{Z}_n$.
Fix a reference positive-definite norm $\|\cdot\|_0$ on $V_{\mathbb{R}}$ 
(for example,
$\|x\|_0 := ({}^t(\overline{Ax})Ax)^{1/2}$). By \eqref{eq:Q-norms}, 
the positive-definite majorant
\[
  Q_{Z^{\perp}}(x)
  = Q(x_{Z^{\perp}}) - Q(x_Z)
  = \frac{1}{2}\,\lambda[x, z]\,{}^t\overline{\lambda[x, z]}
    + \frac{|\mu[x, z]|^2}{\eta(z)},
  \qquad x \in V_{\mathbb{R}}
\]
depends continuously on $(x, z) \in V_{\mathbb{R}} \times \mathfrak{Z}_n$. 
By compactness of
$\Omega_{\varepsilon}$ and of 
the unit sphere $\{ x \in V_{\mathbb{R}} \mid \|x\|_0 = 1 \}$,
there exists a constant $c_{\varepsilon} > 0$ such that
\[
  Q_{Z^{\perp}}(x) \ge c_{\varepsilon} \|x\|_0^2
  \qquad \text{for all } x \in V_{\mathbb{R}} \text{ and } 
z \in \Omega_{\varepsilon}.
\]
For $\tau = u + iv \in \mathbb{H}$ and $\gamma \in L'$, using
$Q_-(\gamma_Z) + Q_-(\gamma_{Z^{\perp}}) = Q_-(\gamma)$, we have
\[
  \mathbf{e}\bigl(\tau Q_-(\gamma_Z) 
+ \overline{\tau} Q_-(\gamma_{Z^{\perp}})\bigr)
  = \mathbf{e}\bigl(u Q_-(\gamma)\bigr)
\exp\bigl(-2\pi v\, Q_{Z^{\perp}}(\gamma)\bigr),
\]
and likewise
\[
  \mathbf{e}\bigl(\tau Q(\gamma_{Z^{\perp}}) 
+ \overline{\tau} Q(\gamma_Z)\bigr)
  = \mathbf{e}\bigl(u Q(\gamma)\bigr)
\exp\bigl(-2\pi v\, Q_{Z^{\perp}}(\gamma)\bigr).
\]
In both identities, the first factor has modulus $1$ 
and is independent of $(z, \overline{z})$,
so the modulus is bounded by 
$\exp(-2\pi c_{\varepsilon}\varepsilon_1 \|\gamma\|_0^2)$ on
$\mathcal{S}_{\varepsilon_1, \varepsilon_2} \times \Omega_{\varepsilon}$.

By \eqref{eq:2ndhodge}, \eqref{eq:positive-hermitian}, 
and \eqref{eq:lambda-mu}, the entries
of $p(z)$, $q(z)$, $\xi(z)$, $\eta(z)^{-1}$, 
and all of their partial derivatives in
$(z, \overline{z})$ are bounded on $\Omega_{\varepsilon}$ 
(their only denominators being powers
of $\eta(z)$). 
Since $v \in [\varepsilon_1, \varepsilon_2]$ is also bounded and differentiation
with respect to $(\tau, \overline{\tau})$ brings down 
only quadratic polynomials in $\gamma$
with coefficients bounded on $\Omega_{\varepsilon}$, 
for each coset $\beta \in L'/L$ any term
obtained from $\Theta^{k-l,l}_{L^-}(\tau, z; a)$ or 
$\Theta^{k,0}_{L}(\tau, z; a)$ by applying 
a partial derivative of finite order with respect to
$(\tau, \overline{\tau}, z, \overline{z})$ 
is majorized on
$\mathcal{S}_{\varepsilon_1, \varepsilon_2} \times \Omega_{\varepsilon}$ by
\[
  C\bigl(1 + \|\gamma\|_0^d\bigr)
\exp\bigl(-2\pi c_{\varepsilon}\varepsilon_1 \|\gamma\|_0^2\bigr)
\]
for suitable constants $C > 0$ and $d \in \mathbb{Z}_{\ge 0}$ 
independent of $\gamma$.
Since $\sum_{\gamma \in L+\beta} (1 + \|\gamma\|_0^d)
\exp(-2\pi c_{\varepsilon}\varepsilon_1 \|\gamma\|_0^2) < \infty$, 
the Weierstrass $M$-test
yields the desired uniform absolute convergence and 
justifies termwise differentiation.
\end{proof}
\begin{remark}
The same argument applies to the theta series
$\Theta^{0,0}_{L^-}(\tau, z)$, $\Theta^{k-2,0}_{L^-}(\tau, z; a)$, and
$\Theta^{[k-2]}_{L^-}(\tau, z; p)$ introduced in Sections~5 and~6
(see \eqref{eq:theta00}, Proposition~\ref{prop:general-k-derivative}, 
and \eqref{eq:theta-k2-def}),
as well as to their shifted $K^-$-counterparts
$\Theta^{l,0}_{K^-}\bigl(\tau, z; \binom{r}{t}; h_l\bigr)$ for $(r, t)$
ranging over compact subsets of $K_{\mathbb{R}}^2$. In particular, this
justifies all termwise applications of $E_z$, $D$, $D_{\lambda^{[k-2]}}$,
$R_{\nu,\tau}$, and $\overline{R}_{\nu,\tau}$ in Sections~5 and~6.
\end{remark}

\subsection{Derivatives of theta series}
According to Propositions \ref{prop:xi-differential} 
and \ref{prop:orthogonal-symplectic} we find that
derivatives of the theta series \eqref{eq:k-l-ltheta} and \eqref{eq:k-0theta}
satisfy the following relation.
\begin{proposition}\label{prop:theta-derivatives}
Let $\zeta_{a}$ be as in Lemma~\ref{lem:shimura-diff}. 
For every $0 \le l \le k$, we have
\begin{equation}\label{eq:theta-intertwining}
\left[ E_{z}^{l}\Theta_{L^{-}}^{k-l, l}(\tau, z; a) \right]\zeta_{a}^{l} = R_{-\kappa, \tau}^{(l)}\!\left(v^{\kappa}\,\overline{\Theta_{L}^{k, 0}(\tau, z; a)}\right).
\end{equation}
In particular, when $l = 1$, we have
\[
\left[E_{z} \Theta_{L^{-}}^{k-1, 1}(\tau, z; a)\right]{\zeta_{a}}
= \xi_{\kappa, \tau} \Theta_{L}^{k, 0}(\tau, z; a).
\]
\end{proposition}
\begin{proof}
By Lemma~\ref{lem:theta-convergence}, the series defining $\Theta^{k-l,l}_{L^-}(\tau, z; a)$
and $\Theta^{k,0}_{L}(\tau, z; a)$ may be differentiated term by term to 
arbitrary order
with respect to $(\tau, \overline{\tau}, z, \overline{z})$ on 
$\mathbb{H} \times \mathfrak{Z}_n$.
Applying Proposition~\ref{prop:orthogonal-symplectic} termwise therefore yields 
\eqref{eq:theta-intertwining}.
If $l=1$, then we see that $R_{-\kappa,\tau}v^\kappa\overline{\Theta^{k,0}_L}
=\xi_{\kappa,\tau}\Theta^{k,0}_L$ by definition.
\end{proof}
The above explicit formula yields
$$
\xi_{\kappa,\tau}\Theta^{k,0}_L(\tau,\alpha z;a)=
\xi_{\kappa,\tau}\Theta^{k,0}_L(\tau, z; {}^t\lambda(\alpha,z)a)
$$
(hence $[E_z\Theta^{k-1,1}_{L^-}(\tau,\alpha z;a)]\zeta_a
=[E_z\Theta^{k-1,1}_{L^-}(\tau, z;{}^t\lambda(\alpha,z)a)]\zeta_{{}^t
\lambda(\alpha,z)a}$)
for $\alpha\in \varGamma_L$, and 
$$
\xi_{\kappa,\tau}\Theta^{k,0}_L(M\tau,z;a)=
\phi(\tau)^{4-2\kappa}\rho_{L^-}(M,\phi)
\xi_{\kappa,\tau}\Theta^{k,0}_L(\tau, z; a)~\hbox{ for }~
(M,\phi)\in\Mp_2(\Z).
$$

\section{Theta liftings}
\subsection{Regularized lifts of Maass--Poincar\'e series}

For $\nu \in \frac{1}{2}\Z$, recall the operators
\(\Delta_{\nu}=-v^2\left(\frac{\partial^2}{\partial u^2}+
\frac{\partial^2}{\partial v^2}\right)+i\nu v\frac{\partial}{\partial u}\)
and $R_{\nu,\tau}=2i\frac{\partial}{\partial\tau}+\frac{\nu}{v}$,
\(\tau=u+iv\in\mathbb{H}\).
Let $\mathcal{A}_{\nu, L^{-}}^{!}$ denote the space of smooth 
$\Delta_{\nu}$-eigenfunctions $g : \mathbb{H} \to \C[L'/L]$ transforming 
with weight $\nu$ and type $\rho_{L^{-}}$ under $\mathrm{Mp}_{2}(\Z)$ 
that exhibit at most linear exponential growth at the cusp $i\infty$ 
(i.e., $g(\tau) = O(e^{Cv})$ as $v \to \infty$ for some $C > 0$). 
In particular, $M_{\nu, L^{-}}^{!} \subset H_{\nu, L^{-}}^{+} 
\subset \mathcal{A}_{\nu, L^{-}}^{!}$ (with $\Delta_{\nu}$-eigenvalue $0$), 
and the Maass raising operator $R_{\nu, \tau}$ maps 
$\mathcal{A}_{\nu, L^{-}}^{!}$ into $\mathcal{A}_{\nu+2, L^{-}}^{!}$ 
(shifting the $\Delta_{\nu}$-eigenvalue $\lambda$ to 
$\Delta_{\nu+2}$-eigenvalue $\lambda + \nu$).

For every integer $m>0$, $\beta\in L'/L$, and $s\in\C$ we define
\begin{equation}
\begin{aligned}
&\qquad f_{\beta,m}(\tau,s)\\
&=\frac{1}{2\Gamma(2s)}
\sum_{(M,\phi)\in \widetilde{\varGamma}_\infty\backslash \Mp_2(\Z)}
\bigl[(4\pi m v)^{-\frac{2-\kappa}{2}}M_{-\frac{2-\kappa}{2}, s-\frac12}
(4\pi mv)\be(-mu){\mathfrak{e}}_\beta\bigr]\vert_{2-\kappa, L^-}(M,\phi),
\end{aligned}
\end{equation} 
where $\widetilde{\varGamma}_\infty=\{((\begin{smallmatrix} 1 & n\\
0 & 1\end{smallmatrix}), 1)\mid n\in \Z\}$ and 
$M_{\alpha,\beta}(z)$ denotes the standard $M$-Whittaker function
satisfying $M_{\alpha,\beta}(v)=O(e^{v/2}v^{-\alpha})$ as $v\to \infty$.
We find that
$f_{\beta,m}(\tau):=f_{\beta,m}(\tau,\kappa/2)\in H^+_{2-\kappa, L^-}$ 
and the set of all $f_{\beta,m}(\tau)$ generates 
the space $H^+_{2-\kappa, L^-}$.
More generally we set
\begin{equation}
\begin{aligned}
&\qquad f_{\beta,m}^l(\tau,s)\\
&=\frac{1}{2\Gamma(2s)}
\sum_{(M,\phi)\in \widetilde{\varGamma}_\infty\backslash \Mp_2(\Z)}
\bigl[(4\pi m v)^{-\frac{2l-\kappa}{2}}M_{-\frac{2l-\kappa}{2}, s-\frac12}
(4\pi mv)\be(-mu){\mathfrak{e}}_\beta\bigr]\vert_{2l-\kappa, L^-}(M,\phi)
\end{aligned}
\end{equation} 
for $0<m\in \Z$, $\beta\in L'/L$, and $0\le l\le k$.
By the standard Fourier expansion of Maass--Poincar\'e series (cf.\ \cite[Theorem~1.9]{Br02}), for $\operatorname{Re}(s) > 1$ the series $f_{\beta,m}^{l}(\tau, s)$ decomposes into the principal term $\Gamma(2s)^{-1}(4\pi m v)^{-\frac{2l-\kappa}{2}}M_{-\frac{2l-\kappa}{2}, s-\frac{1}{2}}(4\pi mv)\mathbf{e}(-mu)\bigl(\mathfrak{e}_{\beta} + (-1)^{k}\mathfrak{e}_{-\beta}\bigr)$ (arising from the cosets with lower-left entry $c = 0$) plus a series of constant terms with polynomial growth in $v$ and $W$-Whittaker terms decaying exponentially as $v \to \infty$.
Also we have that $f_{\beta,m}^l(\tau):=f_{\beta,m}^l(\tau,\kappa/2)\in 
\mathcal{A}_{2l-\kappa, L^{-}}^{!}$ with 
$\Delta_{2l-\kappa}$-eigenvalue $(l-1)(l-\kappa)$.

Let $\mathcal{F}$ denote the standard fundamental domain of 
$\mathrm{SL}_{2}(\Z)\backslash\mathbb{H}$, and put 
$d\mu(\tau) = \frac{du\,dv}{v^{2}}$.
For $\nu \in \frac{1}{2}\Z$ and smooth functions $G, H : \mathbb{H} \to \C[L'/L]$ transforming with weight $\nu$ and representation $\rho_{L^{-}}$ under $\mathrm{Mp}_{2}(\Z)$, we write
\[
\langle G, H \rangle_{\nu}^{\mathrm{reg}} := \int_{\mathcal{F}}^{\mathrm{reg}} \langle G(\tau), H(\tau) \rangle_{L^{-}} v^{\nu} \, d\mu(\tau) = \lim_{T \to \infty} \int_{\mathcal{F}_{T}} \langle G(\tau), H(\tau) \rangle_{L^{-}} v^{\nu} \, d\mu(\tau),
\]
whenever the regularized integral over the truncated domain $\mathcal{F}_{T} = \{\tau \in \mathcal{F} \mid \operatorname{Im}(\tau) \le T\}$ converges 
(cf.\ \cite[Section~2.2]{Br02}).
In particular, for every $f(\tau)\in H^+_{2-\kappa,L^-}$ we consider the regularized lift
\begin{equation}\label{k-1,1regularizedint}
\Phi^{k-1,1}(f, z;a)=\int^{reg}_{\mathcal{F}} 
\bigl\langle \Theta^{k-1,1}_{L^-}(\tau,z;a), f(\tau)
\bigr\rangle_{L^-}v^{2-\kappa}d\mu(\tau).
\end{equation}
We note that $\bigl\langle \Theta^{k-1,1}_{L^-}(\tau,z;a),
\Theta^{k-1,1}_{L^-}(\tau,z;a) \bigr\rangle_{L^-}v^{2-\kappa}$ is 
$\Mp_2(\Z)$-invariant, real-valued,  and it is bounded as $v\to \infty$ since 
$\lambda[0,z]=0$.
Therefore we have
\begin{equation}\label{k-1,1estimate}
|\theta^{k-1,1}_{L+\beta}(\tau,z;a)|=O(v^{\frac{\kappa-2}{2}}),\quad v\to 0,
\end{equation}
for every $\beta\in L'/L$, cf. \cite[p.~224, Lemma]{Sch74}.

Set 
$$
Z(\beta, m) := \bigcup_{\gamma \in L+\beta,\, Q(\gamma)=m} \{z \in \mathfrak{Z}_{n} \mid \mu[\gamma, z] = 0\}.
$$

\begin{proposition}\label{prop:lift-poincare} 
Assume that $k>2$.
Then for 
$z\in \mathfrak{Z}_n\setminus Z(\beta,m)$ 
we have 
$$
\Phi^{k-1,1}(f_{\beta,m}, z;a)=\frac{1}{2\pi}
\sum_{\substack{\gamma\in L+\beta\\ Q(\gamma)=m}}
\frac{\bigl(\lambda[\gamma,z]a\bigr)^{k-1}}{\mu[\gamma,z]}
\left(\frac{m}{Q(\gamma_{Z^\perp})}\right)^{\kappa-1}.
$$
 In particular its singularities are algebraic of order one.
\end{proposition}
\begin{proof}
Firstly we consider the regularized integral
$$
\int_\mathcal{F}^{reg}\bigl\langle\Theta^{k-1,1}_{L^-}(\tau,z;a),
f_{\beta,m}(\tau,\sigma)\bigr\rangle_{L^-}v^{2-\kappa}d\mu(\tau)
$$
for $s=\sigma>1$.
By the standard unfolding argument it becomes
$$
\frac{2}{\Gamma(2\sigma)}\int_0^\infty\int_0^1
\theta^{k-1,1}_{L+\beta}(\tau,z;a)
\cdot (4\pi mv)^{\frac{\kappa-2}{2}}
M_{\frac{\kappa-2}{2},\sigma-\frac12}(4\pi mv)\be(mu)v^{-\kappa}dudv,
$$
where we use that $\Gamma(2\sigma)^{-1}v^{\frac{\kappa-2}{2}}
M_{\frac{\kappa-2}{2},\sigma-\frac12}(v)$ takes real values for $v>0$.
By \eqref{k-1,1estimate} and 
\begin{equation}\label{eq:whittaker-asymptotics}
M_{\frac{\kappa-2}{2},\sigma-\frac12}(v)=O(v^\sigma),\quad v\to 0,
\end{equation} 
the integrand behaves as $O(v^{\sigma-2})$ as $v\to 0$.
Also after unfolding, the \(u\)-integration selects the terms with 
\(Q(\gamma)=m\), and for such \(\gamma\) we have
\[
Q_{Z^\perp}(\gamma)-m=-2Q(\gamma_Z)=2\frac{|\mu[\gamma,z]|^2}{\eta(z)}>0,
\]
since \(z\) lies outside the singular set. 
Thus, the exponential factor in the resulting integrand is
\(e^{-2\pi v(Q_{Z^\perp}(\gamma)-m)}\),
which decays exponentially as \(v\to\infty\). 
Therefore, the unfolding process is justified when $\sigma > 1$.

Substituting the definition of theta series, we obtain
$$
\begin{aligned}
&\frac{2(4\pi m)^{\frac{\kappa-2}{2}}}{\Gamma(2\sigma)}\int_0^\infty\int_0^1
\sum_{\gamma\in L+\beta}\bigl(\lambda[\gamma,z]a\bigr)^{k-1}
\frac{\overline{\mu[\gamma,z]}}{\eta(z)}
\be(-Q(\gamma)u)e^{-2\pi vQ_{Z^\perp}(\gamma)}\\
&\hskip6cm \times v^{\frac{\kappa-2}{2}}M_{\frac{\kappa-2}{2},\sigma-\frac12}
(4\pi mv)\be(mu)dudv\\
=&\frac{2(4\pi m)^{\frac{\kappa-2}{2}}}{\Gamma(2\sigma)}
\sum_{\substack{\gamma\in L+\beta\\ Q(\gamma)=m}}
\bigl(\lambda[\gamma,z]a\bigr)^{k-1}\frac{\overline{\mu[\gamma,z]}}{\eta(z)}
\int_0^\infty v^{\frac{\kappa-2}{2}}
M_{\frac{\kappa-2}{2},\sigma-\frac12}(4\pi mv)
e^{-2\pi v Q_{Z^\perp}(\gamma)} dv,
\end{aligned}
$$
where $Q_{Z^{\perp}}(\gamma) := Q(\gamma_{Z^{\perp}}) - Q(\gamma_{Z}) > 0$ denotes the positive definite majorant associated with $V_{\R} = Z^{\perp} \oplus Z$ (so that $m + Q_{Z^{\perp}}(\gamma) = 2Q(\gamma_{Z^{\perp}})$ when $Q(\gamma) = m$).
The integral over $v>0$ can be computed by applying 
\cite[p.~215, (11)]{EMOT54}
to yield 
$$
\frac{m^{\sigma+\frac{\kappa-2}{2}}\Gamma(\sigma+\frac{\kappa}{2})}
{2\pi\Gamma(2\sigma)}\sum_{\substack{\gamma\in L+\beta\\  Q(\gamma)=m}}
\frac{\bigl(\lambda[\gamma,z]a\bigr)^{k-1}}
{Q(\gamma_{Z^\perp})^{\sigma+\frac{\kappa}{2}}}
\frac{\overline{\mu[\gamma,z]}}{\eta(z)}
{}_2F_1\left[\sigma-\frac{\kappa-2}{2}, \sigma+\frac{\kappa}{2};
~2\sigma;~ \frac{m}{Q(\gamma_{Z^\perp})}\right].
$$
Let $\mathcal{K}$ be a compact subset of 
$\mathfrak{Z}_n \setminus Z(\beta,m)$.
For any $\varepsilon>0$, the set 
$F_{\mathcal{K},\varepsilon} := \{\gamma\in L+\beta\mid Q(\gamma)=m,~\exists z\in\mathcal{K}\text{ with } Q(\gamma_{Z^\perp})\le m+\varepsilon\}$ 
is finite (cf.\ \cite[p.~50]{Br02}): indeed, using the reference norm $\|\cdot\|_0$ from the proof of Lemma~\ref{lem:theta-convergence} and choosing $c_{\mathcal{K}}>0$ such that $Q_{Z^\perp}(x)\ge c_{\mathcal{K}}\|x\|_0^2$ for all $x\in V_{\mathbb{R}}$ and $z\in\mathcal{K}$, we have $2Q(\gamma_{Z^\perp})-m = Q_{Z^\perp}(\gamma) \le m+2\varepsilon$, so $F_{\mathcal{K},\varepsilon}$ is contained in the finite set $B_{\mathcal{K},\varepsilon} := \{\gamma\in L+\beta \mid \|\gamma\|_0^2 \le (m+2\varepsilon)/c_{\mathcal{K}}\}$.
This implies that if $z\in\mathcal{K}$, 
then there exists a constant $\delta_{\mathcal{K}}>0$ such that
$0<m/Q(\gamma_{Z^\perp})=1+Q(\gamma_Z)/Q(\gamma_{Z^\perp})
<1-\delta_{\mathcal{K}}$ for all $\gamma\in L+\beta$ with $Q(\gamma)=m$.
Indeed, for $\gamma\in F_{\mathcal{K},\varepsilon}$ 
we note that $Q(\gamma_Z)$ is strictly negative on $\mathcal{K}$ by 
\eqref{eq:Q-norms}.
Since $F_{\mathcal{K},\varepsilon}$ is finite and $\mathcal{K}$ is compact,
the maximum value of $m/Q(\gamma_{Z^\perp})$ over
$(\gamma,z)\in F_{\mathcal{K},\varepsilon}\times\mathcal{K}$ is strictly less 
than $1$.
Therefore the locally uniform absolute convergence of 
the above summation follows from that of
\[
\sum_{\substack{\gamma \in L+\beta \\ Q(\gamma)=m}} \frac{\bigl(\lambda[\gamma,z]a\bigr)^{k-1}}{\bigl(m+Q_{Z^\perp}(\gamma)\bigr)^{\sigma+\frac{\kappa}{2}}} \frac{\overline{\mu[\gamma,z]}}{\eta(z)}\sim
\sum_{\substack{\gamma \in L+\beta \\ Q(\gamma)=m}} \frac{\bigl(\lambda[\gamma,z]a\bigr)^{k-1}}{Q_{Z^\perp}(\gamma)^{\sigma+\frac{\kappa}{2}}} \frac{\overline{\mu[\gamma,z]}}{\eta(z)}
.
\]
Since $Q_{Z^\perp}$ varies continuously in \(z\) and is positive definite, it is uniformly equivalent to a fixed positive definite quadratic form on every compact subset of \(\mathfrak{Z}_n\).
Moreover, the numerator $(\lambda[\gamma,z]a)^{k-1}\overline{\mu[\gamma,z]}$ is a homogeneous polynomial in $\gamma$ of degree $d=k$ with coefficients varying continuously in $z$.
Then we may apply the counting argument in the proof of \cite[Proposition~5.4]{Sh78} (replacing the isotropic condition $A[u]=B[v]=r$ therein with $B[v]=A[u]-M$ for a fixed integer $M>0$ corresponding to $Q(\gamma)=m$ 
under an appropriate scaling, 
so that $R[x]=2r-M \asymp r$ and $a_r b_{r-M} = O(r^{\frac{n+2}{2}-2+\varepsilon})$). 
With $(n, d, s)$ in \cite{Sh78} replaced by 
$(n+2, k, \sigma+\frac{\kappa}{2})$, the series converges locally uniformly 
in $z$ for
\[
\sigma + \frac{\kappa}{2} > \frac{(n+2) + k - 2}{2} = \frac{n+k}{2},
\]
that is, for $\sigma > \frac{1}{2} + \frac{n}{4}$ 
(since $\kappa = k + \frac{n-2}{2}$).
In particular if $k>2$, 
then we can put $\sigma=\frac{\kappa}{2}$ in the summation.
This concludes the proof, since
$$
{}_2F_1\bigl[1,\kappa; \kappa;~ 1+Q(\gamma_Z)/Q(\gamma_{Z^\perp})\bigr]
=-Q(\gamma_{Z^\perp})/Q(\gamma_Z)=\frac{Q(\gamma_{Z^\perp})\eta(z)}
{\mu[\gamma,z]\overline{\mu[\gamma,z]}}
$$
for $z$ outside the singular planes.
\end{proof}
We are interested in the cases $2\le l\le k$.
By a similar computation we obtain
\begin{proposition}\label{prop:lift-poincare-higher} Assume that $k>2$ and 
$z\in\mathfrak{Z}_n\setminus Z(\beta,m)$. 
For $\sigma=\operatorname{Re}(s)>\frac12+\frac{n}{4}$, we have
$$
\begin{aligned}
&\int^{reg}_{\mathcal F}
\bigl\langle\Theta^{k-l,l}_{L^-}(\tau,z;a), f^l_{\beta,m}(\tau,\sigma)
\bigr\rangle_{L^-}
v^{2l-\kappa}d\mu(\tau)\\
=&~\frac{2\Gamma(\sigma+\frac\kappa2) m^{\frac{\kappa}{2}-l+\sigma}}
{\Gamma(2\sigma)(4\pi)^l}
\sum_{\substack{\gamma\in L+\beta\\ Q(\gamma)=m>0}}
\frac{(\lambda[\gamma,z]a)^{k-l}}
{Q(\gamma_{Z^\perp})^{\sigma+\frac\kappa2}}
\frac{\overline{\mu[\gamma,z]}^l}{\eta(z)^l}
{}_2F_1\left(\sigma+\frac\kappa2,\sigma-\frac\kappa2+l;2\sigma;
\frac{m}{Q(\gamma_{Z^\perp})}\right).
\end{aligned} 
$$
For $\sigma=\frac\kappa2$, the right-hand side becomes
$$
\frac{2}{(4\pi)^l}\sum_{\substack{\gamma\in L+\beta\\ Q(\gamma)=m>0}}
\frac{(\lambda[\gamma,z]a)^{k-l}}
{\mu[\gamma,z]^l}
\left(\frac{m}{Q(\gamma_{Z^\perp})}\right)^{\kappa-l}.
$$
\end{proposition}

\begin{proof}
First consider $s = \sigma > 1$. For every $1 \le l \le k$ and $\beta \in L'/L$, the theta component $\theta^{k-l,l}_{L+\beta}(\tau,z;a)$ decays exponentially as $v \to \infty$ (since $\lambda[0,z]a = 0$ for $l < k$, while the $\gamma = 0$ term vanishes identically for $l = k$ due to $\mu[0,z] = 0$). Hence, as in \eqref{k-1,1estimate}, we have
\[
\left|\theta^{k-l,l}_{L+\beta}(\tau,z;a)\right| = O\!\left(v^{\frac{\kappa-2l}{2}}\right), \qquad v \to 0.
\]
Combined with $M_{-\frac{2l-\kappa}{2},\sigma-\frac{1}{2}}(4\pi mv) = O(v^{\sigma})$ as $v \to 0$, the integrand obtained by unfolding behaves as $O(v^{\sigma-2})$ as $v \to 0$. Unfolding the integral and evaluating the $u$- and $v$-integrals via \cite[p.~215, (11)]{EMOT54} in the exact same way as in the proof of Proposition~\ref{prop:lift-poincare} then justifies the unfolding for $\sigma > 1$ and yields the first identity.

As in the proof of Proposition~\ref{prop:lift-poincare}, 
on any compact subset $\mathcal{K}$ of $\mathfrak{Z}_n \setminus Z(\beta,m)$, 
there exists $\delta_{\mathcal{K}} > 0$ 
such that $0 < m/Q(\gamma_{Z^\perp}) < 1 - \delta_{\mathcal{K}}$ for all $\gamma \in L+\beta$ with $Q(\gamma) = m$, 
so the hypergeometric factor is uniformly bounded on $\mathcal{K}$. 
Since $(\lambda[\gamma,z]a)^{k-l}\overline{\mu[\gamma,z]}^l$ 
is homogeneous of degree $k$ in $\gamma$, 
the counting argument from \cite[Proposition~5.4]{Sh78} 
(as applied in Proposition~\ref{prop:lift-poincare}) 
shows that the series converges locally uniformly in $z$ for 
$\sigma > \frac{1}{2} + \frac{n}{4}$. 
Since $\frac{\kappa}{2} = \frac{k}{2} + \frac{n-2}{4} > 
\frac{1}{2} + \frac{n}{4}$ for $k > 2$, 
we may set $\sigma = \frac{\kappa}{2}$. 
Using ${}_2F_1\bigl[\kappa, l; \kappa; 1 + Q(\gamma_Z)/Q(\gamma_{Z^\perp})\bigr] = (-Q(\gamma_{Z^\perp})/Q(\gamma_Z))^l = 
\bigl(Q(\gamma_{Z^\perp})\eta(z)/|\mu[\gamma,z]|^2\bigr)^l$ 
then gives the second formula.
\end{proof}

\noindent
{\bf Remark 4.3.}
(i) The harmonic point for 
$f^l_{\beta,m}(\tau,\sigma)$ is $\sigma=1-l+\frac\kappa2$,
which is less than $\frac{\kappa}{2}$
when $2\le l\le k$.

\noindent
(ii) From Proposition~\ref{prop:theta-derivatives}, for $2\le l\le k$,
$\sigma=\operatorname{Re}(s) > 1$, and $z\notin Z(\beta,m)$, we find
\begin{equation}\label{intbyparts}
\begin{aligned}
& \bigl\langle\bigl[E_z^l\Theta^{k-l,l}_{L^-}
(\tau,z;a)\bigr]\zeta_a^l, f_{\beta,m}^l(\tau,s)
\bigr\rangle^{\mathrm{reg}}_{2l-\kappa}
=~\bigl\langle R_{-\kappa,\tau}^{(l)} \bigl(v^\kappa\overline{\Theta^{k,0}_L
(\tau,z;a)}\bigr), f_{\beta,m}^l(\tau,s)\bigr\rangle^{\mathrm{reg}}_{2l-\kappa}\\
&= ~(2i)^{l-1}\bigl\langle R_{-\kappa,\tau}
\bigl(v^\kappa\overline{\Theta^{k,0}_L(\tau,z;a)}\bigr), 
\varepsilon^{l-1} f_{\beta,m}^l(\tau,s)
\bigr\rangle^{\mathrm{reg}}_{2-\kappa} \\
&=~\frac{P_{l-1}(s)}{(4\pi m)^{l-1}}\bigl\langle 
R_{-\kappa,\tau}\bigl(v^\kappa\overline{\Theta^{k,0}_{L}(\tau,z;a)}\bigr), 
f_{\beta,m}(\tau,s)\bigr\rangle^{\mathrm{reg}}_{2-\kappa},
\end{aligned}
\end{equation}
where $\varepsilon f=-v^2\frac{\partial f}{\partial \overline\tau}$, and
\[
P_{l-1}(s)=\left(s+\frac{\kappa-2l}{2}\right)\left(s+\frac{\kappa-2l+2}{2}\right)
\cdots\left(s+\frac{\kappa-4}{2}\right)
\]
is a polynomial in $s$ of degree $l-1$.
For the second equality, notice that since $\langle\cdot,\cdot\rangle_{L^-}$
is antilinear in the second argument, for smooth functions $G$, $H$ of weights $\nu$ and $\nu+2$ we have
\[
\langle R_{\nu,\tau}G,H\rangle_{L^-}v^{\nu+2}\frac{dudv}{v^2}
=2iv^2\frac{\partial}{\partial \tau}(\langle G,H\rangle_{L^-}v^{\nu})\frac{dudv}{v^2}+2i\langle G,\varepsilon H\rangle_{L^-}v^\nu\frac{dudv}{v^2},
\]
and $2i\frac{\partial}{\partial\tau}(\langle G,H\rangle_{L^-}v^{\nu})dudv=
-d(\langle G,H\rangle_{L^-}v^{\nu}d\overline{\tau})$.
Iterating this identity $l-1$ times on the truncated fundamental domain 
$\mathcal{F}_T$ and applying Stokes' theorem leaves only 
boundary integrals along
$\tau=u+iT$ ($0\le u\le 1$), as the contributions from the vertical sides 
and the lower circular arc cancel by $\mathrm{Mp}_2(\mathbb{Z})$-invariance 
(cf.\ \cite[Section~2.2]{Br02}).
For $\operatorname{Re}(s)>1$ and $z$ outside the singular divisors,
expanding $f_{\beta,m}^l(\tau,s)$ into a Fourier series
and integrating over $u\in[0,1]$, the $\gamma=0$ term vanishes
identically since $\lambda[0,z]a=0$.
For $\gamma\neq 0$, as in the proof of Proposition~\ref{prop:lift-poincare}, the leading $\mathbf{e}(-mu)$ term selects $Q(\gamma)=m>0$ and decays exponentially as $T\to\infty$ since $Q_{Z^\perp}(\gamma)-m=2Q_-(\gamma_Z)=2|\mu[\gamma,z]|^2/\eta(z)>0$; the constant terms select $Q(\gamma)=0$ ($\gamma\neq 0$), which also decay exponentially as $T\to\infty$ because the majorant $Q_{Z^\perp}(\gamma)$ is positive definite; and the remaining terms with $Q(\gamma)<0$ decay exponentially as $T\to\infty$ by the asymptotic behavior of the $W$-Whittaker function.
For the last identity in \eqref{intbyparts} we use the standard differential 
recurrence relation for the $M$-Whittaker function
\(\left(\frac12+\beta+\alpha\right)M_{\alpha+1,\beta}(z)
=zM'_{\alpha,\beta}(z)+\left(\alpha-\frac{z}{2}\right)M_{\alpha,\beta}(z)\)
(see \cite[p.~302]{MOS66}), which yields
\[
\varepsilon f_{\beta, m}^{l}(\tau, s) = -\frac{i}{8\pi m}\left(s + \frac{\kappa - 2l}{2}\right) f_{\beta, m}^{l-1}(\tau, s). 
\]
In particular, since $\frac{\kappa}{2} > 1$ for $k > 2$ and $n > 2$ 
(and $P_{l-1}\!\bigl(\frac{\kappa}{2}\bigr) \neq 0$), 
we may specialize \eqref{intbyparts} directly to $s = \frac{\kappa}{2}$.

\section{Primitives of square-integrable lifts}

\subsection{The square-integrable lifts}\label{subsec:square-integrable-lifts}
For a holomorphic cusp form $g(\tau) \in S_{\kappa, L}$ with $k > 2$ and $\kappa = k + \frac{n-2}{2}$, the vector-valued theta lift
\begin{equation}\label{eq:cohom-lift-def}
\Phi^{k, 0}(g, z; a) := \int_{\mathcal{F}} \left\langle \Theta_{L}^{k, 0}(\tau, z; a), \, g(\tau) \right\rangle_{L} v^{\kappa} \, d\mu(\tau)
\end{equation}
is square-integrable (though in general non-cuspidal) on $\Gamma_{L}\backslash\mathfrak{Z}_{n}$, \cite{MS24}. 
Using the regularized lift $\Phi^{k-1, 1}(f, z; a)$ of 
\eqref{k-1,1regularizedint}, 
we construct an explicit automorphic primitive of $\Phi^{k, 0}(g, z; a)$ 
under the differential operator $[E_{z}(\cdot)]{\zeta_{a}}$ as follows.

\begin{theorem}\label{thm:first-primitive}
Let $f(\tau) \in H_{2-\kappa, L^{-}}^{+}$ be a harmonic weak Maass form with $k > 2$ and $\kappa = k + \frac{n-2}{2}$, so that $\xi_{2-\kappa, \tau} f \in S_{\kappa, L}$. Away from the locally finite union of singular divisors determined by the principal part of $f$, the regularized lift $\Phi^{k-1, 1}(f, z; a)$ is real-analytic in $z$ and satisfies
\begin{equation}\label{eq:first-primitive}
\left[ E_{z}\Phi^{k-1, 1}(f, z; a) \right]{\zeta_{a}}
= -\Phi^{k, 0}\!\left(\xi_{2-\kappa, \tau} f, z; a\right)
= -\int_{\mathcal{F}} \left\langle \Theta_{L}^{k, 0}(\tau, z; a), \, \xi_{2-\kappa, \tau} f(\tau) \right\rangle_{L} v^{\kappa} \, d\mu(\tau).
\end{equation}
In particular, $\Phi^{k-1, 1}(f, z; a)$ serves as a first-order automorphic primitive of the square-integrable theta lift $\Phi^{k, 0}(\xi_{2-\kappa, \tau} f, z; a)$.
\end{theorem}
\begin{proof}
Since $k > 2$ implies $\lambda[0, z]a = 0$, the $\gamma = 0$ term of $\Theta_{L^{-}}^{k-1, 1}(\tau, z; a)$ vanishes identically, so $\Theta_{L^{-}}^{k-1, 1}(\tau, z; a)$ decays exponentially as $v \to \infty$. Consequently, after integrating over $u \in [0, 1]$, the pairing with the constant term and the exponentially decaying Fourier components of $f$ is integrable, while the pairing with the principal-part terms ($m > 0$, selecting $Q(\gamma) = m$) decays exponentially as $T \to \infty$ away from the locally finite union of singular divisors $\{z \in \mathfrak{Z}_{n} \mid \mu[\gamma, z] = 0\}$ because $Q_{Z^{\perp}}(\gamma) - m = 2|\mu[\gamma, z]|^{2}/\eta(z) > 0$; thus the regularized integral $\Phi^{k-1, 1}(f, z; a)$ converges directly. Moreover, since $f$ is a finite linear combination of the Maass--Poincar\'e series $f_{\beta, m}$, Proposition~\ref{prop:lift-poincare} shows that $\Phi^{k-1, 1}(f, z; a)$ is real-analytic away from these singular divisors.

By Proposition~\ref{prop:orthogonal-symplectic} and Lemma~\ref{lem:theta-convergence}, the differentiated theta series $\left[ E_{z}\Theta_{L^{-}}^{k-1, 1}(\tau, z; a) \right]{\zeta_{a}}$ enjoys the exact same structural properties as $\Theta_{L^{-}}^{k-1, 1}(\tau, z; a)$---namely, vanishing $\gamma = 0$ term and uniform Gaussian decay bounds on compact subsets of $\mathfrak{Z}_{n}$. Hence its regularized pairing with $f$ (including the principal-part contributions) likewise converges locally uniformly in $z$ as $T \to \infty$ away from the singular divisors, justifying differentiation under the regularized integral sign. Applying Proposition~\ref{prop:theta-derivatives} (with $l = 1$), we obtain
\begin{align*}
\left[ E_{z}\Phi^{k-1, 1}(f, z; a) \right]{\zeta_{a}}
&= \int_{\mathcal{F}}^{\mathrm{reg}} \left\langle \left[ E_{z}\Theta_{L^{-}}^{k-1, 1}(\tau, z; a) \right]{\zeta_{a}}, \, f(\tau) \right\rangle_{L^{-}} v^{2-\kappa} \, d\mu(\tau) \\
&= \int_{\mathcal{F}}^{\mathrm{reg}} \left\langle \xi_{\kappa, \tau}\Theta_{L}^{k, 0}(\tau, z; a), \, f(\tau) \right\rangle_{L^{-}} v^{2-\kappa} \, d\mu(\tau).
\end{align*}
To evaluate the last integral, consider the $(0, 1)$-form
\[
\omega := \left(\overline{\Theta_{L}^{k, 0}(\tau, z; a)}, \, \overline{f(\tau)}\right) d\overline{\tau}
\]
on $\mathbb{H}$, where $(\,,\,)$ is the $\C$-bilinear pairing on $\C[L'/L]$ introduced in Section~\ref{subsec:symplectic-derivatives}.
Since $\xi_{\nu, \tau} g = 2iv^{\nu}\overline{\frac{\partial g}{\partial \overline{\tau}}}$ and $d\tau \wedge d\overline{\tau} = -2i\,du \wedge dv$, taking the exterior derivative yields
\[
d\omega = -\left( \left\langle \xi_{\kappa, \tau}\Theta_{L}^{k, 0}(\tau, z; a), \, f(\tau) \right\rangle_{L^{-}} v^{2-\kappa} + \left\langle \Theta_{L}^{k, 0}(\tau, z; a), \, \xi_{2-\kappa, \tau} f(\tau) \right\rangle_{L} v^{\kappa} \right) d\mu(\tau).
\]
Applying Stokes' theorem to $\int_{\mathcal{F}_{T}} d\omega$ on the truncated fundamental domain $\mathcal{F}_{T} = \{\tau \in \mathcal{F} \mid \mathrm{Im}(\tau) \le T\}$ and noting that $\omega$ is $\mathrm{Mp}_{2}(\Z)$-invariant (so the contributions from the vertical sides and the lower circular arc of $\partial\mathcal{F}_{T}$ cancel), we obtain
\[
\begin{aligned}
&\int_{\mathcal{F}}^{\mathrm{reg}} \left\langle \xi_{\kappa, \tau}\Theta_{L}^{k, 0}(\tau, z; a), \, f(\tau) \right\rangle_{L^{-}} v^{2-\kappa} \, d\mu(\tau)\\
=& -\int_{\mathcal{F}} \left\langle \Theta_{L}^{k, 0}(\tau, z; a), \, \xi_{2-\kappa, \tau} f(\tau) \right\rangle_{L} v^{\kappa} \, d\mu(\tau)
+ \lim_{T \to \infty} \int_{0}^{1} \left(\overline{\Theta_{L}^{k, 0}(u + iT, z; a)}, \, \overline{f(u + iT)}\right) du.
\end{aligned}
\]

Since \(\lambda[0, z]a = 0\), the \(\gamma = 0\) term of \(\Theta _{L}^{k,0}\) vanishes identically. For \(\gamma \neq 0\), integrating over \(u \in [0, 1]\) pairs the Fourier exponents of \(\overline{\Theta _{L}^{k,0}(u+iT,z;a)}\) with those of \(\overline{f(u+iT)}\): the principal part terms (\(m > 0\), selecting \(Q(\gamma) = m\)) yield factors of \(T \exp(-4\pi T Q_{-}(\gamma_{Z}))\) with \(Q_{-}(\gamma_{Z}) = \vert{}\mu[\gamma, z]\vert{}^{2}/\eta(z) > 0\) away from the singular divisors, while the constant terms (\(Q(\gamma) = 0\), \(\gamma \neq 0\)) and the remaining holomorphic and non-holomorphic Fourier components decay exponentially as \(T \to \infty\) by the same argument as in Remark~4.3~(ii) (using the positive definiteness of \(Q_{Z^{\perp }}\) and the exponential decay of the incomplete gamma function, as \(\xi_{2-\kappa, \tau} f \in S_{\kappa, L}\) is cuspidal). Hence the boundary integral vanishes as \(T \to \infty\), yielding \eqref{eq:first-primitive}.
\end{proof}

\subsection{Relation with \cite{Br02}: the case of $k=2$}
We put $k=2$, hence $\kappa=1+\frac{n}{2}$, 
in Proposition~\ref{prop:orthogonal-symplectic}.
\begin{lemma}\label{lem:k2-derivative} We have that
$$
\begin{aligned}
&\bigl[Dv^\frac{n}{2}\be\bigl(\tau Q_-(x_Z)
+\overline{\tau} Q_-(x_{Z^\perp})\bigr)\bigr](a)\\
=&-4\pi v^{1+\frac{n}{2}}\bigl(\lambda[x,z]a\bigr)
\cdot\overline{\mu[x,z]}\eta(z)^{-1}
\be\bigl(\tau Q_-(x_Z)+\overline{\tau} Q_-(x_{Z^\perp})\bigr).
\end{aligned}
$$
\end{lemma}
\begin{proof}
The left-hand side equals $v^{\frac{n}{2}}[D\mathbf{e}(\overline{\tau}Q_-(x))\exp(-4\pi v Q_-(x_Z))](a)$. Since $\overline{\mu[x,z]}$ is anti-holomorphic in $z$, the definition \eqref{eq:2ndhodge} of $q(z)$ yields $(D(\mu[x,z]\eta(z)^{-1}))(a) = \eta(z)^{-1}(\lambda[x,z]a)$. Writing $Q_-(x_Z) = (\mu[x,z]\eta(z)^{-1})\overline{\mu[x,z]}$, we obtain $(DQ_-(x_Z))(a) = \overline{\mu[x,z]}\eta(z)^{-1}(\lambda[x,z]a)$, which gives the desired formula.
\end{proof}

Define
\begin{equation}\label{eq:theta00}
\Theta^{0,0}_{L^-}(\tau,z)=
\sum_{\beta\in L'/L} \theta^{0,0}_{L+\beta}(\tau,z)\mathfrak{e}_\beta
\ \hbox{ with }\
\theta^{0,0}_{L+\beta}=
v^{\frac{n}{2}}\sum_{\gamma\in L+\beta}
\be\bigl(\tau Q_-(\gamma_Z)+\overline{\tau} Q_-(\gamma_{Z^\perp})\bigr),
\end{equation}
which satisfies
$$
\Theta^{0,0}_{L^-}(\tau, \alpha z)=\Theta^{0,0}_{L^-}(\tau,z),\quad 
\alpha\in \varGamma_L, \ \ \hbox{ and }
$$
$$
\Theta^{0,0}_{L^-}(M\tau,z)=\phi(\tau)^{2-n}\rho_{L^-}(M,\phi)
\Theta^{0,0}_{L^-}(\tau,z),\quad (M,\phi)\in \Mp_2(\Z).
$$
We also find that
\begin{equation}\label{eq:k2-theta-bound}
|\theta^{0,0}_{L+\beta}(\tau,z)|=O(v^{-1}),\quad v\to 0,
\end{equation}
for every $\beta \in L'/L$, see \cite[p.~54, Lemma~2.13]{Br02}. 
For $g(\tau) \in \mathcal{A}_{1 - \frac{n}{2}, L^{-}}^{!}$, 
we define the regularized scalar theta lift by
\begin{equation}\label{eq:scalar-lift-def}
\Phi^{0, 0}(g, z) := \int_{\mathcal{F}}^{\mathrm{reg}} 
\left\langle \Theta_{L^{-}}^{0, 0}(\tau, z), \, g(\tau) 
\right\rangle_{L^{-}} v^{1 - \frac{n}{2}} \, d\mu(\tau).
\end{equation}
When $g \in H_{1 - \frac{n}{2}, L^{-}}^{+}$, 
this regularized lift was precisely analyzed in \cite[Theorem~3.9]{Br02}.

Lemma \ref{lem:k2-derivative} and Propositions \ref{prop:orthogonal-symplectic}
and \ref{prop:theta-derivatives} yield the following 
conclusion. 
\begin{corollary}\label{cor:k2-theta} 
When $k=2$, and hence $\kappa=1+\frac{n}{2}$, we have
$$
\bigl[E_z\bigl[D\Theta^{0,0}_{L^-}(\tau,z)\bigr](a)\bigr]\zeta_a
=-4\pi\bigl[E_z\Theta^{1,1}_{L^-}(\tau,z;a)\bigr]\zeta_a=
-4\pi\xi_{1+\frac{n}{2},\tau}\Theta^{2,0}_L(\tau,z; a).
$$
\end{corollary} 
The $E_zD$-derivative of the regularized lift $\Phi^{0,0}(f_{\beta,m},z)$ of 
$f_{\beta,m}(\tau)\in H^+_{1-\frac{n}{2},L^-}$ by 
$\Theta^{0,0}_{L^-}(\tau,z)$ is related to 
``$\partial\overline{\partial}\xi_{\beta,m}^L(Z)$'' 
in \cite{Br02}, Theorem 5.3, see also \cite{BF04} Theorems 6.1 and 7.3.
We note that the $E_zD$-derivative of $\Phi^{0,0}(f_{\beta,m},z)$ 
equals the $E_z$-derivative of
$\Phi^{1,1}(f_{\beta,m},z;a)$.
Also the regularized lift $\Phi^{0,0}(f,z)$ of a weakly holomorphic 
modular form $f(\tau)\in M^!_{1-\frac{n}{2}, L^-}
(\subset H^+_{1-\frac{n}{2}, L^-})$ by $\Theta^{0,0}_{L^-}(\tau,z)$
was precisely analyzed in \cite{Br02}, Definitions 3.11 and 3.14 and 
Theorem 3.16.

\subsection{General weights $k \ge 2$}\label{subsec:general-k}

Following \cite[(1.11)--(1.13) and Section~3]{Sh86}, let $\lambda^{[e]}$ denote the irreducible representation of $\mathfrak{K} = \mathrm{SO}(n, \mathbb{C}) \times \mathrm{GL}_{1}(\mathbb{C})$ (with trivial $\mathrm{GL}_{1}(\mathbb{C})$-action) realized on the space of homogeneous harmonic polynomials of degree $e$ on $T = \mathbb{C}_{1}^{n}$ via $[\lambda^{[e]}(a, b)h](u) = h(a^{-1}u)$, and let $D_{\lambda^{[e]}}$ be the associated covariant holomorphic differential operator of \cite[(1.17b) and (3.8), pp.~354, 361]{Sh86}. 
Lemma~\ref{lem:k2-derivative} and Corollary~\ref{cor:k2-theta} 
then generalize for general $k \ge 2$ and $\kappa = k + \frac{n-2}{2}$
as follows.

\begin{proposition}\label{prop:general-k-derivative}
Under the setting of Lemma~\ref{lem:shimura-diff}, we have
\begin{equation}\label{eq:general-k-diff}
\begin{aligned}
&\left[ D_{\lambda^{[k-2]}} \!\left( v^{\kappa - 1} (\lambda[x, z]a)^{k-2} \be\!\left(\tau Q_{-}(x_{Z}) + \overline{\tau} Q_{-}(x_{Z^{\perp}})\right) \right) \right](a)\\
&= -4\pi v^{\kappa} (\lambda[x, z]a)^{k-1} \overline{\mu[x, z]}\eta(z)^{-1} \be\!\left(\tau Q_{-}(x_{Z}) + \overline{\tau} Q_{-}(x_{Z^{\perp}})\right).
\end{aligned}
\end{equation}
Consequently, setting
\[
\Theta_{L^{-}}^{k-2, 0}(\tau, z; a) := v^{\kappa - 1} \sum_{\beta \in L'/L} \sum_{\gamma \in L+\beta} (\lambda[\gamma, z]a)^{k-2} \be\!\left(\tau Q_{-}(\gamma_{Z}) + \overline{\tau} Q_{-}(\gamma_{Z^{\perp}})\right) \mathfrak{e}_{\beta},
\]
we obtain
\[
\left[ E_{z} \left[ D_{\lambda^{[k-2]}} 
\Theta_{L^{-}}^{k-2, 0}(\tau, z; a) \right](a) \right]{\zeta_{a}}
= -4\pi \left[ E_{z} \Theta_{L^{-}}^{k-1, 1}(\tau, z; a) \right]{\zeta_{a}}
= -4\pi \xi_{\kappa, \tau} \Theta_{L}^{k, 0}(\tau, z; a).
\]
\end{proposition}

\begin{proof}
For $k=2$, Lemma~\ref{lem:k2-derivative} and 
Corollary~\ref{cor:k2-theta} give the assertions.
Assume now that $k>2$.
By \cite[(3.7) and (3.8), p.~361]{Sh86} with $r=r(z)$, 
the left-hand side of \eqref{eq:general-k-diff} expands as
\begin{equation}\label{eq:general-k-step1}
\begin{aligned}
&\left[ D \!\left( v^{\kappa - 1} (\lambda[x, z]a)^{k-2} \be\!\left(\tau Q_{-}(x_{Z}) + \overline{\tau} Q_{-}(x_{Z^{\perp}})\right) \right) \right](a) \\
&\quad - (k - 2) v^{\kappa - 1} (\lambda[x, z]a)^{k-3} \left(\lambda[x, z](r\,{}^{t}a - a\,{}^{t}r)a\right) \be\!\left(\tau Q_{-}(x_{Z}) + \overline{\tau} Q_{-}(x_{Z^{\perp}})\right).
\end{aligned}
\end{equation}
Applying the Leibniz rule to the first term of \eqref{eq:general-k-step1} gives
\begin{equation}\label{eq:general-k-step2}
\begin{aligned}
&v^{\kappa - 1} (k - 2) (\lambda[x, z]a)^{k-3} \left[ D(\lambda[x, z]a) \right](a) \be\!\left(\tau Q_{-}(x_{Z}) + \overline{\tau} Q_{-}(x_{Z^{\perp}})\right) \\
&\quad - 4\pi v^{\kappa} (\lambda[x, z]a)^{k-1} \overline{\mu[x, z]}\eta(z)^{-1} \be\!\left(\tau Q_{-}(x_{Z}) + \overline{\tau} Q_{-}(x_{Z^{\perp}})\right).
\end{aligned}
\end{equation}
To compare the two terms proportional to $k - 2$, write ${}^{t}\lambda[x, z] = -\alpha - \beta r$ as in \eqref{eq:lambda-mu-r}, where $\alpha = tz - c$ and $\beta = {}^{t}cz - t\frac{{}^{t}zz}{2} - s$ are holomorphic in $z$. Note that $[D({}^{t}\alpha a)](a) = t\,{}^{t}aa = 0$ and $[D\beta](a) = ({}^{t}c - t\,{}^{t}z)a = -{}^{t}\alpha a$ since ${}^{t}aa = 0$. Combining these with $[Dr](a) = \left(\frac{{}^{t}rr}{2}\right)a - ({}^{t}ra)r$ (see \cite[(2.5), p.~357]{Sh86}) and ${}^{t}aa = 0$, we obtain
\begin{align*}
\left[ D(\lambda[x, z]a) \right](a)
&= -[D({}^{t}\alpha a)](a) - [D\beta](a)({}^{t}ra) - \beta\,{}^{t}a[Dr](a) \\
&= ({}^{t}ra)({}^{t}\alpha a) + \beta({}^{t}ra)^{2} \\
&= -({}^{t}ra)(\lambda[x, z]a)
= \lambda[x, z](r\,{}^{t}a - a\,{}^{t}r)a.
\end{align*}
Substituting this identity into \eqref{eq:general-k-step1} and \eqref{eq:general-k-step2}, the terms involving $k - 2$ cancel out, yielding \eqref{eq:general-k-diff}. 
Since the series defining $\Theta^{k-2,0}_{L^-}(\tau, z; a)$ admits 
termwise differentiation
of arbitrary order on $\mathbb{H} \times \mathfrak{Z}_n$ by 
Lemma~\ref{lem:theta-convergence},
applying $[E_z[D_{\lambda^{[k-2]}}(\cdot)](a)]{\zeta_a}$ 
term by term to $\Theta^{k-2,0}_{L^-}(\tau, z; a)$
and invoking Proposition~\ref{prop:theta-derivatives} (with $l = 1$) 
proves the second assertion.
\end{proof}

Note that $\Theta_{L^{-}}^{k-2, 0}(\tau, z; a)$ satisfies the transformation laws
\begin{align*}
\Theta_{L^{-}}^{k-2, 0}(\tau, \alpha z; a) &= \Theta_{L^{-}}^{k-2, 0}(\tau, z; {}^{t}\lambda(\alpha, z)a), \qquad \alpha \in \varGamma_{L}, \\
\Theta_{L^{-}}^{k-2, 0}(M\tau, z; a) &= \phi(\tau)^{4 - 2\kappa} \rho_{L^{-}}(M, \phi) \Theta_{L^{-}}^{k-2, 0}(\tau, z; a), \qquad (M, \phi) \in \mathrm{Mp}_{2}(\Z),
\end{align*}
and exhibits the boundary bound
\begin{equation}\label{eq:theta-k20-bound}
\left|\theta_{L+\beta}^{k-2, 0}(\tau, z; a)\right| = O\!\left(v^{\frac{\kappa - 2}{2}}\right), \qquad v \to 0,
\end{equation}
for every $\beta \in L'/L$ whenever $k > 2$. 
In addition to the $E_{z}$-derivatives of $\Phi^{k-1, 1}(f, z; a)$ 
for harmonic weak Maass forms $f \in H_{2-\kappa, L^{-}}^{+}$ 
studied in Section~\ref{subsec:square-integrable-lifts}, 
we now examine the regularized lift 
associated with $\Theta_{L^{-}}^{k-2, 0}(\tau, z; a)$.
\subsection{The regularized lift of Poincar\'e series}\label{subsec:lift-poincare-k20}
For $m \in \Z_{>0}$, $\beta \in L'/L$, and $s \in \C$, consider the regularized integral
\begin{equation}\label{eq:lift-k20-def}
\int_{\mathcal{F}}^{\mathrm{reg}} \left\langle \Theta_{L^{-}}^{k-2, 0}(\tau, z; a), \, f_{\beta, m}(\tau, s) \right\rangle_{L^{-}} v^{2-\kappa} \, d\mu(\tau),
\end{equation}
and denote its value at $s = \frac{\kappa}{2}$ (when convergent) by $\Phi^{k-2, 0}(f_{\beta, m}, z; a)$.
\begin{proposition}\label{prop:lift-k20}
\begin{enumerate}
\item[(i)] For $\sigma = \mathrm{Re}(s) > \frac{1}{2} + \frac{n}{4}$, the series
\begin{equation}\label{eq:lift-k20-series}
\begin{aligned}
 &\frac{2\Gamma\!\left(\sigma + \frac{\kappa}{2} - 1\right)}{\Gamma(2\sigma)}
\sum_{\substack{\gamma \in L+\beta \\ Q(\gamma)=m}} 
(\lambda[\gamma, z]a)^{k-2} \\
&\qquad\times
\left(\frac{m}{Q(\gamma_{Z^{\perp}})}\right)^{\sigma + \frac{\kappa}{2} - 1}
{}_{2}F_{1}\!\left[\sigma - \frac{\kappa}{2} + 1, \, 
\sigma + \frac{\kappa}{2} - 1; \, 2\sigma; \, 
\frac{m}{Q(\gamma_{Z^{\perp}})}\right]
\end{aligned}
\end{equation}
converges locally uniformly on $\mathfrak{Z}_{n} \setminus Z(\beta, m)$. More precisely, for every compact subset $\mathcal{K}_{0} \subset \mathfrak{Z}_{n}$, only finitely many terms in \eqref{eq:lift-k20-series} have $\{z \in \mathfrak{Z}_{n} \mid \mu[\gamma, z] = 0\} \cap \mathcal{K}_{0} \neq \emptyset$ (each exhibiting at most a logarithmic singularity along $\{z \mid \mu[\gamma, z] = 0\}$), and the sum over all remaining terms converges uniformly on $\mathcal{K}_{0}$.
\item[(ii)] For $z \in \mathfrak{Z}_{n} \setminus Z(\beta, m)$, the regularized integral \eqref{eq:lift-k20-def} is represented by \eqref{eq:lift-k20-series} for $s = \sigma > \frac{1}{2} + \frac{n}{4}$ when $k > 2$, and for $s = \sigma > 1 + \frac{1}{2} + \frac{n}{4}$ when $k = 2$. 
In the case $k = 2$, this agrees with \cite[Theorem~2.14]{Br02} (in signature $(2, n)$). 
Moreover, if $k > 2$, we may evaluate \eqref{eq:lift-k20-series} at $\sigma = \frac{\kappa}{2}$ to obtain
\[
\Phi^{k-2, 0}(f_{\beta, m}, z; a)
= \frac{2}{\kappa - 1} \sum_{\substack{\gamma \in L+\beta \\ Q(\gamma)=m}} (\lambda[\gamma, z]a)^{k-2}
\left(\frac{m}{Q(\gamma_{Z^{\perp}})}\right)^{\kappa - 1}
{}_{2}F_{1}\!\left[1, \, \kappa - 1; \, \kappa; \, 1 + \frac{Q(\gamma_{Z})}{Q(\gamma_{Z^{\perp}})}\right]
\]
for $z \in \mathfrak{Z}_{n} \setminus Z(\beta, m)$.
\end{enumerate}
\end{proposition}

\begin{proof}
In the hypergeometric function ${}_{2}F_{1}[a, b; c; w]$ appearing in 
\eqref{eq:lift-k20-series}, 
the parameters $a = \sigma - \frac{\kappa}{2} + 1$, $b = \sigma + \frac{\kappa}{2} - 1$, and $c = 2\sigma$ satisfy $c = a + b$. Consequently, as $w \to 1^{-}$, ${}_{2}F_{1}[a, b; c; w]$ has the logarithmic singularity
\[
{}_{2}F_{1}[a, b; a + b; w] = -\frac{\Gamma(a + b)}{\Gamma(a)\Gamma(b)} \log(1 - w) + O(1).
\]
Fix a compact subset $\mathcal{K}_{0} \subset \mathfrak{Z}_{n}$. For $\gamma \in L + \beta$ with $Q(\gamma) = m$, we have $Q(\gamma_{Z^{\perp}}) = m - Q(\gamma_{Z}) \ge m > 0$ and
\[
1 - \frac{m}{Q(\gamma_{Z^{\perp}})} = \frac{-Q(\gamma_{Z})}{Q(\gamma_{Z^{\perp}})} = \frac{|\mu[\gamma, z]|^{2}}{\eta(z)\,Q(\gamma_{Z^{\perp}})}.
\]
As in the proof of Proposition~\ref{prop:lift-poincare}, for any fixed $\varepsilon > 0$ the set
\(F_{\mathcal{K}_{0}, \varepsilon} := \{\gamma \in L + \beta \mid Q(\gamma) = m,\ \exists\, z \in \mathcal{K}_{0} \text{ with } Q(\gamma_{Z^{\perp}}) \le m + \varepsilon\}
\)
is finite, and in particular contains every $\gamma \in L + \beta$ with $Q(\gamma) = m$ whose divisor $\{z \in \mathfrak{Z}_{n} \mid \mu[\gamma, z] = 0\}$ intersects $\mathcal{K}_{0}$. 
For all $\gamma \notin F_{\mathcal{K}_{0}, \varepsilon}$ with 
$Q(\gamma) = m$ and all $z \in \mathcal{K}_{0}$, we have $Q(\gamma_{Z^{\perp}}) > m + \varepsilon$, so $0 < \frac{m}{Q(\gamma_{Z^{\perp}})} < \frac{m}{m + \varepsilon} < 1$, and hence the hypergeometric factor is uniformly bounded on $\mathcal{K}_{0}$. 
(Likewise, on any compact subset $\mathcal{K} \subset \mathfrak{Z}_{n} \setminus Z(\beta, m)$, the finitely many terms in $F_{\mathcal{K}, \varepsilon}$ satisfy $1 - \frac{m}{Q(\gamma_{Z^{\perp}})} \ge \delta_{\mathcal{K}} > 0$ and are therefore also uniformly bounded on $\mathcal{K}$.) 
Thus the locally uniform convergence of \eqref{eq:lift-k20-series} 
outside the finitely many divisors indexed by $F_{\mathcal{K}_0, \varepsilon}$ 
follows from that of
\[
\sum_{\substack{\gamma \in L+\beta \\ Q(\gamma)=m}} \frac{(\lambda[\gamma, z]a)^{k-2}}{\left(m + Q_{Z^\perp}(\gamma)\right)^{\sigma + \frac{\kappa}{2} - 1}},
\]
which holds for $\sigma + \frac{\kappa}{2} - 1 > \frac{(n+2) + (k-2) - 2}{2} = \frac{n+k-2}{2}$, i.e., $\sigma > \frac{1}{2} + \frac{n}{4}$, by the counting argument of \cite[Proposition~5.4]{Sh78} as in the proof of Proposition~\ref{prop:lift-poincare}. This proves (i).

For (ii), let $z \in \mathfrak{Z}_{n} \setminus Z(\beta, m)$. 
After unfolding, the integrand of the $v$-integral contains 
the factor $v^{\frac{\kappa-2}{2}} M_{\frac{\kappa-2}{2}, \sigma-\frac{1}{2}}(4\pi mv) v^{-\kappa} = O(v^{\sigma - \frac{\kappa}{2} - 1})$ as $v \to 0$ 
by \eqref{eq:whittaker-asymptotics}. 
Combined with the boundary estimates \eqref{eq:theta-k20-bound} 
(for $k > 2$) and \eqref{eq:k2-theta-bound} (for $k = 2$), 
the integrand behaves as $O(v^{\sigma - 2})$ as $v \to 0$ when $k > 2$, 
and as $O(v^{\sigma - \frac{\kappa}{2} - 2}) = O(v^{\sigma - \frac{n}{4} - \frac{5}{2}})$ when $k = 2$ (where $\kappa = 1 + \frac{n}{2}$). 
This justifies unfolding the integral \eqref{eq:lift-k20-def} 
for $\sigma > 1$ when $k > 2$, and for $\sigma > 1 + \frac{1}{2} + \frac{n}{4}$ when $k = 2$ (noting that for $Q(\gamma) = m$ and $z \notin Z(\beta, m)$, 
we have $Q_{Z^{\perp}}(\gamma) - m = 2|\mu[\gamma, z]|^{2}/\eta(z) > 0$, 
ensuring exponential decay as $v \to \infty$). 
Carrying out the $u$- and $v$-integrations via \cite[p.~215, (11)]{EMOT54} 
in the same manner as in the proof of Proposition~\ref{prop:lift-poincare} 
yields \eqref{eq:lift-k20-series}. 
Finally, when $k > 2$, we have $\frac{\kappa}{2} = \frac{k}{2} + \frac{n-2}{4} > 1 + \frac{n-2}{4} = \frac{1}{2} + \frac{n}{4}$, 
so we may set $\sigma = \frac{\kappa}{2}$ in \eqref{eq:lift-k20-series}.
\end{proof}

Assume now that $k > 2$. For any harmonic weak Maass form $f(\tau) \in H_{2-\kappa, L^{-}}^{+}$, we define its regularized theta lift by
\begin{equation}\label{eq:lift-k20-general-def}
\Phi^{k-2, 0}(f, z; a) := \int_{\mathcal{F}}^{\mathrm{reg}} \left\langle \Theta_{L^{-}}^{k-2, 0}(\tau, z; a), \, f(\tau) \right\rangle_{L^{-}} v^{2-\kappa} \, d\mu(\tau).
\end{equation}
Since $k > 2$ implies $\lambda[0, z]a = 0$, the $\gamma = 0$ term of $\Theta_{L^{-}}^{k-2, 0}(\tau, z; a)$ also vanishes identically; hence, by the exact same argument as in the proof of Theorem~\ref{thm:first-primitive} together with Proposition~\ref{prop:lift-k20}, the regularized integral \eqref{eq:lift-k20-general-def} converges directly and defines a real-analytic function of $z$ away from the locally finite union of singular divisors determined by the principal part of $f$. Combining Proposition~\ref{prop:general-k-derivative} and Theorem~\ref{thm:first-primitive} therefore yields the following second-order differential relation.
\begin{corollary}\label{cor:second-primitive}
Let $f(\tau) \in H_{2-\kappa, L^{-}}^{+}$ with $k > 2$ and $\kappa = k + \frac{n-2}{2}$. Away from the locally finite union of singular divisors determined by the principal part of $f$, we have
\begin{equation}\label{eq:second-primitive}
\left[ E_{z} \left[ D_{\lambda^{[k-2]}} \Phi^{k-2, 0}(f, z; a) \right](a) \right]{\zeta_{a}}
= -4\pi \left[ E_{z} \Phi^{k-1, 1}(f, z; a) \right]{\zeta_{a}}
= 4\pi \Phi^{k, 0}\!\left(\xi_{2-\kappa, \tau} f, z; a\right).
\end{equation}
In particular, $\Phi^{k-2, 0}(f, z; a)$ serves as a second-order automorphic primitive of $4\pi \Phi^{k, 0}(\xi_{2-\kappa, \tau} f, z; a)$ away from the singular divisors (and is annihilated by $[E_{z} D_{\lambda^{[k-2]}}(\cdot)(a)]{\zeta_{a}}$ when $f \in M_{2-\kappa, L^{-}}^{!}$).
\end{corollary}

\begin{proof}
By Proposition~\ref{prop:general-k-derivative}, Lemma~\ref{lem:theta-convergence}, and Remark~3.2, we have
\[
\left[ D_{\lambda^{[k-2]}} \Theta_{L^{-}}^{k-2, 0}(\tau, z; a) \right](a) = -4\pi \Theta_{L^{-}}^{k-1, 1}(\tau, z; a),
\]
which has vanishing $\gamma = 0$ term (since $\lambda[0, z]a = 0$) and satisfies uniform Gaussian decay bounds in $\gamma$ on compact subsets of $\mathfrak{Z}_{n}$. 
Consequently, as in the proof of Theorem~\ref{thm:first-primitive}, away from the locally finite union of singular divisors determined by the principal part of $f$, the truncated integrals $\int_{\mathcal{F}_{T}} \left\langle \left[ D_{\lambda^{[k-2]}} \Theta_{L^{-}}^{k-2, 0}(\tau, z; a) \right](a), \, f(\tau) \right\rangle_{L^{-}} v^{2-\kappa} \, d\mu(\tau)$ converge locally uniformly in $z$ as $T \to \infty$, justifying differentiation under the regularized integral sign and yielding
\[
\left[ D_{\lambda^{[k-2]}} \Phi^{k-2, 0}(f, z; a) \right](a) = -4\pi \Phi^{k-1, 1}(f, z; a).
\]
Applying $[E_{z}(\cdot)]{\zeta_{a}}$ to both sides and invoking Theorem~\ref{thm:first-primitive} then gives \eqref{eq:second-primitive}.
\end{proof}
\begin{remark}
The singularity behavior of the theta lifts contrasts sharply according to 
the scalar automorphy weight $\mu(\alpha, z)^{l}$. For $l \ge 1$ (Section~4), 
the regularized lifts $\Phi^{k-l, l}(f_{\beta, m}, z; a)$ ($1 \le l \le k$) 
acquire algebraic singularities of order $l$ along the special divisors 
$Z(\beta, m)$. 
By contrast, for $l = 0$ (Section~5), the theta lift 
$\Phi^{k, 0}(g, z; a)$ of a cusp form $g \in S_{\kappa, L}$ 
is smooth and square-integrable on 
$\Gamma_{L}\backslash\mathfrak{Z}_{n}$ (\cite{MS24}), 
while the regularized lift $\Phi^{k-2, 0}(f_{\beta, m}, z; a)$ ($k > 2$) 
exhibits at most logarithmic singularities along those divisors 
(Proposition~\ref{prop:lift-k20}). 
At the level of the hypergeometric factors ${}_{2}F_{1}[a, b; c; w]$, 
this reflects the balance index $c - a - b = -l$, 
which is independent of $s$ and $\kappa$ (zero-balanced for $l = 0$ 
and negative integer $-l$ for $l \ge 1$). 
Proposition~\ref{prop:general-k-derivative}, 
Theorem~\ref{thm:first-primitive}, and Corollary~\ref{cor:second-primitive} 
bridge these regimes at the level of theta lifts via $D_{\lambda^{[k-2]}}$ 
(raising $l$ from $0$ to $1$, and shifting $c - a - b$ from $0$ to $-1$) 
and $E_{z}$ (returning from $l = 1$ to $l = 0$).
\end{remark}

\section{Reduction of theta series}\label{sec:reduction}
As shown in Proposition~\ref{prop:general-k-derivative} and Corollary~\ref{cor:second-primitive}, the regularized theta lift associated with $\Theta_{L^{-}}^{k-2, 0}(\tau, z; a)$ constructs second-order automorphic primitives of square-integrable theta lifts and lies in the kernel of $[E_{z} D_{\lambda^{[k-2]}}(\cdot)(a)]{\zeta_{a}}$ when paired with weakly holomorphic modular forms $f \in M_{2-\kappa, L^{-}}^{!}$. To control the analytic behavior of these lifts (and more generally those weighted by arbitrary harmonic polynomials of degree $k - 2$ on $Z_{\C}^{\perp}$, defined in Section~\ref{subsec:K-reduction} below) near the boundary of $\Gamma_{L}\backslash\mathfrak{Z}_{n}$, we carry out in this section a complete cusp reduction along a primitive isotropic vector $\mathfrak{z} \in L$.

\subsection{The sublattice associated with an isotropic vector}\label{subsec:sublattice}
Take a primitive isotropic vector $\mathfrak{z} \in L$ and choose an element $\mathfrak{z}' \in L'$ such that $(\mathfrak{z}, \mathfrak{z}')_{-} = 1$. Define the sublattice
\[
K := L \cap \langle \mathfrak{z} \rangle^{\perp} \cap \langle \mathfrak{z}' \rangle^{\perp}
\]
of $L$, which has signature $(1+, (n-1)-)$ with respect to $(\,,\,)_{-}$. Correspondingly, we have the orthogonal decomposition
\begin{equation}\label{eq:V-K-decomp}
V = K_{\Q} \oplus \langle \mathfrak{z}, \mathfrak{z}' \rangle_{\Q},
\end{equation}
where $\langle \mathfrak{z}, \mathfrak{z}' \rangle_{\R}$ forms a hyperbolic plane in $V_{\R}$.

For each $z \in \mathfrak{Z}_{n}$, decompose $x = x_{Z^{\perp}} + x_{Z}$ for $x \in V_{\R}$ along $V_{\R} = Z^{\perp} \oplus Z$, and set
\[
\mathfrak{z}^{*} := \frac{\mathfrak{z}_{Z} - \mathfrak{z}_{Z^{\perp}}}{2\|\mathfrak{z}_{Z}\|^{2}},
\]
where $\|x\| := |(x, x)_{-}|^{1/2} = |(x, x)|^{1/2} > 0$ for $x \in V_{\R}$ 
with $Q(x) \neq 0$ (note that 
$\|\mathfrak{z}_{Z}\| = \|\mathfrak{z}_{Z^{\perp}}\|$ 
since $Q(\mathfrak{z}) = 0$). 
Then $Q_{-}(\mathfrak{z}^{*}) = 0$ and $(\mathfrak{z}, \mathfrak{z}^{*})_{-} = 1$, so that $\langle \mathfrak{z}, \mathfrak{z}^{*} \rangle_{\R} = \langle \mathfrak{z}_{Z} \rangle_{\R} \oplus \langle \mathfrak{z}_{Z^{\perp}} \rangle_{\R}$ is again a hyperbolic plane in $V_{\R}$. Setting $W := Z \cap \langle \mathfrak{z}_{Z} \rangle^{\perp}$ and $W^{\perp} := Z^{\perp} \cap \langle \mathfrak{z}_{Z^{\perp}} \rangle^{\perp}$, so that $W \oplus W^{\perp} = \langle \mathfrak{z}_{Z^{\perp}} \rangle^{\perp} \cap \langle \mathfrak{z}_{Z} \rangle^{\perp}$, we obtain the orthogonal decomposition
\begin{equation}\label{eq:VR-W-decomp}
V_{\R} = W \oplus W^{\perp} \oplus \langle \mathfrak{z}, \mathfrak{z}^{*} \rangle_{\R}
= W \oplus \langle \mathfrak{z}_{Z} \rangle_{\R} \oplus W^{\perp} \oplus \langle \mathfrak{z}_{Z^{\perp}} \rangle_{\R}.
\end{equation}
For $x \in V_{\R}$, let $x_{W}$ and $x_{W^{\perp}}$ denote the orthogonal projections of $x$ onto $W$ and $W^{\perp}$, respectively. Although \eqref{eq:VR-W-decomp} differs from the real form of \eqref{eq:V-K-decomp}, the map $x \mapsto x_{W} + x_{W^{\perp}}$ restricts to an isometric isomorphism 
$K_{\R} \simeq W \oplus W^{\perp}$.

\subsection{Reduction with respect to $K$}\label{subsec:K-reduction}
For any homogeneous polynomial $p$ on $V_{\C}$ of degree $k - 2$ depending only on $x_{Z^{\perp}} \in Z_{\C}^{\perp}$, we define the vector-valued theta series
\begin{equation}\label{eq:theta-k2-def}
\Theta_{L^{-}}^{[k-2]}(\tau, z; p) := 
\sum_{\beta \in L'/L} \theta_{L+\beta}^{[k-2]}(\tau, z; p)\mathfrak{e}_{\beta},
\end{equation}
where
\[
\theta_{L+\beta}^{[k-2]}(\tau, z; p) := v^{\kappa - 1} \sum_{\gamma \in L+\beta} \left[\exp\!\left(-\frac{\Delta}{8\pi v}\right)p\right](\gamma) \, \be\!\left(\tau Q_{-}(\gamma_{Z}) + \overline{\tau} Q_{-}(\gamma_{Z^{\perp}})\right).
\]
Here $\Delta$ is the Euclidean Laplacian on $V_{\R} = Z^{\perp} \oplus Z$ defined in Section~\ref{subsec:orth-deriv} (which restricts to $\Delta_{Z^{\perp}}$ on functions depending only on $x_{Z^{\perp}}$).
In particular, when $p(x) = (\lambda[x, z]a)^{k-2}$ with ${}^{t}aa = 0$ (which is harmonic on $Z_{\C}^{\perp}$ by \eqref{eq:hodge-decomposition}), $\Theta_{L^{-}}^{[k-2]}(\tau, z; p)$ coincides with $\Theta_{L^{-}}^{k-2, 0}(\tau, z; a)$ introduced in Proposition~\ref{prop:general-k-derivative}.

To carry out the cusp reduction along $\mathfrak{z}$, 
for each integer $0 \le l \le k - 2$, we consider 
a polynomial $p$ of the special form
\begin{equation}\label{eq:monomial-p}
p(x) = \frac{(x, \mathfrak{z}_{Z^{\perp}})_{-}^{k-2-l}}{\|\mathfrak{z}_{Z}\|^{k-2-l}} h_{l}(x_{W^{\perp}}),
\end{equation}
where $h_{l}$ is a homogeneous harmonic polynomial on $W^{\perp} \otimes \C$ of degree $l$ (which indeed depends only on $x_{Z^{\perp}}$).

Let $N > 0$ be the positive generator of the ideal $(L, \mathfrak{z})_{-} \subset \Z$, and choose $\zeta \in L$ such that $(\zeta, \mathfrak{z})_{-} = N$. This yields the direct sum decomposition
\begin{equation}\label{eq:L-decomp}
L = K \oplus \Z\zeta \oplus \Z\mathfrak{z}
\end{equation}
(see \cite[Proposition~2.2]{Br02}), so that $K \oplus \Z\zeta$ forms a complete set of representatives for $L/\Z\mathfrak{z}$. Applying Poisson summation as in \cite[Lemma~5.1]{Br02} yields the following expansion.

\begin{lemma}\label{lem:poisson-summation}
Let $\mathfrak{z} \in L$ be a primitive isotropic vector and $p(x)$ be as in \eqref{eq:monomial-p}. Then for every $\beta \in L'/L$, we have
\begin{align*}
\theta_{L+\beta}^{[k-2]}(\tau, z; p)
&= \frac{v^{\kappa - \frac{3}{2}}}{\sqrt{2}\|\mathfrak{z}_{Z}\|^{k-1-l}}
\sum_{\gamma \in K \oplus \Z\zeta + \beta} \sum_{d \in \Z}
\left(\frac{(\gamma, \mathfrak{z})_{-}\tau + d}{-2iv}\right)^{k-2-l} h_{l}(\gamma_{W^{\perp}}) \\
&\quad \times \be\!\left(\tau Q_{-}(\gamma_{W}) + \overline{\tau} Q_{-}(\gamma_{W^{\perp}})
- d\frac{(\gamma, \mathfrak{z}_{Z} - \mathfrak{z}_{Z^{\perp}})_{-}}{2\|\mathfrak{z}_{Z}\|^{2}}
- \frac{|(\gamma, \mathfrak{z})_{-}\tau + d|^{2}}{4iv\|\mathfrak{z}_{Z}\|^{2}}\right).
\end{align*}
\end{lemma}

For $x \in V_{\R}$, let $x_{K}$ denote the orthogonal projection of $x$ onto $K_{\R}$ along \eqref{eq:V-K-decomp}, which is given explicitly by
\begin{equation}\label{eq:xK-proj}
x_{K} = x - (x, \mathfrak{z})_{-}\mathfrak{z}' + (x, \mathfrak{z})_{-}(\mathfrak{z}', \mathfrak{z}')_{-}\mathfrak{z} - (x, \mathfrak{z}')_{-}\mathfrak{z}.
\end{equation}
In particular, if $x \in L'$, then $x_{K} \in K'$ (see \cite[p.~41]{Br02}). Define the sublattice
\[
L_{0}' := \{\gamma \in L' \mid (\gamma, \mathfrak{z})_{-} \in N\Z\} \subset L',
\]
which contains $L$ by the definition of $N$. 
The map 
$\pi(\gamma) := \gamma_{K} - \frac{(\gamma, \mathfrak{z})_{-}}{N}\zeta_{K}$ 
sends $L_{0}'$ into $K'$ and induces a surjection $\pi : L_{0}'/L \to K'/K$. 
Following \cite[p.~44]{Br02}, every $\gamma \in K \oplus \Z\zeta + \beta$ 
can be written uniquely in the form
\[
\gamma = \gamma_{K} + c\mathfrak{z}' + r(c, \beta)\mathfrak{z},
\]
where $c \in \Z$ satisfies $c \equiv (\beta, \mathfrak{z})_{-} \pmod{N}$, $\gamma_{K} \in K + \beta_{K} + \frac{c - (\beta, \mathfrak{z})_{-}}{N}\zeta_{K}$, and $r(c, \beta) \in \Q$. Since $c \equiv (\beta, \mathfrak{z})_{-} \pmod{N}$, we have $\beta - c\mathfrak{z}' \in L_{0}'$ and $\beta_{K} + \frac{c - (\beta, \mathfrak{z})_{-}}{N}\zeta_{K} = \pi(\beta - c\mathfrak{z}') \in K'$. 
Substituting this parametrization into Lemma~\ref{lem:poisson-summation} gives
\begin{align*}
&\theta_{L+\beta}^{[k-2]}(\tau, z; p)
= \frac{v^{\kappa - \frac{3}{2}}}{\sqrt{2}\|\mathfrak{z}_{Z}\|^{k-1-l}}
\sum_{\substack{c, d \in \Z \\ c \equiv (\beta, \mathfrak{z})_{-} \pmod{N}}}
\sum_{\gamma_{K} \in K + \pi(\beta - c\mathfrak{z}')}
\left(\frac{c\tau + d}{-2iv}\right)^{k-2-l} h_{l}((\gamma_{K} + c\mathfrak{z}')_{W^{\perp}}) \\
&\times \be\!\left(\tau Q_{-}((\gamma_{K} + c\mathfrak{z}')_{W}) + \overline{\tau} Q_{-}((\gamma_{K} + c\mathfrak{z}')_{W^{\perp}})
- d\frac{(\gamma_{K} + c\mathfrak{z}' + r(c, \beta)\mathfrak{z}, \mathfrak{z}_{Z} - \mathfrak{z}_{Z^{\perp}})_{-}}{2\|\mathfrak{z}_{Z}\|^{2}}
- \frac{|c\tau + d|^{2}}{4iv\|\mathfrak{z}_{Z}\|^{2}}\right).
\end{align*}

Set $\mu := -\mathfrak{z}' + \mathfrak{z}^{*}$. Since $(\mu, \mathfrak{z})_{-} = 0$, we have $\mu \in K_{\R} \oplus \langle \mathfrak{z} \rangle_{\R}$, whence
\[
(\gamma_{K} + c\mathfrak{z}')_{W} = (\gamma_{K} - c\mu)_{W} = (\gamma_{K} - c\mu_{K})_{W}, \qquad
(\gamma_{K} + c\mathfrak{z}')_{W^{\perp}} = (\gamma_{K} - c\mu_{K})_{W^{\perp}},
\]
and by \cite[p.~44]{Br02},
\[
-d\frac{(\gamma_{K} + c\mathfrak{z}' + r(c, \beta)\mathfrak{z}, \mathfrak{z}_{Z} - \mathfrak{z}_{Z^{\perp}})_{-}}{2\|\mathfrak{z}_{Z}\|^{2}}
\equiv -\left(\gamma_{K} - \frac{c\mu_{K}}{2}, \, d\mu_{K}\right)_{-} - d(\beta, \mathfrak{z}')_{-} + cd Q_{-}(\mathfrak{z}') \pmod{1}.
\]
We thus arrive at the following theta reduction formula.

\begin{proposition}[{\cite[Theorem~5.3]{Bo98}, \cite[Theorem~2.4]{Br02}}]\label{prop:theta-reduction}
Let $\mathfrak{z} \in L$ be a primitive isotropic vector and $p(x)$ be as in \eqref{eq:monomial-p}. For every $\beta \in L'/L$, we have
\begin{align*}
&\theta_{L+\beta}^{[k-2]}(\tau, z; p)
= \frac{v^{\kappa - \frac{3}{2}}}{\sqrt{2}\|\mathfrak{z}_{Z}\|^{k-1-l}}
\sum_{\substack{c, d \in \Z \\ c \equiv (\beta, \mathfrak{z})_{-} \pmod{N}}}
\left(\frac{c\tau + d}{-2iv}\right)^{k-2-l}
\be\!\left(-\frac{|c\tau + d|^{2}}{4iv\|\mathfrak{z}_{Z}\|^{2}} - d(\beta, \mathfrak{z}')_{-} + cd Q_{-}(\mathfrak{z}')\right) \\
& \times \sum_{\gamma \in K + \pi(\beta - c\mathfrak{z}')}
h_{l}((\gamma - c\mu_{K})_{W^{\perp}})
\be\!\left(\tau Q_{-}((\gamma - c\mu_{K})_{W}) + \overline{\tau} Q_{-}((\gamma - c\mu_{K})_{W^{\perp}}) - \left(\gamma - \frac{c\mu_{K}}{2}, \, d\mu_{K}\right)_{-}\right).
\end{align*}
\end{proposition}

For $\delta \in K'/K$ and $r, t \in K_{\R}$, define the shifted theta components
\[
\begin{aligned}
&\theta_{K+\delta}^{l, 0}\!\left(\tau, z; \begin{pmatrix} r \\ t \end{pmatrix}; h_{l}\right)\\
&= v^{\kappa - \frac{3}{2}} \sum_{\gamma \in K+\delta}
h_{l}((\gamma + t)_{W^{\perp}})
\be\!\left(\tau Q_{-}((\gamma + t)_{W}) + \overline{\tau} Q_{-}((\gamma + t)_{W^{\perp}}) - \left(\gamma + \frac{t}{2}, \, r\right)_{-}\right),
\end{aligned}
\]
and set
\[
\Theta_{K^{-}}^{l, 0}\!\left(\tau, z; \begin{pmatrix} r \\ t \end{pmatrix}; h_{l}\right)
= \sum_{\delta \in K'/K} \theta_{K+\delta}^{l, 0}\!\left(\tau, z; \begin{pmatrix} r \\ t \end{pmatrix}; h_{l}\right)\mathfrak{e}_{\delta}.
\]
By \cite[Theorem~4.1]{Bo98}, this series satisfies the transformation law
\begin{equation}\label{eq:thetaK-modularity}
\Theta_{K^{-}}^{l, 0}\!\left(M\tau, z; M\begin{pmatrix} r \\ t \end{pmatrix}; h_{l}\right)
= \phi(\tau)^{4 - 2\kappa}\overline{\phi(\tau)}^{2l - 2k + 4} \rho_{K^{-}}(M, \phi)
\Theta_{K^{-}}^{l, 0}\!\left(\tau, z; \begin{pmatrix} r \\ t \end{pmatrix}; h_{l}\right)
\end{equation}
for every $(M, \phi) \in \mathrm{Mp}_{2}(\Z)$.

On the other hand, for a weakly holomorphic modular form $f(\tau) = \sum_{\beta \in L'/L} f_{L+\beta}(\tau)\mathfrak{e}_{\beta} \in M_{2-\kappa, L^{-}}^{!}$ and $c, d \in \Z$, define
\[
f_{K}\!\left(\tau; \begin{pmatrix} c \\ d \end{pmatrix}\right)
:= \sum_{\delta \in K'/K} f_{K+\delta}\!\left(\tau; \begin{pmatrix} c \\ d \end{pmatrix}\right)\mathfrak{e}_{\delta}
\]
with
\[
f_{K+\delta}\!\left(\tau; \begin{pmatrix} c \\ d \end{pmatrix}\right)
:= \sum_{\substack{\beta \in L_{0}'/L, \ \pi(\beta) = \delta}} 
\be\!\left(-c(\beta, \mathfrak{z}')_{-} - cd Q_{-}(\mathfrak{z}')\right) 
f_{L+\beta+d\mathfrak{z}'}(\tau).
\]
By \cite[Theorem~5.3]{Bo98}, we have
\begin{equation}\label{eq:fK-modularity}
f_{K}\!\left(M\tau; M\begin{pmatrix} c \\ d \end{pmatrix}\right)
= \phi(\tau)^{4 - 2\kappa} \rho_{K^{-}}(M, \phi) f_{K}\!\left(\tau; \begin{pmatrix} c \\ d \end{pmatrix}\right)
\end{equation}
for every $(M, \phi) \in \mathrm{Mp}_{2}(\Z)$, and we write $f_{K}(\tau) := f_{K}\!\left(\tau; \begin{pmatrix} 0 \\ 0 \end{pmatrix}\right)$. 
Moreover, since the defining coefficients of $f_{K+\delta}\!\left(\tau; \begin{pmatrix} c \\ d \end{pmatrix}\right)$ are independent of $\tau$, the $K$-reduction map commutes with the Maass raising operators $R_{2-\kappa, \tau}^{(j)}$ and preserves the transformation law \eqref{eq:fK-modularity} with weight $2 - \kappa + 2j$.

\subsection{Regularized lifts of weakly holomorphic modular forms}\label{subsec:lifts-weakly-hol}
We now apply Proposition~\ref{prop:theta-reduction} to evaluate the regularized theta lift
\begin{equation}\label{eq:monomial-lift-def}
\Phi^{[k-2]}(f, z; p) := \int_{\mathcal{F}}^{\mathrm{reg}} \left\langle \Theta_{L^{-}}^{[k-2]}(\tau, z; p), \, f(\tau) \right\rangle_{L^{-}} v^{2-\kappa} \, d\mu(\tau)
\end{equation}
for $f(\tau) \in M_{2-\kappa, L^{-}}^{!}$ and the polynomial $p(x)$ of the form \eqref{eq:monomial-p}. 
Carrying out the unfolding argument of Borcherds \cite[Theorem~7.1]{Bo98} and Bruinier \cite[Theorems~2.15 and~3.9]{Br02} for $k > 2$ 
yields the following explicit cusp reduction.

\begin{proposition}\label{prop:monomial-cusp-reduction}
Write $f(\tau) = \sum_{\beta \in L'/L} \sum_{m \gg -\infty} 
c(\beta, m)q^{m}\mathfrak{e}_{\beta} \in M_{2-\kappa, L^{-}}^{!}$ ($k > 2$). 
Let $\mathfrak{z} \in L$ be a primitive isotropic vector, 
choose $\mathfrak{z}' \in L'$ with $(\mathfrak{z}, \mathfrak{z}')_{-} = 1$, 
and take $N > 0$ such that $N\Z = (L, \mathfrak{z})_{-}$. 
Assume that $z \in \mathfrak{Z}_{n}$ lies outside the singular divisors 
associated with the principal part of $f$ and sufficiently close to the cusp 
determined by $\mathfrak{z}$, so that $\|\mathfrak{z}_{Z}\|$ is 
sufficiently small 
(specifically, $\|\mathfrak{z}_{Z}\|^{-2} > 2m$ for all $m > 0$ with 
$c(\beta, -m) \neq 0$ for some $\beta \in L'/L$; 
cf.~\cite[Theorem~7.1]{Bo98} and \cite[Theorem~2.15]{Br02}). 
Then the regularized integral \eqref{eq:monomial-lift-def} 
admits the cusp reduction along $\mathfrak{z}$ given by
\begin{equation}\label{eq:monomial-cusp-reduction}
\begin{aligned}
&\quad\ \delta_{l=k-2}\cdot \frac{1}{\sqrt{2}\Vert\mathfrak{z}_{Z}\Vert}
\int^{reg}_\mathcal F\bigl\langle\Theta^{k-2,0}_{K^-}(\tau,z; h_{k-2}),
f_K(\tau)\bigr\rangle_{K^-}v^{2-\kappa}d\mu(\tau)\\
& +\delta_{l=0}\cdot 2i^{k-2}\left(\frac{\Vert\mathfrak{z}_Z\Vert}
{4\pi}\right)^{k-2}
\frac{(2k-4)!}{(k-2)!}\sum_{\ell~\mathrm{mod}~N}
\overline{c\left(\frac{\ell\mathfrak{z}}{N},0\right)}
\sum_{n=1}^\infty
n^{1-k}\be\left(-\frac{\ell n}{N}\right)\\
& +2i^{k-2-l}
\sum_{\substack{\gamma\in K'\setminus \{0\}\\ Q_-(\gamma)\gg -\infty}} 
h_l(\gamma_{W^\perp})
\sum_{\substack{\beta\in L_0'/L\\ \pi(\beta)=K+\gamma}}
\overline{c(\beta,Q_-(\gamma))}\\
&\qquad\times\sum_{n=1}^\infty
\frac1n~\biggl(\be\left[-n\biggl((\beta,\mathfrak{z}')_-+(\gamma,\mu_K)_-
-i\frac{\Vert\gamma_W\Vert}{\Vert \mathfrak{z}_Z\Vert}\biggr)\right] \\
&\qquad\qquad\qquad\times\sum_{s=0}^{k-2-l}\frac{(k-2-l+s)!}{s!(k-2-l-s)!}
\left(\frac{\Vert \mathfrak{z}_Z\Vert}{4\pi n}\right)^s\Vert\gamma_W \Vert^{k-2-l-s}
\biggr).
\end{aligned}
\end{equation}
\end{proposition}
In this unfolding computation, the $v$-integral in the $\gamma \neq 0$ term takes the standard Laplace-type form $\int_{0}^{\infty} v^{\nu - 1} \exp(-Av - B/v)\,dv = 2(B/A)^{\nu/2} K_{\nu}(2\sqrt{AB})$ ($A, B > 0$), where $K_{\nu}(x)$ denotes the modified Bessel function of the second kind. For $k > 2$, the order $\nu = M + \frac{1}{2}$ ($M = k - 2 - l \in \Z_{\ge 0}$) is a half-integer, so substituting the finite expansion
\begin{equation}\label{eq:half-int-bessel}
K_{M+\frac{1}{2}}(x) = \sqrt{\frac{\pi}{2x}}\, e^{-x} \sum_{s=0}^{M} \frac{(M+s)!}{s!(M-s)! (2x)^{s}} \qquad (M \in \Z_{\ge 0})
\end{equation}
produces the finite elementary sum over $0 \le s \le k - 2 - l$ in \eqref{eq:monomial-cusp-reduction}.
Moreover, by the orthogonal decomposition \eqref{eq:VR-W-decomp}, every $\gamma \in K'$ is orthogonal to $\langle \mathfrak{z}, \mathfrak{z}^{*} \rangle_{\R} = \langle \mathfrak{z}_{Z} \rangle_{\R} \oplus \langle \mathfrak{z}_{Z^{\perp}} \rangle_{\R}$ and therefore satisfies $\gamma_{Z} = \gamma_{W}$, so that $\gamma_{W} = 0 \iff \gamma_{Z} = 0 \iff \mu[\gamma, z] = 0$. Under the domain assumption that $z$ avoids the singular divisors of $f$ and satisfies $\|\mathfrak{z}_{Z}\|^{-2} > 2m$ whenever $c(\beta, -m) \neq 0$, every $\gamma \in K' \setminus \{0\}$ with $c(\beta, Q_{-}(\gamma)) \neq 0$ has $\gamma_{W} \neq 0$ (hence $\|\gamma_{W}\| > 0$) and $Q_{-}(\gamma) = \frac{1}{2}(\|\gamma_{W}\|^{2} - \|\gamma_{W^{\perp}}\|^{2}) \ge -m_{0}$ for a fixed $m_{0} > 0$, ensuring that the resulting $\gamma \neq 0$ series in \eqref{eq:monomial-cusp-reduction} converges absolutely and locally uniformly via the exponential decay $\exp(-2\pi n \|\gamma_{W}\| / \|\mathfrak{z}_{Z}\|)$.

When $l = k - 2$, the polynomials $p(x) = h_{k-2}(x_{W^{\perp}})$ 
span only a proper subspace of $\mathcal{H}^{k-2}(Z_{\C}^{\perp})$. 
To evaluate the regularized lift
\[
\Phi^{[k-2]}(f,z;h):=\int_{\mathcal{F}}^{reg} 
\left\langle 
\Theta_{L^{-}}^{[k-2]}(\tau, z; h), \, f(\tau) \right\rangle_{L^{-}} 
v^{2-\kappa} \, d\mu(\tau)
\]
for an arbitrary harmonic polynomial 
$h(x) \in \mathcal{H}^{k-2}(Z_{\C}^{\perp})$, 
we first record the following differential identity.

\begin{lemma}\label{lem:maass-power}
Let $h(x)$ be a homogeneous harmonic polynomial on $Z^{\perp}$ of degree $m \ge 0$. Then for every integer $j \ge 0$, we have
\[
\begin{aligned}
&\left[ \exp\!\left(-\frac{\Delta}{8\pi v}\right) Q_{-}(\gamma_{Z^{\perp}})^{j} h(\gamma_{Z^{\perp}}) \right] \mathbf{e}\!\left(\tau Q_{-}(\gamma_{Z}) 
+ \overline{\tau} Q_{-}(\gamma_{Z^{\perp}})\right)\\
&= \frac{1}{(4\pi)^{j}} \, \overline{R}_{m + \frac{n}{2} + 2j - 2} \circ \cdots \circ \overline{R}_{m + \frac{n}{2} + 2} \circ \overline{R}_{m + \frac{n}{2}} \Big( h(\gamma_{Z^{\perp}}) \, \mathbf{e}\!\left(\tau Q_{-}(\gamma_{Z}) 
+ \overline{\tau} Q_{-}(\gamma_{Z^{\perp}})\right) \Big),
\end{aligned}
\]
where 
$$
\overline{R}_\nu=\overline{R}_{\nu,\tau}:= 
-2i \frac{\partial}{\partial \overline{\tau}} + \frac{\nu}{v}.
$$
\end{lemma}

\begin{proof}
The harmonicity of $h(x)$ and \cite[p.~144, (4)]{V68} imply that the left-hand side equals
\begin{align*}
&\sum_{r=0}^{j} \binom{j}{r} \frac{\Gamma(m + \frac{n}{2} + j)}{\Gamma(m + \frac{n}{2} + r)} (4\pi v)^{r - j} Q_{-}(\gamma_{Z^{\perp}})^{r} h(\gamma_{Z^{\perp}}) \, \mathbf{e}\!\left(\tau Q_{-}(\gamma_{Z}) + \overline{\tau} Q_{-}(\gamma_{Z^{\perp}})\right) \\
&= \sum_{r=0}^{j} \binom{j}{r} \frac{\Gamma(m + \frac{n}{2} + j)}{\Gamma(m + \frac{n}{2} + r)} (4\pi v)^{r - j} \left(\frac{1}{2\pi i} \frac{\partial}{\partial \overline{\tau}}\right)^{r} \Big( h(\gamma_{Z^{\perp}}) \, \mathbf{e}\!\left(\tau Q_{-}(\gamma_{Z}) + \overline{\tau} Q_{-}(\gamma_{Z^{\perp}})\right) \Big).
\end{align*}
Then induction on $j$ yields the conclusion (cf.~\cite[p.~134, (1.16b)]{Sh81}).
\end{proof}

To treat general harmonic polynomials in $\mathcal{H}^{k-2}(Z_{\mathbb{C}}^{\perp})$, we decompose the space under $\mathrm{SO}(W^{\perp} \otimes \mathbb{C}) \simeq \mathrm{SO}(n-1, \mathbb{C})$ via the classical branching rule \cite[Chapter~IX]{V68}:
\begin{equation}\label{eq:branching}
\mathcal{H}^{k-2}(Z_{\mathbb{C}}^{\perp}) \simeq \bigoplus_{l=0}^{k-2} \mathcal{H}^{l}(W^{\perp} \otimes \mathbb{C}).
\end{equation}
For $0 \le l \le d$ and 
$h_{l} \in \mathcal{H}^{l}(W^{\perp} \otimes \mathbb{C})$, 
denote the polynomial of degree $d$ of the form \eqref{eq:monomial-p} by
\[
p_{d, l}(x) := \frac{(x, \mathfrak{z}_{Z^{\perp}})_{-}^{d-l}}{\|\mathfrak{z}_{Z}\|^{d-l}} \, h_{l}(x_{W^{\perp}}).
\]

\begin{lemma}\label{lem:gegenbauer-recursion}
Let $m \ge l \ge 0$, set $d = m - l$ and $\nu = l + \frac{n-2}{2}$, and normalize the harmonic extension $\widetilde{h}_{m, l} \in \mathcal{H}^{m}(Z_{\mathbb{C}}^{\perp})$ of $h_{l} \in \mathcal{H}^{l}(W^{\perp} \otimes \mathbb{C})$ by
\[
\widetilde{h}_{m, l}(x) := \|x_{Z^{\perp}}\|^{d} \, C_{d}^{(\nu)}\!\left(\frac{(x, \mathfrak{z}_{Z^{\perp}})_{-}}{\|x_{Z^{\perp}}\| \, \|\mathfrak{z}_{Z}\|}\right) h_{l}(x_{W^{\perp}}),
\]
where $C_{d}^{(\nu)}(t)$ is the Gegenbauer polynomial of degree $d$ and $\|x_{Z^{\perp}}\|^{2} = -2 Q_{-}(x_{Z^{\perp}})$ (see \cite[p.~466, (1)]{V68}). 
Then we have the recursive decomposition
\begin{equation}\label{eq:recursive-harmonic}
\widetilde{h}_{m, l}(x) = c_{m, l, 0} \, p_{m, l}(x) + \sum_{j=1}^{\lfloor d/2 \rfloor} d_{m, l, j} \, Q_{-}(x_{Z^{\perp}})^{j} \, \widetilde{h}_{m-2j, l}(x),
\end{equation}
where the coefficients are given explicitly by
\begin{align}
c_{m, l, 0} &= \frac{2^{d} \, (\nu)_{d}}{d!} = \frac{2^{m-l}}{(m-l)!} \prod_{r=0}^{m-l-1} \left(l + \frac{n-2}{2} + r\right), \label{eq:c-coeff} \\
d_{m, l, j} &= \frac{(-1)^{j-1} \, 2^{j}}{j!} \, \frac{d - 2j + \nu}{d + \nu} \prod_{r=1}^{j} (\nu + d - j + r) \qquad (1 \le j \le \lfloor d/2 \rfloor), \label{eq:d-coeff}
\end{align}
with $(\nu)_{d} = \Gamma(\nu + d)/\Gamma(\nu)$ denoting the Pochhammer symbol.
\end{lemma}

\begin{proof}
Recall the monomial inversion formula for Gegenbauer polynomials 
(\cite[p.~227]{MOS66}):
\[
t^{d} = \sum_{j=0}^{\lfloor d/2 \rfloor} a_{d, j}(\nu) \, C_{d-2j}^{(\nu)}(t), \qquad a_{d, j}(\nu) = \frac{d!}{2^{d}} \, \frac{d - 2j + \nu}{j! \, (\nu)_{d - j + 1}}.
\]
Setting $t = (x, \mathfrak{z}_{Z^{\perp}})_{-} / (\|x_{Z^{\perp}}\| \|\mathfrak{z}_{Z}\|)$, multiplying by $\|x_{Z^{\perp}}\|^{d} h_{l}(x_{W^{\perp}})$, and substituting $\|x_{Z^{\perp}}\|^{2j} = (-2)^{j} Q_{-}(x_{Z^{\perp}})^{j}$, we obtain
\[
p_{m, l}(x) = a_{d, 0}(\nu) \, \widetilde{h}_{m, l}(x) + \sum_{j=1}^{\lfloor d/2 \rfloor} a_{d, j}(\nu) (-2)^{j} \, Q_{-}(x_{Z^{\perp}})^{j} \, \widetilde{h}_{m-2j, l}(x).
\]
Solving for $\widetilde{h}_{m, l}(x)$ yields $c_{m, l, 0} = a_{d, 0}(\nu)^{-1}$ and $d_{m, l, j} = -(-2)^{j} a_{d, j}(\nu) / a_{d, 0}(\nu)$, which simplify directly to \eqref{eq:c-coeff} and \eqref{eq:d-coeff}.
\end{proof}

For an integer $j \ge 1$ and $\nu \in \frac{1}{2}\mathbb{Z}$,
the iterated holomorphic Maass raising operator 
\(R_{\nu, \tau}^{(j)} := R_{\nu + 2j - 2, \tau} \circ \cdots \circ R_{\nu + 2, \tau} \circ R_{\nu, \tau}\)
maps $\mathcal{A}_{\nu, L^{-}}^{!}$ into 
$\mathcal{A}_{\nu+2j, L^{-}}^{!}$ (shifting eigenvalue $\lambda$ to $\lambda+
j(\nu+j-1)$).

\begin{theorem}\label{thm:full-reduction}
Write $k_{j} := k - 2j$ and $\kappa_{j} := \kappa - 2j 
= k_{j} + \frac{n-2}{2}$ for $0 \le j \le \lfloor(k-2-l)/2\rfloor$.
Let $f(\tau) \in M_{2-\kappa, L^{-}}^{!}$ be a weakly holomorphic modular 
form with $k > 2$ and $\kappa = k + \frac{n-2}{2}$. 
For $0 \le l \le k - 2$ and $h_{l} \in \mathcal{H}^{l}(W^{\perp} 
\otimes \mathbb{C})$, 
let $\widetilde{h}_{k-2, l} \in \mathcal{H}^{k-2}(Z_{\mathbb{C}}^{\perp})$ 
be as in Lemma~\ref{lem:gegenbauer-recursion}. 
Away from the locally finite union of singular divisors determined 
by the principal part of $f$, using the notation 
$$
\Phi^{[k_j-2]}(g, z; h') := \int_{\mathcal{F}}^{\mathrm{reg}} 
\langle \Theta_{L^{-}}^{[k_j-2]}(\tau, z; h'), \, g(\tau) 
\rangle_{L^{-}} v^{2 - \kappa_j} \, d\mu(\tau)
$$ for $0 \le j \le \lfloor (k - 2 - l)/2 \rfloor$ 
(with $\Phi^{[0]}(g, z; 1) := \Phi^{0, 0}(g, z)$ in 
\eqref{eq:scalar-lift-def} when $k_j= 2$), 
the regularized theta lift $\Phi^{[k-2]}(f, z; \widetilde{h}_{k-2, l})$ 
admits the recursive reduction
\begin{align}\label{eq:full-reduction}
\Phi^{[k-2]}(f, z; \widetilde{h}_{k-2, l})
&= c_{k-2, l, 0} \int_{\mathcal{F}}^{\mathrm{reg}} 
\left\langle \Theta_{L^{-}}^{[k-2]}(\tau, z; p_{k-2, l}), \, f(\tau) 
\right\rangle_{L^{-}} v^{2-\kappa} \, d\mu(\tau) \nonumber \\
&\quad + \sum_{j=1}^{\lfloor (k-2-l)/2 \rfloor} \frac{(-1)^{j} 
d_{k-2, l, j}}{(4\pi)^{j}} \, \Phi^{[k_j-2]}\!
\left( R_{2-\kappa, \tau}^{(j)} f, \, z; \, 
\widetilde{h}_{k_j-2, l} \right),
\end{align}
where the first integral admits the explicit cusp reduction of 
Proposition~\ref{prop:monomial-cusp-reduction} whenever $z$ lies sufficiently
close to the cusp determined by $\mathfrak{z}$. 
In particular, iterating \eqref{eq:full-reduction} expresses 
$\Phi^{[k-2]}(f, z; \widetilde{h}_{k-2, l})$ as a finite linear combination 
of the lifts of polynomials
of the form \eqref{eq:monomial-p} evaluated in 
Proposition~\ref{prop:monomial-cusp-reduction} 
(with $k$ replaced by $k - 2j$ and $f$ replaced by 
$R_{2-\kappa, \tau}^{(j)} f$), 
together with the scalar theta lift \(\Phi^{0, 0}\!
\left(R_{2-\kappa, \tau}^{(k-2)/2} f, z\right)\)  of \eqref{eq:scalar-lift-def}
when $l = 0$ and $k \ge 4$ is even.
\end{theorem}

\begin{proof}
Substituting the recursive decomposition \eqref{eq:recursive-harmonic} 
with $m = k - 2$ into the definition of 
$\Phi^{[k-2]}(f, z; \widetilde{h}_{k-2, l})$ immediately yields the first term 
$$
c_{k-2, l, 0} \int_{\mathcal{F}}^{\mathrm{reg}} 
\langle \Theta_{L^{-}}^{[k-2]}(\tau, z; p_{k-2, l}), f(\tau) \rangle_{L^{-}} 
v^{2-\kappa} d\mu(\tau)
$$ 
together with the sum over $1 \le j \le \lfloor (k-2-l)/2 \rfloor$ of $d_{k-2, l, j}$ times the regularized integral of $\langle \Theta_{L^{-}}^{[k-2]}(\tau, z; Q_{-}^{j} \widetilde{h}_{m', l}), f(\tau) \rangle_{L^{-}} v^{2-\kappa}$, where $m' = k_{j} - 2$.

For each such $j$, set
\[
\widetilde{\Theta}^{[m']}(\tau, z; \widetilde{h}_{m', l}) := 
v^{-(\kappa_{j} - 1)} \Theta_{L^{-}}^{[m']}(\tau, z; \widetilde{h}_{m', l}),
\]
which transforms under $(M, \phi) \in \mathrm{Mp}_{2}(\mathbb{Z})$ 
with holomorphic weight $1$, anti-holomorphic weight 
$\kappa_{j} - 1 = m' + \frac{n}{2}$, and representation $\rho_{L^{-}}$. 
Justifying termwise differentiation via Lemma~\ref{lem:theta-convergence} and 
applying Lemma~\ref{lem:maass-power} to the harmonic polynomial 
$\widetilde{h}_{m', l} \in \mathcal{H}^{m'}(Z_{\mathbb{C}}^{\perp})$ gives
\[
\Theta_{L^{-}}^{[k-2]}(\tau, z; Q_{-}^{j} \widetilde{h}_{m', l})
= \frac{v^{\kappa - 1}}{(4\pi)^{j}} \, 
\overline{R}_{\nu_{1}} \circ \overline{R}_{\nu_{2}} \circ \cdots \circ 
\overline{R}_{\nu_{j}} \, 
\widetilde{\Theta}^{[m']}(\tau, z; \widetilde{h}_{m', l}),
\]
where $\nu_{s} := \kappa - 1 - 2s$ for $1 \le s \le j$. 
Note that $v^{\kappa - 1} \cdot v^{2 - \kappa}\,d\mu(\tau) = v^{-1}\,du\,dv$.

Consider the integral over the truncated fundamental domain 
$\mathcal{F}_{T} = \{ \tau \in \mathcal{F} \mid \operatorname{Im}(\tau) \le T \}$. 
For each $1 \le s \le j$, put $\alpha_{s} := 2 - \kappa + 2s - 2$, 
so that $\nu_{s} + \alpha_{s} = -1$. 
Since the inner product $\langle \cdot, \cdot \rangle_{L^{-}}$ is antilinear 
in the second argument (so that $\overline{R_{\alpha_{s}, \tau} H} 
= -2i\frac{\partial \overline{H}}{\partial \overline{\tau}} + \frac{\alpha_{s}}{v}\overline{H}$) and 
$-2i\frac{\partial}{\partial \overline{\tau}}(v^{-1}) = -v^{-2}$, 
any smooth $\mathbb{C}[L'/L]$-valued functions $G, H$ satisfy
\begin{align*}
\left\langle \overline{R}_{\nu_{s}}(G), \, H \right\rangle_{L^{-}} v^{-1}\,du 
\wedge dv
&= -2i \frac{\partial}{\partial \overline{\tau}} \!\left( \langle G, H 
\rangle_{L^{-}} v^{-1} \right) du \wedge dv \\
&\quad - \left\langle G, \, R_{\alpha_{s}, \tau}(H) 
\right\rangle_{L^{-}} v^{-1}\,du \wedge dv,
\end{align*}
with $-2i\frac{\partial F}{\partial \overline{\tau}}\,du \wedge dv 
= -d(F\,d\tau)$. 
For $G_{s} := \overline{R}_{\nu_{s+1}} \circ \cdots \circ \overline{R}_{\nu_{j}}\,\widetilde{\Theta}^{[m']}$ (understood as $\widetilde{\Theta}^{[m']}$ 
when $s = j$) and $H_{s} := R_{2-\kappa, \tau}^{(s-1)} f$, 
the function $G_{s}$ transforms with weights $(1, \nu_{s})$ and $H_{s}$ 
with weights $(\alpha_{s}, 0)$ under $\rho_{L^{-}}$; 
because $\nu_{s} + \alpha_{s} = -1$, the $1$-form 
$\langle G_{s}, H_{s} \rangle_{L^{-}} v^{-1}\,d\tau$ is 
$\mathrm{Mp}_{2}(\mathbb{Z})$-invariant, so the contributions from 
the vertical sides and lower circular arc of $\partial\mathcal{F}_{T}$ 
cancel under Stokes' theorem. 
Iterating for $s = 1, \dots, j$ and noting that 
$v^{-1}\,du\,dv = v^{\kappa_{j} - 1} \cdot v^{2 - \kappa_{j}}\,d\mu(\tau)$ 
restores $\Theta_{L^{-}}^{[m']}(\tau, z; \widetilde{h}_{m', l})$ 
in the resulting bulk integral, we obtain
\begin{align*}
&\int_{\mathcal{F}_{T}} \left\langle 
\Theta_{L^{-}}^{[k-2]}(\tau, z; Q_{-}^{j} \widetilde{h}_{m', l}), \, 
f(\tau) \right\rangle_{L^{-}} v^{2-\kappa}\,d\mu(\tau) \\
&\quad = \frac{(-1)^{j}}{(4\pi)^{j}} \int_{\mathcal{F}_{T}} 
\left\langle \Theta_{L^{-}}^{[m']}(\tau, z; \widetilde{h}_{m', l}), \, 
R_{2-\kappa, \tau}^{(j)} f(\tau) \right\rangle_{L^{-}} v^{2-\kappa_{j}}\,d\mu(\tau) \\
&\qquad + \frac{1}{(4\pi)^{j}} \sum_{s=1}^{j} (-1)^{s-1} \int_{0}^{1} 
\left\langle G_{s}(u + iT), \, H_{s}(u + iT) \right\rangle_{L^{-}} T^{-1}\,du.
\end{align*}
As $T \to \infty$, integrating over $u \in [0, 1]$ pairs 
the Fourier exponents of $G_{s}(u + iT)$ with those of $H_{s}(u + iT)$. 
For $\gamma \neq 0$, by the same mechanism as in the proof of 
Theorem~\ref{thm:first-primitive}, the pairing with the principal part 
terms ($m > 0$, selecting $Q(\gamma) = m$) decays exponentially as 
$O(e^{-4\pi T Q_{-}(\gamma_{Z})})$ because $Q_{-}(\gamma_{Z}) = |\mu[\gamma, z]|^{2}/\eta(z) > 0$ away from the singular divisors determined by $f$, 
while the constant terms ($Q(\gamma) = 0$, $\gamma \neq 0$) and 
the remaining Fourier components ($Q(\gamma) < 0$) decay exponentially 
as $T \to \infty$ by the positive definiteness of $Q_{Z^{\perp}}$ 
(noting that $R_{2-\kappa, \tau}^{(s-1)}$ produces only polynomial factors 
in $T^{-1}$).
For $\gamma = 0$, we have $\widetilde{h}_{m', l}(0) = 0$ if $m' > 0$, 
while if $m' = 0$ (so $l = 0$ and $k - 2 = 2j$), the contribution of 
the $\gamma = 0$ term to $G_{s}(u + iT)$ is $O(T^{-(j - s)})$, 
and the identity $R_{\nu, \tau}(1) = \frac{\nu}{v}$ implies that 
the constant term of $H_{s}(u + iT) = R_{2-\kappa, \tau}^{(s-1)} f(u + iT)$ 
behaves as $O(T^{-(s-1)})$. Consequently, the $s$-th boundary integral is 
$O\big(T^{-(j - s) - (s - 1) - 1}\big) = O(T^{-j}) \to 0$ as $T \to \infty$ 
for every $1 \le s \le j$. Letting $T \to \infty$ therefore yields 
\eqref{eq:full-reduction}.
\end{proof}

\begin{corollary}\label{cor:zeta-constant-term}
Keep the notation and assumptions of Theorem~\ref{thm:full-reduction}, 
and assume in addition that $z$ lies sufficiently close to the cusp 
determined by $\mathfrak{z}$, as in 
Proposition~\ref{prop:monomial-cusp-reduction}.
Write the Fourier expansion of $f(\tau) \in M_{2-\kappa, L^{-}}^{!}$ 
at $\infty$ as $f(\tau) = \sum_{\beta \in L'/L} \sum_{m \gg -\infty} 
c(\beta, m) q^{m} \mathfrak{e}_{\beta}$.
In the recursive decomposition \eqref{eq:full-reduction} 
of $\Phi^{[k-2]}(f, z; \widetilde{h}_{k-2, l})$ along $\mathfrak{z} \in L$, 
the pure constant-term and zeta-value contribution 
arising from the first ($j=0$) term vanishes unless $l = 0$. 
When $l = 0$ (with $h_{0} = 1$), this contribution $\mathcal{C}_{k, 0}(f, z)$ is given explicitly by
\begin{equation}\label{eq:zeta-constant-term}
\mathcal{C}_{k, 0}(f, z)
= 2 i^{k-2} \left(\frac{\|\mathfrak{z}_{Z}\|}{2\pi}\right)^{k-2} \frac{(2k-4)!}{\big((k-2)!\big)^{2}} \frac{\Gamma(\kappa - 2)}{\Gamma\!\left(\frac{n-2}{2}\right)}
\sum_{\ell \bmod N} \overline{c\!\left(\frac{\ell \mathfrak{z}}{N}, 0\right)} \sum_{n=1}^{\infty} n^{1-k} \mathbf{e}\!\left(-\frac{\ell n}{N}\right).
\end{equation}
In particular, if $N = 1$ (e.g., when $L$ is unimodular), this simplifies to
\[
\mathcal{C}_{k, 0}(f, z)
= 2 i^{k-2} \left(\frac{\|\mathfrak{z}_{Z}\|}{2\pi}\right)^{k-2} \frac{(2k-4)!}{\big((k-2)!\big)^{2}} \frac{\Gamma(\kappa - 2)}{\Gamma\!\left(\frac{n-2}{2}\right)} \, \zeta(k-1) \, \overline{c(0, 0)}.
\]
The corresponding constant-term and zeta-value contributions 
from the raised terms 
($j\ge 1$ with $k_{j}>2$) also have order $\|\mathfrak{z}_Z\|^{k-2}$ and 
are described explicitly in Corollary \ref{cor:final-integrated-lift} below.
\end{corollary}

\begin{proof}
The first term on the right-hand side of \eqref{eq:full-reduction} is
$c_{k-2,l,0}\Phi^{[k-2]}(f,z;p_{k-2,l})$. 
By Proposition \ref{prop:monomial-cusp-reduction}, its pure constant-term
and zeta-value contribution is proportional to $\delta_{l=0}$;
substituting $c_{k-2,0,0}=\frac{2^{k-2}}{(k-2)!}\frac{\Gamma(\kappa-2)}
{\Gamma((n-2)/2)}$ from Lemma \ref{lem:gegenbauer-recursion} gives 
the formula for $\mathcal{C}_{k, 0}(f, z)$. 
The specialization to $N=1$ follows directly, while the raised terms ($j\ge 1$)
are treated via Proposition \ref{prop:higher-j-expansion} and 
Corollary \ref{cor:final-integrated-lift}.
\end{proof}
To evaluate the remaining terms in the recursive expansion 
\eqref{eq:full-reduction} of Theorem~\ref{thm:full-reduction} explicitly, 
we next generalize Proposition~\ref{prop:monomial-cusp-reduction} to the 
regularized lifts of the raised forms $R_{2-\kappa, \tau}^{(j)}f$ ($j \ge 1$).

\begin{proposition}\label{prop:higher-j-expansion}
Keep the notation and domain assumption on $z$ from 
Proposition~\ref{prop:monomial-cusp-reduction}. 
Fix an integer $j \ge 1$ such that $k_{j} = k - 2j > 2$, 
and let $0 \le l \le k_{j} - 2$. 
Then the regularized lift 
$\Phi^{[k_j-2]}\!\left(R_{2-\kappa, \tau}^{(j)} f, \, z; \, 
p_{k_j-2, l}\right)$ equals
\begin{align}\label{eq:higher-j-expansion}
&\delta_{l = k_j-2} \cdot \frac{1}{\sqrt{2}\|\mathfrak{z}_{Z}\|} 
\int_{\mathcal{F}}^{\mathrm{reg}} 
\left\langle \Theta_{K^{-}}^{k_j-2, 0}(\tau, z; h_{k_j-2}), \, 
R_{2-\kappa, \tau}^{(j)} f_{K}(\tau) \right\rangle_{K^{-}} v^{2-\kappa_j} \, 
d\mu(\tau) \nonumber \\
&\quad + \delta_{l = 0} \cdot 2 i^{k_j-2} (2 - \kappa)_{j} 
\left(\frac{\|\mathfrak{z}_{Z}\|}{4\pi}\right)^{k_j-2+j}
(2\|\mathfrak{z}_{Z}\|)^j \frac{(2k_j-4+2j)!}{(k_j-2+j)!} \nonumber\\
&\qquad\qquad \times\sum_{\ell \bmod N} 
\overline{c\!\left(\frac{\ell \mathfrak{z}}{N}, 0\right)} 
\sum_{n=1}^{\infty} n^{1 - k_j - 2j} \mathbf{e}\!\left(-\frac{\ell n}{N}\right) \nonumber \\
&\quad + 2 i^{k_j-2-l} \sum_{\substack{\gamma \in K' \setminus \{0\} \\ Q_{-}(\gamma) \gg -\infty}} h_{l}(\gamma_{W^{\perp}}) \sum_{\substack{\beta \in L'_{0}/L \\ \pi(\beta) = K + \gamma}} \overline{c(\beta, Q_{-}(\gamma))} \sum_{r=0}^{j} \binom{j}{r} (2 - \kappa + r)_{j-r} \big(-4\pi Q_{-}(\gamma)\big)^{r} \nonumber \\
&\qquad\qquad \times \sum_{n=1}^{\infty} \frac{1}{n^{1+j-r}} 
(2\|\mathfrak{z}_{Z}\|)^{j-r} 
\be\!\left[-n\left((\beta, \mathfrak{z}')_{-} + (\gamma, \mu_{K})_{-} - i\frac{\|\gamma_{W}\|}{\|\mathfrak{z}_{Z}\|}\right)\right] \nonumber \\
&\qquad\qquad \times \sum_{s=0}^{k_j-2-l+j-r} \frac{(k_j-2-l+j-r+s)!}{s! \, (k_j-2-l+j-r-s)!} \left(\frac{\|\mathfrak{z}_{Z}\|}{4\pi n}\right)^{s} 
\|\gamma_{W}\|^{k_j-2-l+j-r-s}.
\end{align}
\end{proposition}

\begin{proof}
Applying $R_{2-\kappa, \tau} = 2i\frac{\partial}{\partial \tau} + \frac{2-\kappa}{v}$ iteratively to $q^{m} = \be(m\tau)$ yields
\[
R_{2-\kappa, \tau}^{(j)}\!\left(\be(m\tau)\right) 
= \sum_{r=0}^{j} \binom{j}{r} (2 - \kappa + r)_{j-r}(-4\pi m)^{r} v^{r-j} 
\be(m\tau).
\]
By Section~\ref{subsec:K-reduction}, $R_{2-\kappa, \tau}^{(j)}$ preserves 
the transformation law \eqref{eq:fK-modularity} with weight $2 - \kappa_j$ 
and commutes with the $K$-reduction map $f \mapsto f_{K}$. 
Substituting the above expansion into the unfolding calculation of 
Proposition~\ref{prop:monomial-cusp-reduction} with $(k, \kappa)$ 
replaced by $(k_j, \kappa_j)$ therefore yields the first term directly. 
In the second term ($l = 0$, $\gamma = 0$), only $m = 0$ (hence $r = 0$) 
contributes, multiplying the integrand by $(2 - \kappa)_{j}v^{-j}$ 
and shifting the gamma integral order by $j$. 
In the third term ($\gamma \neq 0$), the $u$-integral restricts 
$m = Q_{-}(\gamma)$, and the factor $v^{r-j}$ increases 
the half-integer order of the $K$-Bessel function 
from $(k_j - 2 - l) + \frac{1}{2}$ to $(k_j - 2 - l + j - r) + \frac{1}{2}$. 
Expanding $K_{M+\frac{1}{2}}$ as a finite sum over $0 \le s \le M$ 
with $M = k_j - 2 - l + j - r$ (see \eqref{eq:half-int-bessel}) 
and simplifying the powers of $\|\gamma_{W}\|$ 
gives \eqref{eq:higher-j-expansion}.
By the same exponential decay estimate as in 
Proposition~\ref{prop:monomial-cusp-reduction}, 
the resulting series in \eqref{eq:higher-j-expansion} 
converges absolutely and locally uniformly on the same domain.
\end{proof}

\begin{lemma}\label{lem:jrs-expansion}
Keep the notation and domain assumption on $z$ from
Proposition~\ref{prop:monomial-cusp-reduction}.
Let $0 \le l \le k - 2$ and $h_{l} \in \mathcal{H}^{l}(W^{\perp} \otimes \mathbb{C})$,
and let $\widetilde{h}_{k-2, l} \in \mathcal{H}^{k-2}(Z_{\mathbb{C}}^{\perp})$
be as in Lemma~\ref{lem:gegenbauer-recursion}.
Set $d := k - 2 - l$, $\nu := l + \frac{n-2}{2}$,
and $J := \lfloor (k - 2 - \max(l, 1))/2 \rfloor$, and define the
Gegenbauer coefficients
\[
b_{k-2, l, j} := \frac{2^{d-j} \, (\nu)_{d-j}}{j! \, (d - 2j)!}
\qquad \bigl(0 \le j \le \lfloor d/2 \rfloor\bigr).
\]
Then combining Theorem~\ref{thm:full-reduction} with
Propositions~\ref{prop:monomial-cusp-reduction}
and~\ref{prop:higher-j-expansion} yields the intermediate $(j, r, s)$-expansion
\begin{align}\label{eq:jrs-expansion}
&\Phi^{[k-2]}(f, z; \widetilde{h}_{k-2, l}) \nonumber \\
&\quad = \sum_{j=0}^{J} \frac{(-1)^{j} b_{k-2, l, j}}{(4\pi)^{j}} \Bigg[
\delta_{l = k_{j}-2} \cdot \frac{1}{\sqrt{2}\|\mathfrak{z}_{Z}\|}
\int_{\mathcal{F}}^{\mathrm{reg}}
\left\langle \Theta_{K^{-}}^{k_{j}-2, 0}(\tau, z; h_{k_{j}-2}), \,
R_{2-\kappa, \tau}^{(j)} f_{K}(\tau) \right\rangle_{K^{-}}
v^{2-\kappa_{j}} \, d\mu(\tau) \nonumber \\
&\qquad + \delta_{l=0} \cdot 2 i^{k_{j}-2} (2-\kappa)_{j}
\left(\frac{\|\mathfrak{z}_{Z}\|}{4\pi}\right)^{k-2-j}
(2\|\mathfrak{z}_{Z}\|)^{j} \frac{(2k-4-2j)!}{(k-2-j)!}
\sum_{\ell \bmod N} \overline{c\!\left(\frac{\ell\mathfrak{z}}{N}, 0\right)}
\sum_{n=1}^{\infty} n^{1-k} \mathbf{e}\!\left(-\frac{\ell n}{N}\right) \nonumber \\
&\qquad + 2 i^{k_{j}-2-l}
\sum_{\substack{\gamma \in K' \setminus \{0\} \\ Q_{-}(\gamma) \gg -\infty}}
h_{l}(\gamma_{W^{\perp}})
\sum_{\substack{\beta \in L'_{0}/L \\ \pi(\beta) = K + \gamma}}
\overline{c(\beta, Q_{-}(\gamma))}
\sum_{r=0}^{j} \binom{j}{r} (2 - \kappa + r)_{j-r}
\big(-4\pi Q_{-}(\gamma)\big)^{r} \nonumber \\
&\qquad\qquad \times \sum_{n=1}^{\infty} \frac{1}{n^{1+j-r}}
(2\|\mathfrak{z}_{Z}\|)^{j-r}
\mathbf{e}\!\left[-n\left((\beta, \mathfrak{z}')_{-} + (\gamma, \mu_{K})_{-}
- i\frac{\|\gamma_{W}\|}{\|\mathfrak{z}_{Z}\|}\right)\right] \nonumber \\
&\qquad\qquad \times \sum_{s=0}^{k_{j}-2-l+j-r}
\frac{(k_{j}-2-l+j-r+s)!}{s! \, (k_{j}-2-l+j-r-s)!}
\left(\frac{\|\mathfrak{z}_{Z}\|}{4\pi n}\right)^{s}
\|\gamma_{W}\|^{k_{j}-2-l+j-r-s}
\Bigg] \nonumber \\
&\qquad + \delta_{l = 0} \, \delta_{k \in 2\mathbb{Z}} \,
\frac{(-1)^{j_{0}} b_{k-2, 0, j_{0}}}{(4\pi)^{j_{0}}} \,
\Phi^{0, 0}\!\left(R_{2-\kappa, \tau}^{(j_{0})} f, \, z\right),
\end{align}
where $k_{j} := k - 2j$, $\kappa_{j} := \kappa - 2j = k_{j} + \frac{n-2}{2}$,
$R_{2-\kappa, \tau}^{(0)} := \mathrm{id}$, and when $l = 0$ and $k \ge 4$
is even we set $j_{0} := \frac{k-2}{2}$ (so that $k_{j_{0}} = 2$,
$d = 2j_{0}$, and
$R_{2-\kappa, \tau}^{(j_{0})} f \in \mathcal{A}_{1 - \frac{n}{2}, L^{-}}^{!}$
has $\Delta_{1 - \frac{n}{2}}$-eigenvalue $-\frac{(k-2)(n+k-2)}{4}$).
\end{lemma}

\begin{proof}
Iterating the recursive identity \eqref{eq:full-reduction} of
Theorem~\ref{thm:full-reduction} and applying the composition rule
$R_{2-\kappa+2s, \tau}^{(r)} \circ R_{2-\kappa, \tau}^{(s)} = R_{2-\kappa, \tau}^{(r+s)}$
(together with $(-1)^{r}(-1)^{s} = (-1)^{r+s}$) expresses
$\Phi^{[k-2]}(f, z; \widetilde{h}_{k-2, l})$ as a finite linear combination
\begin{equation}\label{eq:iterated-monomial-sum}
\Phi^{[k-2]}(f, z; \widetilde{h}_{k-2, l})
= \sum_{j=0}^{\lfloor d/2 \rfloor}
\frac{(-1)^{j}\tilde{b}_{k-2, l, j}}{(4\pi)^{j}} \,
\Phi^{[k_{j}-2]}\!\left(R_{2-\kappa, \tau}^{(j)} f, \, z; \, p_{k_{j}-2, l}\right).
\end{equation}
Because the recurrence \eqref{eq:full-reduction} shares the exact same
combinatorial coefficients $c_{m, l, 0}, d_{m, l, j}$ as the polynomial
recurrence \eqref{eq:recursive-harmonic} of
Lemma~\ref{lem:gegenbauer-recursion} (with
$(-4\pi)^{-j} R_{2-\kappa, \tau}^{(j)}$ playing the role of
$Q_{-}(x_{Z^{\perp}})^{j}$), the coefficients $\tilde{b}_{k-2, l, j}$ coincide
with those in the direct expansion
\[
\widetilde{h}_{k-2, l}(x)
= \sum_{j=0}^{\lfloor d/2 \rfloor}
b_{k-2, l, j} \, Q_{-}(x_{Z^{\perp}})^{j} \, p_{k_{j}-2, l}(x).
\]
Substituting the explicit Gegenbauer polynomial formula \cite[p.~219]{MOS66}
\[
C_{d}^{(\nu)}(t)
= \sum_{j=0}^{\lfloor d/2 \rfloor}
(-1)^{j} \frac{(\nu)_{d-j}}{j! \, (d - 2j)!} (2t)^{d - 2j}
\]
with $t = (x, \mathfrak{z}_{Z^{\perp}})_{-} / (\|x_{Z^{\perp}}\| \|\mathfrak{z}_{Z}\|)$
into the definition of $\widetilde{h}_{k-2, l}(x)$ and using
$\|x_{Z^{\perp}}\|^{2j} = (-2)^{j} Q_{-}(x_{Z^{\perp}})^{j}$ yields
\[
\tilde{b}_{k-2, l, j} = b_{k-2, l, j}
= \frac{2^{d-j} \, (\nu)_{d-j}}{j! \, (d - 2j)!}
\qquad \bigl(0 \le j \le \lfloor d/2 \rfloor\bigr).
\]

We now split the index range $0 \le j \le \lfloor d/2 \rfloor$ in
\eqref{eq:iterated-monomial-sum} according to whether $k_{j} > 2$ or
$k_{j} = 2$. The conditions $k_{j} = k - 2j \ge 3$ and $l \le k_{j} - 2$
hold simultaneously if and only if
$2j \le \min(k - 3, \, k - 2 - l) = k - 2 - \max(l, 1)$, i.e.,
$0 \le j \le J$. For $j = 0$, Proposition~\ref{prop:monomial-cusp-reduction}
evaluates $\Phi^{[k-2]}(f, z; p_{k-2, l})$, which agrees with the $j = 0$
summand inside the brackets of \eqref{eq:jrs-expansion} (since
$R_{2-\kappa, \tau}^{(0)} = \mathrm{id}$, $(2-\kappa)_{0} = 1$, and only
$r = 0$ contributes). For $1 \le j \le J$, we have $k_{j} > 2$ and
$0 \le l \le k_{j} - 2$, so Proposition~\ref{prop:higher-j-expansion}
applies directly; noting that $k_{j} - 2 + j = k - 2 - j$ and
$1 - k_{j} - 2j = 1 - k$ in the second term gives the remaining summands
over $1 \le j \le J$.

Finally, compare $J = \lfloor (k - 2 - \max(l, 1))/2 \rfloor$ with
$\lfloor d/2 \rfloor = \lfloor (k - 2 - l)/2 \rfloor$. If $l \ge 1$, then
$J = \lfloor d/2 \rfloor$ and no index remains. If $l = 0$ and $k \ge 3$ is
odd, then $d = k - 2$ is odd and again
$J = \lfloor (d - 1)/2 \rfloor = \lfloor d/2 \rfloor$. If $l = 0$ and
$k \ge 4$ is even, then $d = k - 2 = 2j_{0}$ is even,
$J = j_{0} - 1 = \lfloor d/2 \rfloor - 1$, and the unique remaining index is
$j = j_{0} = \frac{k-2}{2}$. For this index we have $k_{j_{0}} = 2$,
$\kappa_{j_{0}} = 1 + \frac{n}{2}$, and $p_{0, 0} \equiv 1$ (with $h_{0} = 1$),
so $\Phi^{[k_{j_{0}}-2]}\!\left(R_{2-\kappa, \tau}^{(j_{0})} f, z; p_{0, 0}\right)
= \Phi^{0, 0}\!\left(R_{2-\kappa, \tau}^{(j_{0})} f, z\right)$ by definition
(Theorem~\ref{thm:full-reduction} and \eqref{eq:scalar-lift-def}), while
$R_{2-\kappa, \tau}^{(j_{0})}$ shifts the weight from $2 - \kappa$ to
$2 - \kappa + 2j_{0} = 1 - \frac{n}{2}$ and the Laplace eigenvalue from $0$
to $j_{0}(2 - \kappa + j_{0} - 1) = -\frac{(k-2)(n+k-2)}{4}$. This yields
\eqref{eq:jrs-expansion}.
\end{proof}

When $l = 0$ and $k \ge 4$ is even (so that $j_{0} = \frac{k-2}{2}$, $k_{j_{0}} = 2$, $d = 2j_{0}$, and $\nu = \frac{n-2}{2}$), the formal $j = j_{0}$ specialization of \eqref{eq:higher-j-expansion} at $l = 0$ (with $h_{0} = 1$) is given by
\begin{align}\label{eq:Tk-def}
\mathcal{T}_{k}(f, z)
&:= 2 (2 - \kappa)_{j_{0}}
\left(\frac{\|\mathfrak{z}_{Z}\|}{4\pi}\right)^{j_{0}}
(2\|\mathfrak{z}_{Z}\|)^{j_{0}} \frac{(2j_{0})!}{j_{0}!}
\sum_{\ell \bmod N} \overline{c\!\left(\frac{\ell\mathfrak{z}}{N}, 0\right)}
\sum_{n=1}^{\infty} n^{1-k} \mathbf{e}\!\left(-\frac{\ell n}{N}\right) \nonumber \\
&\quad + 2 \sum_{\substack{\gamma \in K' \setminus \{0\} \\ Q_{-}(\gamma) \gg -\infty}}
\sum_{\substack{\beta \in L'_{0}/L \\ \pi(\beta) = K + \gamma}}
\overline{c(\beta, Q_{-}(\gamma))}
\sum_{r=0}^{j_{0}} \binom{j_{0}}{r} (2 - \kappa + r)_{j_{0}-r}
\big(-4\pi Q_{-}(\gamma)\big)^{r} \nonumber \\
&\qquad\quad \times \sum_{n=1}^{\infty} \frac{1}{n^{1 + j_{0} - r}}
(2\|\mathfrak{z}_{Z}\|)^{j_{0}-r}
\mathbf{e}\!\left[-n\left((\beta, \mathfrak{z}')_{-} + (\gamma, \mu_{K})_{-}
- i\frac{\|\gamma_{W}\|}{\|\mathfrak{z}_{Z}\|}\right)\right] \nonumber \\
&\qquad\quad \times \sum_{s=0}^{j_{0} - r}
\frac{(j_{0} - r + s)!}{s! \, (j_{0} - r - s)!}
\left(\frac{\|\mathfrak{z}_{Z}\|}{4\pi n}\right)^{s}
\|\gamma_{W}\|^{j_{0} - r - s}.
\end{align}
\noindent
Under the domain assumption of Proposition~\ref{prop:monomial-cusp-reduction}, the same exponential decay bound $\exp(-2\pi n \|\gamma_{W}\| / \|\mathfrak{z}_{Z}\|)$ (together with $1 - k \le -3 < -1$ in the first sum) guarantees that \eqref{eq:Tk-def} converges absolutely and locally uniformly.

To evaluate the terminal scalar contribution in \eqref{eq:jrs-expansion} and complete the summation range up to $\lfloor d/2 \rfloor = j_{0}$, we determine the exact discrepancy between $\Phi^{0, 0}\!\left(R_{2-\kappa, \tau}^{(j_{0})} f, \, z\right)$ and $\mathcal{T}_{k}(f, z)$.

\begin{proposition}\label{prop:terminal-difference-explicit}
Keep the notation and domain assumption of Lemma~\ref{lem:jrs-expansion}, and assume that $l = 0$ and $k \ge 4$ is even with $j_{0} := \frac{k-2}{2}$. Let $\mathcal{T}_{k}(f, z)$ be defined by \eqref{eq:Tk-def}.
\begin{enumerate}
\item[(i)] Whenever $z \in \mathfrak{Z}_{n}$ lies outside the singular divisors associated with the principal part of $f$ and sufficiently close to the cusp $\mathfrak{z}$ as in Proposition~\ref{prop:monomial-cusp-reduction}, we have the exact identity
\begin{equation}\label{eq:terminal-difference-exact}
\Phi^{0, 0}\!\left(R_{2-\kappa, \tau}^{(j_{0})} f, \, z\right) - \mathcal{T}_{k}(f, z)
= \frac{1}{\sqrt{2}\|\mathfrak{z}_{Z}\|} \int_{\mathcal{F}}^{\mathrm{reg}} \left\langle \Theta_{K^{-}}^{0, 0}(\tau, z), \, R_{2-\kappa, \tau}^{(j_{0})} f_{K}(\tau) \right\rangle_{K^{-}} v^{1-\frac{n}{2}} \, d\mu(\tau).
\end{equation}

\item[(ii)] More generally, let $z_{0} \in \mathfrak{Z}_{n}$ lie on the locally finite arrangement of special divisors $\{z \in \mathfrak{Z}_{n} \mid \mu[\gamma, z] = 0\}$ ($Q_{-}(\gamma) < 0$) intersecting the cusp neighborhood (with $\|\mathfrak{z}_{Z_{0}}\|^{-2} > 2m$ whenever $c(\beta, -m) \neq 0$, $m > 0$). Making the point dependence of $\mu_{K}$ explicit as $\mu_{K}(z)$, writing $x_{\beta, \gamma}(z) := (\beta, \mathfrak{z}')_{-} + (\gamma, \mu_{K}(z))_{-}$, and assuming $x_{\beta, \gamma}(z_{0}) \notin \Z$ for every $\gamma \in K' \setminus \{0\}$ with $\gamma_{W_{0}} = 0$, $Q_{-}(\gamma) < 0$, and $c(\beta, Q_{-}(\gamma)) \neq 0$, both $\mathcal{T}_{k}(f, z)$ and the right-hand side of \eqref{eq:terminal-difference-exact} extend continuously across $z_{0}$ (with the $(\gamma, \beta)$ and $(-\gamma, -\beta)$ terms in $\mathcal{T}_{k}(f, z_{0})$ pairing into a convergent cosine series $4(-4\pi Q_{-}(\gamma))^{j_{0}} \overline{c(\beta, Q_{-}(\gamma))} \sum_{n=1}^{\infty} n^{-1}\cos(2\pi n x_{\beta, \gamma}(z_{0}))$), so that \eqref{eq:terminal-difference-exact} remains valid at $z = z_{0}$ without any wall-crossing jump.
\end{enumerate}
\end{proposition}

\begin{proof}
Set $g(\tau) := R_{2-\kappa, \tau}^{(j_{0})} f(\tau) \in \mathcal{A}_{1-\frac{n}{2}, L^{-}}^{!}$ (whose regularized lift $\Phi^{0, 0}(g, z)$ is defined via analytic continuation from the Maass--Poincar\'e series parameters as in \cite[Section~2.2]{Br02}).
As in the proof of Proposition~\ref{prop:higher-j-expansion}, expanding $g(\tau)$ gives
\[
g(\tau) = \sum_{\beta \in L'/L} \sum_{m \gg -\infty} c(\beta, m) \sum_{r=0}^{j_{0}} \binom{j_{0}}{r} (2 - \kappa + r)_{j_{0} - r} (-4\pi m)^{r} v^{r - j_{0}} \mathbf{e}(m\tau) \mathfrak{e}_{\beta}.
\]
Applying Proposition~\ref{prop:theta-reduction} at $k = 2, l = 0$ (so $\kappa = 1 + \frac{n}{2}$) to $\Theta_{L^{-}}^{0, 0}(\tau, z)$ and unfolding $\Phi^{0, 0}(g, z)$ along $\mathfrak{z}$ as in \cite[Theorem~7.1]{Bo98} and \cite[Theorem~2.15]{Br02}, the $(c, d) = (0, 0)$ orbit immediately yields the right-hand side of \eqref{eq:terminal-difference-exact}.

For the remaining orbits $(c, d) \neq (0, 0)$, folding into $(c, d) = (0, n)$ ($n \ge 1$) produces the constant-term integral at $\gamma = 0$ and the $\gamma \neq 0$ integrals over $v \in (0, \infty)$:
\begin{itemize}
\item At $\gamma = 0$, only $m = 0$ (hence $r = 0$) contributes. Since $j_{0} \ge 1$, the integral $\int_{0}^{\infty} v^{-j_{0} - \frac{3}{2}} \exp\!\left(-\frac{\pi n^{2}}{2v\|\mathfrak{z}_{Z}\|^{2}}\right) dv$ converges absolutely and matches the first sum of $\mathcal{T}_{k}(f, z)$ identically, so both cancel.
\item At $\gamma \in K' \setminus \{0\}$, the $u$-integral restricts $m = Q_{-}(\gamma)$. For every $0 \le r < j_{0}$, the exponent of $v$ is $r - j_{0} - \frac{3}{2} = -(M + \frac{1}{2}) - 1$ with $M := j_{0} - r \ge 1$, so the $v$-integral evaluates via $K_{M+\frac{1}{2}}$ and \eqref{eq:half-int-bessel} to the exact $r$-th summand of the second sum in $\mathcal{T}_{k}(f, z)$, canceling all terms with $0 \le r < j_{0}$.
\end{itemize}
It remains to compare the $r = j_{0}$ terms. As noted after Proposition~\ref{prop:monomial-cusp-reduction}, every $\gamma \in K'$ satisfies $\gamma_{Z} = \gamma_{W}$, so that $\gamma_{W} = 0 \iff \gamma_{Z} = 0 \iff \mu[\gamma, z] = 0$ (geometrically, in the tube-domain realization associated with $\mathfrak{z}$, the line $W$ corresponds to the imaginary-part ray, so $\gamma_{W} = 0$ is precisely the condition that $z$ lies on the hyperplane wall $\gamma^{\perp}$ of a Weyl chamber; cf.~\cite[Section~6]{Bo98}, \cite[Section~3.2]{Br02}).
Under the domain assumption of (i), $z$ avoids all singular divisors
$\{z' \in \mathfrak{Z}_{n} \mid \mu[\gamma, z'] = 0\}$
for which $c(\beta, Q_{-}(\gamma)) \neq 0$ and $Q_{-}(\gamma) < 0$,
while any $\gamma \in K' \setminus \{0\}$ with $Q_{-}(\gamma) \ge 0$
automatically has $Q_{-}(\gamma_{W}) = Q_{-}(\gamma) - Q_{-}(\gamma_{W^{\perp}}) > 0$ (as $W^{\perp}$ is negative-definite with respect to $(\,,\,)_{-}$).
Consequently, $\|\gamma_{W}\| > 0$ for every non-vanishing term in the sum.
The $v$-integral at $r = j_{0}$ then evaluates via
$\int_{0}^{\infty} v^{-\frac{3}{2}} e^{-Av - B/v}\,dv = \sqrt{\frac{\pi}{B}}\,e^{-2\sqrt{AB}}$ to $\frac{\sqrt{2}\|\mathfrak{z}_{Z}\|}{n} \exp\!\left(-\frac{2\pi n \|\gamma_{W}\|}{\|\mathfrak{z}_{Z}\|}\right)$, which agrees identically with the $r = j_{0}, s = 0$ summand of $\mathcal{T}_{k}(f, z)$ and cancels completely, establishing (i).

Finally, for (ii), consider the transformation law of $f \in M_{2-\kappa, L^{-}}^{!}$ under $S^{2} = (-1_{2}, i) \in \mathrm{Mp}_{2}(\Z)$: since $\rho_{L^{-}}(S^{2})\mathfrak{e}_{\beta} = \overline{\rho_{L}(S^{2})}\mathfrak{e}_{\beta} = \be\!\left(\frac{n-2}{4}\right)\mathfrak{e}_{-\beta}$ and
\(i^{-2(2-\kappa)} \be\!\left(-\frac{n-2}{4}\right)
= \be\!\left(\frac{\kappa-2}{2} - \frac{n-2}{4}\right)
= \be\!\left(\frac{k}{2} - 1\right) = (-1)^{k}\),
we have $c(-\beta, m) = (-1)^{k} c(\beta, m) = c(\beta, m)$ because $k$ is even. Since $x_{-\beta, -\gamma}(z) = -x_{\beta, \gamma}(z)$ and the sum in \eqref{eq:Tk-def} runs over all $\gamma \in K' \setminus \{0\}$ and $\beta \in L'_{0}/L$ with $\pi(\beta) = K + \gamma$, pairing each $(\gamma, \beta)$ satisfying $\gamma_{W_{0}} = 0$ with $(-\gamma, -\beta)$ in $\mathcal{T}_{k}(f, z)$ yields
\[
4\big(-4\pi Q_{-}(\gamma)\big)^{j_{0}} \overline{c(\beta, Q_{-}(\gamma))} \sum_{n=1}^{\infty} \frac{\cos(2\pi n x_{\beta, \gamma}(z))}{n} \exp\!\left(-\frac{2\pi n \|\gamma_{W}\|}{\|\mathfrak{z}_{Z}\|}\right),
\]
which converges continuously to 
\[
\begin{aligned}
& 4(-4\pi Q_{-}(\gamma))^{j_{0}} \overline{c(\beta, Q_{-}(\gamma))} 
\sum_{n=1}^{\infty} \frac{\cos(2\pi n x_{\beta, \gamma}(z_{0}))}{n} \\
&=-4(-4\pi Q_{-}(\gamma))^{j_{0}} \overline{c(\beta, Q_{-}(\gamma))} \log
\,(2|\sin(\pi x_{\beta, \gamma}(z_{0}))|)
 \end{aligned}
\] 
as $z \to z_{0}$ whenever $x_{\beta, \gamma}(z_{0}) \notin \Z$
(while all remaining terms in $\mathcal{T}_{k}(f, z)$ 
have $\|\gamma_{W_{0}}\| > 0$ and converge uniformly 
on a neighborhood of $z_{0}$).

On the other hand, in the right-hand side of 
\eqref{eq:terminal-difference-exact}, let $\mathcal{U}$ be a sufficiently 
small compact neighborhood of $z_{0}$ in $\mathfrak{Z}_{n}$ 
on which $\|\mathfrak{z}_{Z}\|^{-2} > 2m$ holds 
whenever $c(\beta, -m) \neq 0$ ($m > 0$). 
For each $z \in \mathcal{U}$, the quadratic form 
$\gamma \mapsto \frac{1}{2}\|\gamma_{W}\|^{2} + Q(\gamma_{W^{\perp}}) = Q_{-}(\gamma_{W}) - Q_{-}(\gamma_{W^{\perp}})$ is 
the positive-definite majorant on $K_{\mathbb{R}} \simeq W \oplus W^{\perp}$ 
and varies continuously in $z$; by compactness of $\mathcal{U}$, 
there exists a constant $c_{\mathcal{U}} > 0$ such that
\[
\frac12\|\gamma_{W}\|^{2} + Q(\gamma_{W^{\perp}}) \ge c_{\mathcal{U}}\,\|\gamma\|_{K}^{2}
\qquad \text{for all } \gamma \in K_{\mathbb{R}} \text{ and } z \in \mathcal{U}
\]
(where $\|\cdot\|_{K}$ is a fixed Euclidean norm on $K_{\mathbb{R}}$). 
Decompose the standard fundamental domain $\mathcal{F} = \{\tau = u + iv \in \mathbb{H} \mid |u| \le \frac{1}{2},\, |\tau| \ge 1\}$ into the compact region $\mathcal{F}_{\le 1} := \{\tau \in \mathcal{F} \mid v \le 1\}$ and the strip $\mathcal{F}_{\ge 1} := \{\tau \in \mathcal{F} \mid v \ge 1\} = [-\frac{1}{2}, \frac{1}{2}] \times [1, \infty)$. 
On $\mathcal{F}_{\le 1}$ (where $\frac{\sqrt{3}}{2} \le v \le 1$), Remark~3.2 shows that $\Theta_{K^{-}}^{0, 0}(\tau, z)$ converges uniformly on $\mathcal{F}_{\le 1} \times \mathcal{U}$ and is continuous in $z$, while $R_{2-\kappa, \tau}^{(j_{0})} f_{K}(\tau)$ is smooth and bounded on $\mathcal{F}_{\le 1}$; hence $\int_{\mathcal{F}_{\le 1}} \langle \Theta_{K^{-}}^{0, 0}(\tau, z), \, R_{2-\kappa, \tau}^{(j_{0})} f_{K}(\tau) \rangle_{K^{-}} v^{1-\frac{n}{2}}\,d\mu(\tau)$ is continuous on $\mathcal{U}$. 
On $\mathcal{F}_{\ge 1}$, integrating first over $u \in [-\frac{1}{2}, \frac{1}{2}]$ selects the Fourier terms of $R_{2-\kappa, \tau}^{(j_{0})} f_{K}(\tau)$ with $m = Q_{-}(\gamma)$. 
Recall that for $f \in M_{2-\kappa, L^{-}}^{!}$, there exists $m_{0} \ge 0$ such that $c(\beta, m) = 0$ whenever $m < -m_{0}$, while for $m > 0$ the Fourier coefficients satisfy the standard subexponential bound $|c(\beta, m)| \ll e^{C\sqrt{m}}$ for some constant $C > 0$. 
In particular, since $Q_{-}(\gamma) = \frac{1}{2}\|\gamma_{W}\|^{2} - Q(\gamma_{W^{\perp}}) \le \frac{1}{2}\|\gamma_{W}\|^{2} + Q(\gamma_{W^{\perp}})$, 
each coefficient $|c(\beta, Q_{-}(\gamma))|\,|Q_{-}(\gamma)|^{r}$ ($0 \le r \le j_{0}$) is bounded by $C_{1} 
\exp\!\bigl(\pi \bigl(\frac12\|\gamma_{W}\|^{2} + Q(\gamma_{W^{\perp}})\bigr)\bigr)$ for a constant $C_{1} > 0$ 
independent of $\gamma$ and $z \in \mathcal{U}$. 
Since $v \ge 1$ on $\mathcal{F}_{\ge 1}$, the resulting integrand for $\gamma \in K' \setminus \{0\}$ is bounded in absolute value uniformly on $\mathcal{U}$ by
\[
C_{2}\, v^{-\frac{3}{2}} \exp\!\Bigl(-\pi v \bigl(\frac12\|\gamma_{W}\|^{2} + Q(\gamma_{W^{\perp}})\bigr)\Bigr)
\le C_{2}\, v^{-\frac{3}{2}} \exp\!\bigl(-\pi c_{\mathcal{U}}\, v \|\gamma\|_{K}^{2}\bigr)
\]
for a constant $C_{2} > 0$ (and the $\gamma = 0$ term, where $m = 0$ and $r = 0$, is $O(v^{-j_{0}-\frac{3}{2}})$). 
Because $\sum_{\gamma \in K' \setminus \{0\}} \exp(-\pi c_{\mathcal{U}}\|\gamma\|_{K}^{2}) < \infty$ and $\int_{1}^{\infty} v^{-\frac{3}{2}}\,dv < \infty$, the series is majorized uniformly on $\mathcal{U}$ by an integrable function on $[1, \infty)$. 
By the dominated convergence theorem, the integral over $\mathcal{F}_{\ge 1}$ (and hence the entire right-hand side of \eqref{eq:terminal-difference-exact}, since $\|\mathfrak{z}_{Z_{0}}\| > 0$) extends continuously across $z_{0}$. 
Passing to the limit $z \to z_{0}$ in \eqref{eq:terminal-difference-exact} therefore establishes (ii).
\end{proof}

\begin{corollary}\label{cor:final-integrated-lift}
Keep the notation and assumptions of Lemma~\ref{lem:jrs-expansion}, including the domain assumption that $z \in \mathfrak{Z}_{n}$ lies outside the singular divisors determined by the principal part of $f$ and sufficiently close to the cusp $\mathfrak{z}$.
Set $d := k - 2 - l$ and $\nu := l + \frac{n-2}{2}$, and for $0 \le j \le \lfloor d/2 \rfloor$ define the Gegenbauer coefficients
\[
b_{k-2,l,j} := \frac{2^{d-j}\,(\nu)_{d-j}}{j!\,(d-2j)!}.
\]
Then the regularized theta lift $\Phi^{[k-2]}(f, z; \widetilde{h}_{k-2, l})$ admits the unified cusp expansion
\begin{align}\label{eq:final-integrated-formula}
&\Phi^{[k-2]}(f, z; \widetilde{h}_{k-2, l}) \nonumber \\
&\quad = \sum_{j=0}^{\lfloor d/2 \rfloor} \delta_{l = k_{j}-2} \,
\frac{(-1)^{j} b_{k-2, l, j}}{(4\pi)^{j}\sqrt{2}\|\mathfrak{z}_{Z}\|}
\int_{\mathcal{F}}^{\mathrm{reg}}
\left\langle \Theta_{K^{-}}^{k_{j}-2, 0}(\tau, z; h_{k_{j}-2}), \,
R_{2-\kappa, \tau}^{(j)} f_{K}(\tau) \right\rangle_{K^{-}}
v^{2-\kappa_{j}} \, d\mu(\tau) \nonumber \\
&\qquad + \delta_{l = 0} \, 
2 \left(\frac{i \|\mathfrak{z}_{Z}\|}{2\pi}\right)^{k-2}
(n - 2)_{k-2}
\sum_{\ell \bmod N} \overline{c\!\left(\frac{\ell\mathfrak{z}}{N}, 0\right)}
\sum_{m=1}^{\infty} m^{1-k} \mathbf{e}\!\left(-\frac{\ell m}{N}\right) \nonumber \\
&\qquad + 2 i^{d}
\sum_{\substack{\gamma \in K' \setminus \{0\} \\ Q_{-}(\gamma) \gg -\infty}}
h_{l}(\gamma_{W^{\perp}})
\sum_{\substack{\beta \in L'_{0}/L \\ \pi(\beta) = K + \gamma}}
\overline{c(\beta, Q_{-}(\gamma))} \nonumber \\
&\qquad\qquad\times
\sum_{m=1}^{\infty} \frac{1}{m} \,
\mathbf{e}\!\left[-m\left((\beta, \mathfrak{z}')_{-} + (\gamma, \mu_{K})_{-}
-i\frac{\|\gamma_{W}\|}{\|\mathfrak{z}_{Z}\|}\right)\right] \nonumber \\
&\qquad\qquad \times \sum_{\substack{r, a, p \ge 0 \\ 2r + a + p = d}}
\frac{(-2)^{r}}{r!}\, \frac{2^{a}}{a!}\, (\nu)_{r+a}\,
(2\nu + 2r + a)_{p}\, Q_{-}(\gamma)^{r}\, \|\gamma_{W}\|^{a}
\left(\frac{\|\mathfrak{z}_{Z}\|}{2\pi m}\right)^{p},
\end{align}
where $k_{j} := k - 2j$, $\kappa_{j} := \kappa - 2j = k_{j} + \frac{n-2}{2}$, and $R_{2-\kappa, \tau}^{(0)} := \mathrm{id}$. In particular, when $l = 0$ and $k \ge 4$ is even, the $j = j_{0} := \frac{k-2}{2}$ summand in the first line is the regularized scalar theta lift
\[
\frac{(-1)^{j_{0}}b_{k-2,0,j_{0}}}{(4\pi)^{j_{0}}\sqrt{2}\|\mathfrak{z}_{Z}\|}\int_{\mathcal{F}}^{\mathrm{reg}}\left\langle\Theta_{K^{-}}^{0,0}(\tau,z),\,R_{2-\kappa,\tau}^{(j_{0})}f_{K}(\tau)\right\rangle_{K^{-}}v^{1-\frac{n}{2}}\,d\mu(\tau)
\]
along the smaller lattice $K$ of signature $(1+, (n-1)-)$,
with the prefactor $\|\mathfrak{z}_{Z}\|^{-1}$;
this weighted scalar theta lift extends continuously across the special divisors away from integral points as in Proposition~\ref{prop:terminal-difference-explicit}\,(ii).
\end{corollary}
\begin{proof}
Starting from \eqref{eq:jrs-expansion} in Lemma~\ref{lem:jrs-expansion}, when $l = 0$ and $k \ge 4$ is even (where $\lfloor d/2 \rfloor = j_{0} = J + 1$), we substitute the identity
\[
\Phi^{0,0}\!\left(R_{2-\kappa,\tau}^{(j_{0})}f,\,z\right)=\mathcal{T}_{k}(f,z)+\frac{1}{\sqrt{2}\|\mathfrak{z}_{Z}\|}\int_{\mathcal{F}}^{\mathrm{reg}}\left\langle\Theta_{K^{-}}^{0,0}(\tau,z),\,R_{2-\kappa,\tau}^{(j_{0})}f_{K}(\tau)\right\rangle_{K^{-}}v^{1-\frac{n}{2}}\,d\mu(\tau)
\]
from Proposition~\ref{prop:terminal-difference-explicit}\,(i). In every case, the second term combines with the $K$-lattice lifts over $0 \le j \le J$ to form the single unified sum over $0 \le j \le \lfloor d/2 \rfloor$ in the first line of \eqref{eq:final-integrated-formula}, while $\mathcal{T}_{k}(f, z)$ completes both the constant-term sum and the $\gamma \neq 0$ sum to the full range $0 \le j \le \lfloor d/2 \rfloor$.

We now simplify the completed sums over $0 \le j \le \lfloor d/2 \rfloor$. In the $\gamma \neq 0$ sum, note that $k_{j} - 2 - l + j - r = d - j - r$ and $2 - \kappa = -d - \nu$, so that $(2 - \kappa + r)_{j - r} = (-1)^{j - r} (\nu + d - j + 1)_{j - r}$. Fix non-negative integers $(r, a, p)$ satisfying $2r + a + p = d$, and set $u := j - r$ (so $j = r + u$). The exponent conditions $j - r + s = p$ and $d - j - r - s = a$ uniquely determine $s = p - u$, while $d - 2j = a + p - 2u$, $d - j = r + a + p - u$, $k_{j} - 2 - l + j - r + s = a + 2p - 2u$, and $k_{j} - 2 - l + j - r - s = a$; the inequalities $s \ge 0$ and $d - 2j \ge 0$ restrict $u$ to $0 \le u \le U := \min\!\bigl(p, \, \lfloor (a + p)/2 \rfloor\bigr)$. Using $i^{d - 2j} = (-1)^{j} i^{d}$ and setting $\lambda := \nu + r + a$, so that $(\nu)_{d - j} = (\nu)_{r + a} (\lambda)_{p - u}$ and $(\lambda)_{p - u} (\lambda + p - u + 1)_{u} = (\lambda)_{p + 1} / (\lambda + p - u)$, all powers of $4\pi$ and $2$ simplify and the coefficient of $\frac{2 i^{d}}{m} Q_{-}(\gamma)^{r} \, \|\gamma_{W}\|^{a} \left(\frac{\|\mathfrak{z}_{Z}\|}{2\pi m}\right)^{p}$ becomes
\[
\frac{(-2)^{r}}{r!}\,\frac{2^{a}}{a!}\,(\nu)_{r+a}\,(\lambda)_{p+1}\sum_{u=0}^{U}\frac{c_{u}}{\lambda+p-u},\qquad c_{u}:=(-1)^{u}\frac{(a+2p-2u)!}{u!\,(p-u)!\,(a+p-2u)!}.
\]
Since $(2\lambda - a)_{p} / (\lambda)_{p + 1}$ is a proper rational function of $\lambda$ with simple poles at $\lambda = -(p - u)$ ($0 \le u \le p$) 
whose residues equal $c_{u}$ for $u \le U$ and $0$ for $u > U$, 
partial-fraction decomposition gives 
\[
 (\lambda)_{p + 1} \sum_{u = 0}^{U} \frac{c_{u}}{\lambda + p - u} = (2\lambda - a)_{p} = (2\nu + 2r + a)_{p}.
\]
When $l = 0$ (so $d = k - 2$ and $2\nu = n - 2$), 
the completed constant-term sum coincides with the specialization 
$(r, a, p) = (0, 0, k - 2)$ of the same identity, giving
\[
2 \left(\frac{i \|\mathfrak{z}_{Z}\|}{2\pi}\right)^{k - 2} (n - 2)_{k - 2}.
\]
This establishes \eqref{eq:final-integrated-formula}.
\end{proof}

\begin{remark}\label{rem:k-types}
In the composition series of the degenerate principal series representation of $\mathrm{O}(n, 2)$ associated with a $0$-dimensional cusp at the reducible point corresponding to $\kappa = k + \frac{n-2}{2}$ ($k > 2$; see \cite{MS24}),
the cohomological submodule $A_{\mathfrak{q}}(\lambda)$ has minimal $K_{\infty}$-type $\mathcal{H}^{k}(\R^{n}) \boxtimes \mathbf{1}$ (of degree $k$ on $\mathrm{O}(n)$ and trivial on $\mathrm{O}(2)$), while the finite-dimensional quotient occupies the lower $\mathrm{O}(2)$-invariant $K_{\infty}$-types $\mathcal{H}^{k-2-2j}(\R^{n}) \boxtimes \mathbf{1}$ of degrees $k - 2 - 2j$ ($0 \le j \le \lfloor (k-2)/2 \rfloor$).
From this perspective, recalling $k_{j} = k - 2j$ for $0 \le j \le \lfloor (k - 2 - l)/2 \rfloor$, the recursive reduction in Theorem~\ref{thm:full-reduction} decomposes the regularized lift $\Phi^{[k-2]}(f, z; \widetilde{h}_{k-2, l})$ into a hierarchy of lower-weight lifts $\Phi^{[k_{j}-2]}\!\left(R_{2-\kappa, \tau}^{(j)}f, z; \widetilde{h}_{k_{j}-2, l}\right)$ whose $K_{\infty}$-types descend step-by-step along the finite-dimensional ladder $\mathcal{H}^{k_{j}-2}(Z_{\C}^{\perp})$ ($k_{j} - 2 = k - 2 - 2j$), balanced on the modular side by the iterated Maass raising operators $R_{2-\kappa, \tau}^{(j)}$. In Corollary~\ref{cor:final-integrated-lift}, this entire ladder collapses into a single unified cusp expansion over $0 \le j \le \lfloor d/2 \rfloor$ reaching all the way down to the scalar $K_{\infty}$-type ($k_{j_{0}} - 2 = 0$) when $l = 0$ and $k \ge 4$ is even.
\end{remark}

\end{document}